\documentclass[11pt]{article}
\usepackage[a4paper,margin=1in]{geometry}
\usepackage{amsmath,amssymb,amsthm,mathtools,mathrsfs}
\usepackage{booktabs,tabularx,enumitem,microtype,xcolor}
\microtypesetup{expansion=false}
\usepackage[hidelinks]{hyperref}
\allowdisplaybreaks
\usepackage{mathtools}
\mathtoolsset{showonlyrefs=true}

\numberwithin{equation}{section}
\newtheorem{theorem}{Theorem}[section]
\newtheorem{lemma}[theorem]{Lemma}
\newtheorem{proposition}[theorem]{Proposition}
\newtheorem{corollary}[theorem]{Corollary}
\theoremstyle{remark}
\newtheorem{remark}[theorem]{Remark}
\newcommand{\R}{\mathbb R}
\newcommand{\cH}{\mathcal H}
\newcommand{\cP}{\mathcal P}
\newcommand{\cS}{\mathcal S}
\newcommand{\cI}{\mathcal I}
\newcommand{\cO}{\mathcal O}

\newcommand{\dist}{\operatorname{dist}}
\newcommand{\Span}{\operatorname{span}}
\newcommand{\ip}[2]{\langle #1,#2\rangle}
\newcommand{\norm}[1]{\lVert #1\rVert}

\newcommand{\N}{\mathbb N}
\newcommand{\pa}{\partial}
\newcommand{\sgn}{\operatorname{sgn}}
\newcommand{\abs}[1]{\lvert #1\rvert}
\newcommand{\dd}{\,dx}
\usepackage{enumitem}
\setenumerate[2]{label=(\alph*)}
\setenumerate[1]{label=\textup{(\roman*)}}
\setenumerate[3]{label=(\arabic*)}
\newcommand{\cb}[1]{\textcolor{blue}{#1}}

\newcommand{\Q}{\mathbb{Q}}

\newcommand{\boH}{\mathcal{H}}

\newcommand{\boL}{\mathcal{L}}

\newcommand{\boP}{\mathcal{P}}

\newcommand{\boS}{\mathcal{S}}

 \newcommand{\fa}{\text{ for all }}

\providecommand{\abs}[1]{|#1 |}
\providecommand{\norm}[1]{\lVert#1 \rVert}

\renewcommand{\Re}{\operatorname{Re}}
\renewcommand{\Im}{\operatorname{Im}}

\newcommand{\bq}{\begin{equation}}
\newcommand{\eq}{\end{equation}}

\usepackage{soul}

\usepackage{graphicx}
\usepackage{tikz,pgfplots,subcaption,float}
\pgfplotsset{compat=1.18}
\graphicspath{{figures/}{./}}

\title{
Instability, blow up and 
relative orbital stability of the algebraic sonic good-KBK soliton
}
\author{
 A.\ de Laire\footnote{Email address: \url{andre.de-laire@univ-lille.fr}. Address: Univ.\ Lille, CNRS, Inria, UMR 8524 -- Laboratoire Paul Painlev\'e, F-59000 Lille, France.}, O.\ Goubet\footnote{Email address: \url{olivier.goubet@univ-lille.fr}. Address: Univ.\ Lille, CNRS, Inria, UMR 8524 -- Laboratoire Paul Painlev\'e, F-59000 Lille, France.}, and C. Mu\~noz\footnote{Email address: \url{cmunoz@dim.uchile.cl}. Address: CNRS and Departamento de Ingenier\'ia Matem\'atica and Centro de Modelamiento Matem\'atico (IRL 2807 CNRS), Universidad de Chile, Casilla 170 Correo 3, Santiago, Chile.}\footnote{Mathematics MSC numbers (2020): 35Q35, 35Q51. \\ 
 Keywords: Boussinesq systems, $abcd$, Kaup--Broer--Kupershmidt, solitary wave, orbital stability, blow-up, sonic soliton, algebraic decay. 
 }}

\begin{document}
\maketitle
\begin{abstract}
We study the sonic soliton of the good Kaup--Broer--Kupershmidt (KBK)
system, an integrable and well-posed member of the $abcd$ family.
This soliton is the endpoint of the branch of orbitally stable
subsonic solitary waves.
Unlike the subsonic solitons, which decay exponentially in space,
the sonic soliton has algebraic decay, and the stability criterion
of Grillakis--Shatah--Strauss degenerates at this endpoint.

Our aim is to study this endpoint soliton in detail.
In particular, we prove that it is not a local minimizer of the energy
at fixed momentum.
However, we establish its orbital stability for a suitable class
of perturbations with momentum close to that of the sonic soliton.

On the other hand, we prove strong orbital instability by constructing
an explicit family of smooth initial data having exactly the same energy
and momentum as the sonic soliton and converging to it in Sobolev norms,
for which the corresponding solutions blow up in finite positive time.
\end{abstract}

\noindent{\textit{Keywords}: Kaup--Broer--Kupershmidt system,
Boussinesq systems,  solitons, orbital stability,
 instability, coercivity estimates, finite-time blow-up,
rational solutions.}

\medskip
\noindent{2020 \em{Mathematics Subject Classification}:}
35B35; 
35B44; 
35Q35; 
35Q51; 
35C08; 
37K45. 

\section{Introduction and main results}

We consider the good Kaup--Broer--Kupershmidt (KBK) system in dimension one, given by
\begin{equation}\label{eq:KBK}
\begin{cases}
 u_t+\eta_x+u u_x=0,\\
 \eta_t+u_x-u_{xxx}+(\eta u)_x=0,
\end{cases}
\qquad\text{ for }(t,x)\in\R\times\R.
\end{equation}
The KBK model was introduced by Broer in \cite{Broer0,Broer1}, as a model of surface long waves obtained from the
 Hamiltonian in water waves. In the same year, it was introduced as an integrable model by Kaup \cite{Kaup}, and later studied in detail by Kupershmidt \cite{Kauper} using inverse scattering methods. 
 Notice that the bad KBK model is obtained by taking the opposite sign term $+u_{xxx}$ in \eqref{eq:KBK}; it is also integrable but linearly unstable.  
System \eqref{eq:KBK} is Hamiltonian and corresponds to cases $a=-1$, $b=c=d=0$ in the $abcd$ family of Boussinesq systems \cite{BCS1,BCS2}, which is a four-parameter family of bidirectional long-wave models under
\[
a+b+c+d = \frac13 -\tau,
\]
where $\tau$ is the surface tension, which is equal to $4/3$ for KBK. It is also the only known integrable model in the $abcd$ family with $a<0$. We refer to \cite{KleinSaut,KleinSaut2} for further properties of the KBK system, and the general $abcd$ family.

The  KBK system is dispersive in the sense that linearizing~\eqref{eq:KBK} at zero and substituting the plane wave $e^{i(kx-\Omega t)}$ gives 
the dispersion relation $\Omega^2=k^2(1+k^2)$, so that the sonic speed is 
$$
\omega_{\text{sonic}}=\lim_{{k\to0}}\pm \sqrt{\Omega^2/k^2}=\pm 1.
$$ 
A key feature of the KBK system is that it admits a branch of subsonic traveling-wave profiles, of soliton type, including the sonic speed. More precisely, 
letting 
$$ 
u(t,x)=\tilde Q_\omega(x-\omega t), \quad \eta(t,x)=\tilde R_\omega(x-\omega t), \quad \omega\in\R,
$$
(for smooth functions $(\tilde Q_\omega,\tilde R_\omega)\neq (0,0)$  decaying to $0$, as $|x|$ goes to $+\infty$,  as well as their derivatives),  we see that $(u,\eta)$ is a solution of \eqref{eq:KBK} 
if and only if the profile $(\tilde Q_\omega,\tilde R_\omega)$ satisfies
\begin{equation}
	\begin{split}\label{aeq}
 \tilde Q_\omega''-\tilde Q_\omega+\omega \tilde R_\omega=\tilde R_\omega \tilde Q_\omega, \qquad 
-\tilde R_\omega+\omega \tilde Q_\omega={\tilde Q_\omega^2}/{2}.
\end{split}
\end{equation}
Hence, the system \eqref{aeq} reduces to the single equation
\begin{equation}\label{single}
 \tilde Q_\omega'' +(\omega^2-1) \tilde Q_\omega= \frac{3\omega \tilde Q_\omega^2}{2}-\frac{\tilde Q_\omega^3}{2},
\end{equation}
which can be integrated explicitly. We obtain a positive branch of nontrivial smooth soliton profiles $(\omega,\tilde Q_\omega,\tilde R_\omega)$, unique up to translation among positive profiles at each speed. There is also a negative branch for $|\omega|<1$, with a nontrivial sonic endpoint at $\omega=-1$. The two branches are related by the symmetry $(\omega,\tilde Q_\omega,\tilde R_\omega)\mapsto(-\omega,-\tilde Q_\omega,\tilde R_\omega)$, for $\omega \in (-1,1)$. There is no soliton for $\abs{\omega}>1$. Here we focus on the positive branch with $\omega\geq0$.
Setting $\kappa=\sqrt{1-\omega^2}$, the explicit form of the subsonic traveling-wave profiles is given, for $\omega \in[0,1)$, by
\begin{equation}\label{eq:profiles:0}
 \begin{gathered}
\tilde \Phi_\omega=(\tilde Q_\omega,\tilde R_\omega), \quad  
  \tilde Q_\omega(x)=\frac{2\kappa^2}{\cosh(\kappa x)-\omega},\quad
 \tilde R_\omega=\omega \tilde Q_\omega-\frac12 \tilde Q_\omega^2 =
  \frac{2\kappa^2\bigl(\omega\cosh(\kappa x)-1\bigr)}
{\bigl(\cosh(\kappa x)-\omega\bigr)^2}.  
 \end{gathered}
\end{equation}
In particular, the traveling waves are smooth and decay exponentially to $0$. 
For our purposes, it is convenient to introduce the notation, for
 $\kappa \in [0,1]$
\begin{equation}\label{eq:profiles}
\Phi_\kappa=(Q_\kappa,R_\kappa)=(\tilde Q_{\sqrt{1-\kappa^2}},\tilde R_{\sqrt{1-\kappa^2}}).
\end{equation}
Angulo Pava proved in \cite{Angulo1999} that subsonic solitons are orbitally stable in the energy space $X=H^1(\R)\times L^2(\R)$.
The stability argument follows the Grillakis--Shatah--Strauss framework for the conserved-action method developed
for solitary waves in \cite{Benjamin,Weinstein,GSS1,GSS2,Bennett1983,Weinstein1987}.
Recently, Zheng, Guo, and Xiao~\cite{ZhengGuoXiao2026}, and Maul\'en and
Mu\~noz~\cite{MaulenMunozKBK2026} have established the asymptotic stability of some of these subsonic solitons. 
The endpoint of the subsonic branch corresponds to the sonic speed $\omega=1$, i.e., $\kappa=0$, given by
\begin{equation}\label{eq:profiles:sonic}
 \begin{gathered}
 \Phi_0=(Q_0,R_0),\qquad
Q_0=\frac4{1+x^2},\qquad R_0=Q_0-\frac12Q_0^2=\frac{4(x^2-1)}{(1+x^2)^2}.
 \end{gathered}	
\end{equation}

Hence, the sonic soliton is a rational function with algebraic decay, and $\Phi_\kappa$ converges to $\Phi_0$, as $\kappa \to 0$ (see Lemma~\ref{lem:profiles}). As we will show later, $\Phi_0$ is a degenerate point for classical stability in the Grillakis-Shatah-Strauss framework, presenting two different drawbacks: there is no spectral gap for the Hessian of the action, and 
the momentum slope vanishes at $\kappa=0$. In addition, $\Phi_0$ is not a local minimizer of the energy at fixed momentum, as established in {Proposition~\ref{bu:prop:non-minimality}}.

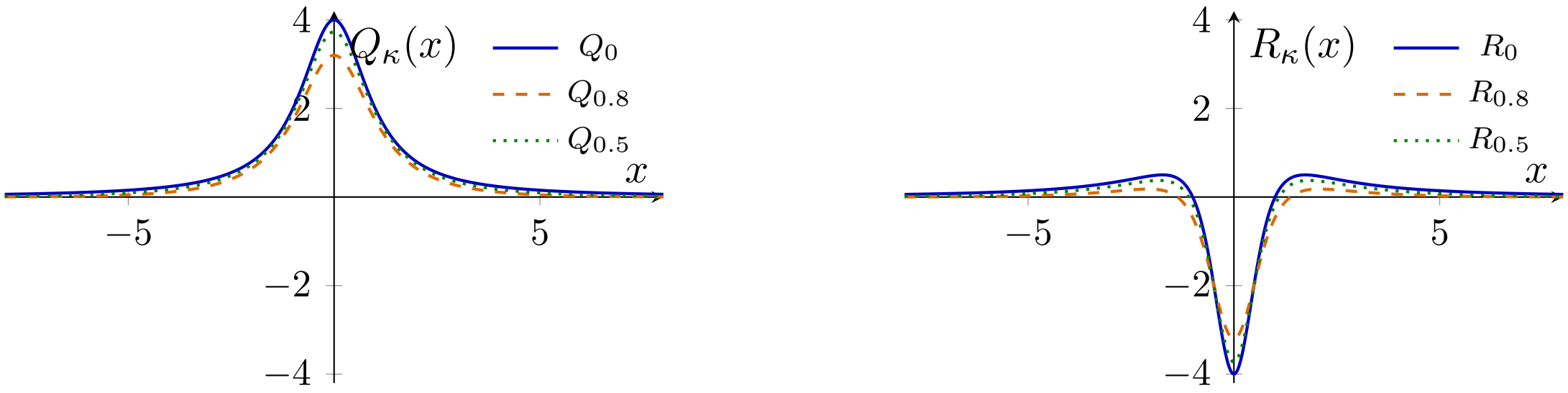
\begin{figure}[htbp]
 \centering
 \begin{subfigure}{0.48\textwidth}
  \centering
  \begin{tikzpicture}
   \begin{axis}[
    width=\textwidth,height=5cm,
    xmin=-8,xmax=8,ymin=-4.2,ymax=4.2,
    domain=-8:8,samples=401,
    axis lines=middle,
    xlabel={$x$},ylabel={$Q_\kappa(x)$},
    tick label style={font=\small},
    legend style={draw=none,fill=none,font=\scriptsize,at={(0.97,0.97)},anchor=north east,inner xsep=1pt,inner ysep=1pt,row sep=1pt}]
    \addplot[thick,blue!75!black] {4/(1+x^2)};
    \addlegendentry{$Q_0$}
    \addplot[thick,dashed,orange!85!black] {2*0.8^2/(cosh(0.8*x)-sqrt(1-0.8^2))};
    \addlegendentry{$Q_{0.8}$}
    \addplot[thick,dotted,green!50!black] {2*0.5^2/(cosh(0.5*x)-sqrt(1-0.5^2))};
    \addlegendentry{$Q_{0.5}$}
   \end{axis}
  \end{tikzpicture}
 \end{subfigure}\hfill
 \begin{subfigure}{0.48\textwidth}
  \centering
  \begin{tikzpicture}
   \begin{axis}[
    width=\textwidth,height=5cm,
    xmin=-8,xmax=8,ymin=-4.2,ymax=4.2,
    domain=-8:8,samples=401,
    axis lines=middle,
    xlabel={$x$},ylabel={$R_\kappa(x)$},
    tick label style={font=\small},
    legend style={draw=none,fill=none,font=\scriptsize,at={(0.97,0.97)},anchor=north east,inner xsep=1pt,inner ysep=1pt,row sep=1pt}]
    \addplot[thick,blue!75!black] {4*(x^2-1)/((1+x^2)^2)};
    \addlegendentry{$R_0$}
    \addplot[thick,dashed,orange!85!black] {2*0.8^2*(sqrt(1-0.8^2)*cosh(0.8*x)-1)/((cosh(0.8*x)-sqrt(1-0.8^2))^2)};
    \addlegendentry{$R_{0.8}$}
    \addplot[thick,dotted,green!50!black] {2*0.5^2*(sqrt(1-0.5^2)*cosh(0.5*x)-1)/((cosh(0.5*x)-sqrt(1-0.5^2))^2)};
    \addlegendentry{$R_{0.5}$}
   \end{axis}
  \end{tikzpicture}
 \end{subfigure}
 \caption{Profiles of the sonic and subsonic solitary waves for $\kappa\in\{0,0.8,0.5\}$.}
 \label{fig:sonic-subsonic-profiles}
\end{figure}
Although there is an extensive literature on solitary waves for the KBK system, this sonic soliton appears to have gone unnoticed.
To our knowledge, the sonic soliton first appeared as part of the family of algebraic solitary waves obtained by Gong, Shi, and Wang~\cite{GongShiWang2022}, and was subsequently identified explicitly by Li and Wang~\cite{LiWang2026} as an algebraically trivial endpoint of the solitary wave branch. However, its stability properties have not been investigated. One possible reason for this is that $\Phi_0$  seems to be a truly critical point for the dynamics of \eqref{eq:KBK}, as shown by the numerical simulation in Section~\ref{sec:numerics-sigma}.
The numerical experiments suggest that small perturbations of the sonic soliton can lead either to soliton resolution dynamics or to finite-time blow-up. 

The purpose of this paper is to provide a rigorous justification of these two phenomena by identifying, on the one hand, a well-prepared class of perturbations of $\Phi_0$ for which orbital stability holds and, on the other hand, a class of perturbations that leads to finite-time blow-up. The main novelty of our approach is to overcome the degeneracy of the sonic soliton by introducing a well-tailored variant of the conserved-action method,  including a penalization factor depending on the degeneracy rate.
For the blow-up result, we use a rational solution exhibited by Li and Wang~\cite{LiWang2026}, which allows us to construct a family of smooth initial data converging to the sonic soliton in every Sobolev norm, and whose solutions blow up in finite time.

\subsection{Stability of the sonic soliton on well-prepared sets}
We introduce the energy space  $X=H^1(\R)\times L^2(\R)$, as well as $X^2=H^2(\R)\times H^1(\R)$, endowed with the classical norms
\begin{equation}\label{X1X2}
 \norm{(v,h)}_X^2=\norm v_{H^1}^2+\norm h_2^2,\qquad
 \norm{(v,h)}_{X^2}^2=\norm v_{H^2}^2+\norm h_{H^1}^2.
\end{equation}
Concerning the Cauchy theory for \eqref{eq:KBK}, 
we recall the following result in \cite{Angulo1999}, which shows that the KBK system is locally well-posed in $X^2$.
Moreover, it establishes that a uniform bound on $\norm{U(t)}_X$ implies global existence. 

\begin{theorem}\label{thm:Cauchy}
Let $U_0\in X^2$. Then the Cauchy problem
\eqref{eq:KBK} admits a unique maximal solution
$U\in C((-T_-,T_+);X^2)$, $T_-,T_+\in(0,\infty].$
The solution depends continuously on the initial condition, in the sense that 
if $W\in C([0,T];X^2)$ is a
solution, then for every $\epsilon>0$ there
exists $\delta>0$ such that 
$
\|U_0-W(0)\|_{X^2}<\delta
$
then the corresponding solution exists
on $[0,T]$ and satisfies
$$
\sup_{0\leq t\leq T}
\|U(t)-W(t)\|_{X^2}<\epsilon.
$$
Also,  $\mathcal H$ and $\mathcal P$ are conserved on $(-T_{-},T_{+})$.
Moreover, the following global continuation criteria hold:
$
 \sup_{t\in[0,T_+)}\norm{U(t)}_X<\infty
 \quad\Longrightarrow\quad T_+=\infty,
$
and an analogous criterion holds for $T_+$.

\end{theorem}

The local well-posedness and continuous dependence
statements follow from \cite[Theorems~3.7 and~3.12]{Angulo1999},
while the global existence criterion is given in \cite[Theorem~5.3]{Angulo1999} and follows from the  conservation of a high order energy. 
We provide the correct expression for this functional in the Appendix~\ref{app:higher-conservation}.

\begin{figure}[htbp]
	\centering
		\begin{subfigure}{0.32\textwidth}
		\centering
		\begin{tikzpicture}
			\begin{axis}[width=0.93\textwidth,height=0.78\textwidth,domain=0:1,	samples=300,
				xlabel={$\kappa$},ylabel={$\cH(\Phi_\kappa)$},xmin=0, xmax=1,
				ymin=0, ymax=2.8,grid=none,	minor tick num=1,
				]
				\addplot[thick] {8*x^3/3};
			\end{axis}
		\end{tikzpicture}
		\caption{$\cH(\Phi_\kappa)$ as a function of $\kappa$.}
	\end{subfigure}
	\hfill
	\begin{subfigure}{0.32\textwidth}
		\centering
		\begin{tikzpicture}
			\begin{axis}[
				width=0.93\textwidth,
				height=0.78\textwidth,
				domain=0:1,
				samples=300,
				xlabel={$\kappa$},
				ylabel={$\cP(\Phi_\kappa)$},
				xmin=0, xmax=1,
				ymin=-12.8, ymax=-6.0,
				grid=none,
				minor tick num=1,
				]
				\addplot[thick]
				{-4*pi + 4*((pi/180)*asin(x) - x*sqrt(1-x^2))};
			\end{axis}
		\end{tikzpicture}
		\caption{$\cP(\Phi_\kappa)$ as a function of $\kappa$.}
	\end{subfigure}
	\hfill
	\begin{subfigure}{0.32\textwidth}
		\centering
		\begin{tikzpicture}
			\begin{axis}[
				width=0.93\textwidth,
				height=0.78\textwidth,
				domain=0:1,
				samples=300,
				xlabel={$\cP(\Phi_\kappa)$},
				ylabel={$\cH(\Phi_\kappa)$},
				xmin=-12.8, xmax=-6.0,
				ymin=0, ymax=2.8,
				grid=none,
				minor tick num=1,
				]
				\addplot[thick]
				(
				{-4*pi + 4*((pi/180)*asin(x) - x*sqrt(1-x^2))},
				{8*x^3/3}
				);
			\end{axis}
		\end{tikzpicture}
		\caption{$\cH(\Phi_\kappa)$ as a function of $\cP(\Phi_\kappa)$.}
	\end{subfigure}

	\caption{
		Hamiltonian and momentum along the solitary-wave family
		$\Phi_\kappa$.
	}
	\label{fig:HP-kappa}
\end{figure}
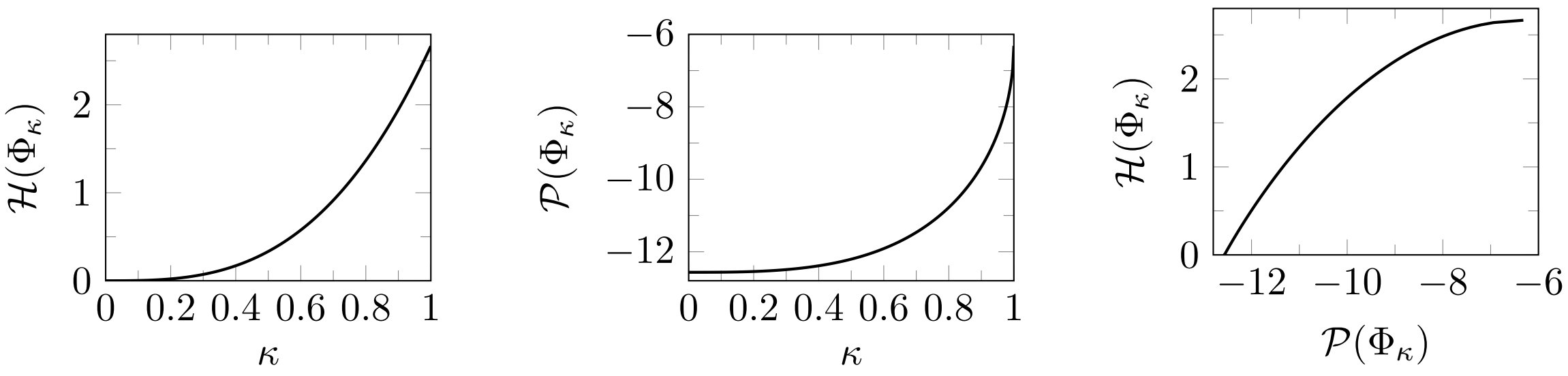

As mentioned above, the KBK system is Hamiltonian, with  energy and momentum given by
\begin{equation}\label{eq:HP}
 \cH(u,\eta)=\frac12\int_\R(u_x^2+u^2+u^2\eta+\eta^2)\dd,
 \qquad \cP(u,\eta)=\int_\R u\eta\dd,
\end{equation}
which are conserved for every $X^2$ solution.
We compute these quantities explicitly for the soliton branch $\Phi_\kappa$ in Lemma~\ref{lem:soliton-invariants}.
In particular, the sonic soliton attains the minimum of the Hamiltonian and the momentum across the branch $\kappa \mapsto \Phi_{\kappa}$, with
\begin{equation}
\cH(\Phi_0)=0, \quad 
\qquad \cP(\Phi_0)=-4\pi.
\end{equation}
In Figure~\ref{fig:HP-kappa}, we plot the Hamiltonian and momentum of the branch of solitons
$\Phi_{\kappa}=(Q_\kappa,R_\kappa)$, $\kappa \in [0,1)$, defined in \eqref{eq:profiles}--\eqref{eq:profiles:sonic}, as functions of $\kappa$ and of each other.  Both the Hamiltonian and the momentum are strictly increasing functions of $\kappa$. In particular, thanks to $m_\kappa' = 8\kappa^2/\omega_\kappa$, the momentum slope vanishes at the sonic endpoint $\kappa=0$.

In the sequel, we set  $\omega_\kappa=\sqrt{1-\kappa^2}$, for $\kappa\in[0,1]$.
As usual, the soliton $\Phi_\kappa$ is a critical point of the  action functional
\begin{equation}\label{action}
\cS_\kappa=\cH-\omega_\kappa\cP.    
\end{equation}
We mention now the two key elements used in the stability analysis of subsonic solitons in \cite{Angulo1999}. The first one  is the Vakhitov-Kolokolov criterion, which states that the slope of the momentum with respect to the speed must be negative.  Precisely, for $\omega\in (0,1)$, 
letting 
$$d(\omega)=\tilde \boH(\omega)-\omega \tilde \boP(\omega),
\quad \text{ with }
\tilde \boH(\omega)=\boH(\tilde \Phi_{\omega}) 
\text{ and }
\tilde \boP(\omega)=\boP(\tilde \Phi_{\omega}),
$$
one of the conditions of the Grillakis--Shatah--Strauss theory is that   
$d''(\omega_\kappa)>0$.
Since for the solitons we have the   Hamilton group relation 
$\tilde \boH'(\omega)=\omega \tilde \boP'(\omega)$, 
we conclude that 
\begin{equation}
\label{der:dc}
    d''(\omega_\kappa)=-\tilde \boP'(\omega_\kappa)=8\kappa, \quad \text {for }\omega_\kappa \in(0,1),
\end{equation}
where we used \eqref{eq:branch-momentum-derivative} for the equality.
Therefore, this condition degenerates at the sonic soliton with $\kappa=0$.

The second key element used in \cite{Angulo1999} is the spectral analysis of the Hessian of the action 
 $\cS_\kappa$ at $\Phi_\kappa$, which is given, for $\kappa\in[0,1]$, by
\begin{equation}\label{eq:full-Hessian-intro}
 \mathcal L_\kappa:=\cS_\kappa''(\Phi_\kappa)
 =
 \begin{pmatrix}
  -\partial_x^2+1+R_\kappa & \gamma_\kappa\\
  \gamma_\kappa & 1
 \end{pmatrix}, \quad \text{ where } \gamma_\kappa:=Q_\kappa-\omega_\kappa.
\end{equation}
Noticing that 
\begin{equation}\label{eq:full-Hessian-intro2}
\mathcal L_\kappa   =\mathbb T_\kappa^* \begin{pmatrix}L_\kappa&0\\0&1\end{pmatrix} \mathbb T_\kappa,
\quad \text{ with } \mathbb T_\kappa=\begin{pmatrix}1&0\\\gamma_\kappa&1\end{pmatrix},\quad L_\kappa=-\partial_x^2+1+R_\kappa-\gamma_\kappa^2,	
\end{equation}	
we check that 
 $\mathcal L_\kappa$ has exactly one
strictly negative eigenvalue, which is simple, that 
the eigenvalue zero is also simple, associated with the eigenfunction $\Phi_\kappa'$, and that the essential spectrum is given by 
$$
 \sigma_{\mathrm{ess}}(\mathcal L_\kappa)
 =
 [1-\omega_\kappa,1]\cup[1+\omega_\kappa,\infty),
\ \text{ and  also }\ 
\sigma_{\mathrm{ess}}(L_\kappa) = [\kappa^2,\infty).$$
We provide more details for $L_\kappa$ in   Lemma~\ref{lem:scalar-morse-index}.
 Therefore, the spectral gap of $\mathcal L_\kappa$ degenerates at the sonic limit.

To overcome the degeneracy of the sonic soliton, we introduce the following Lyapunov penalized action-momentum
 functional, which will control the distance of $U$ to the orbit of $\Phi_\kappa$ in $X$:
\begin{equation}\label{eq:lyapunov}
 \mathscr L_\kappa(U)=\cS_\kappa(U)-\cS_\kappa(\Phi_\kappa)
 +\frac{(\Delta_\kappa\cP(U))^2}{8\kappa}, \text{ where } \Delta_\kappa\cP(U):=\cP(U)-\cP(\Phi_\kappa).
\end{equation}
Notice that $\mathscr L_\kappa$ is conserved along the flow of \eqref{eq:KBK}, that $\mathscr L_\kappa(\Phi_\kappa)=0$, 
and that $\mathscr L_\kappa$ can be negative.

Using the standard notation for the translations $\tau_y f(x)=f(x-y)$, $x\in\R$, $y\in\R$,
we denote by $\cO_\kappa=\{\tau_y\Phi_\kappa:y\in\R\}$ the orbit of $\Phi_\kappa$, and set
$$
\dist_X(U,\cO_\kappa)=\inf_{y\in\R}\|U-\tau_y\Phi_\kappa\|_X.
$$

We can now introduce the set of well-prepared perturbations used in our stability result, as follows.  
For $\delta,\rho,q>0$ and $0<\kappa<1$, define the
well-prepared neighborhood
\begin{equation}\label{eq:local-stability-set}
\begin{aligned}
 \mathcal T_\kappa(\delta,\rho,q)=\bigl\{ &U=(u,\eta)\in X^2:\ 
 \text{ there exists } y\in\R\text{ such that}\\
& \|\tau_y U-\Phi_\kappa\|_X<\delta,\quad
 \|\tau_yu-Q_\kappa\|_\infty<\rho\kappa^2, \quad
 \mathscr L_\kappa(U)<q\kappa^5\bigr\}.
\end{aligned}
\end{equation}
Hence, our main stability result is the following.
\begin{theorem}\label{thm:main}
There exist constants $C,\kappa_0,\delta_0,\rho_0,q_0>0$
such that, for every $\kappa\in(0,\kappa_0]$ and
$U_0\in\mathcal T_\kappa(\delta_0,\rho_0,q_0)$,
the solution of \eqref{eq:KBK} with initial condition $U_0$ is global,
belongs to $C(\R;X^2)$, and satisfies
\begin{equation}\label{eq:trap}
 \sup_{t\in\R}\dist_X(U(t),\cO_\kappa)
 \leq\frac C\kappa\mathscr L_\kappa(U_0)^{1/2}.
\end{equation}
Moreover,
\begin{equation}\label{eq:sonic-relative}
 \sup_{t\in\R}\dist_X(U(t),\cO_0)
 \leq2\dist_X(U_0,\cO_0).
\end{equation}
\end{theorem}
The proof also yields, for any prescribed $A>1$, the more precise
bound with $A$ in place of $2$ after replacing $q_0$ by a smaller
constant depending on $A$.

The hypotheses in \eqref{eq:local-stability-set} imply
that $\mathscr L_\kappa(U)\geq0$ whenever
$\delta\leq\delta_0$, 
$\rho\leq\rho_0$, and $0<\kappa\leq\kappa_0$, as  seen from \eqref{eq:trap}.
For $U_0\in\mathcal T_\kappa(\delta_0,\rho_0,q)$,
where $q\leq q_0$ and $0<\kappa\leq\kappa_0$, we also obtain
$|\Delta_\kappa\cP(U_0)|\leq C\sqrt q\,\kappa^3$,  
and $
 c\kappa^{3/2}\leq\dist_X(U_0,\cO_0)\leq C\kappa^{3/2}
$
(see Corollary~\ref{geo:prop:momentum-distance}).
Thus, these well-prepared sets approach $\cO_0$ as $\kappa\to0$.

\paragraph{Ideas of the proof.}
The main idea in the proof of Theorem~\ref{thm:main}
is to use the factorization \eqref{eq:full-Hessian-intro2}
to deal separately with the two degeneracies described above.
Indeed, denoting by $B_\kappa$ and $b_\kappa$ the quadratic
forms associated with $\mathcal L_\kappa$ and $L_\kappa$,
respectively, we will show that
(see \eqref{eq:full-tangent-negative} and
\eqref{eq:scalar-tangent-negative})
\[
 B_\kappa[\dot\Phi_\kappa]=-8\kappa,\qquad
 b_\kappa[\dot Q_\kappa]=-8\kappa-\norm{Q_\kappa}_2^2
 \to-8\pi,\quad\text{as }\kappa\to0.
\]
Here $\dot\Phi_\kappa$ denotes the derivative of the soliton
with respect to its speed.
Hence, in contrast with the full Hessian, the scalar form
has a negative direction which does not degenerate.
However, from the expression for $\dot Q_0$ in \eqref{dot:Q0},
we see that it does not decay at infinity.
We overcome this difficulty by introducing the weighted
spaces $\boH_\kappa$ associated with the norms
\[
 \norm z_\kappa^2=\norm{z'}_2^2+\kappa^2\norm z_2^2
 +\norm{\sqrt{Q_\kappa}z}_2^2,\quad \fa\kappa\in[0,1).
\]
These spaces allow us to establish, by a compactness argument,
the uniform coercivity estimate in
Proposition~\ref{prop:uniform}.

To control the full perturbation $V=(v,h)$,
we use the linear functional
\begin{equation}\label{eq:momentum-derivative}
 \ell_\kappa(V)=d\cP(\Phi_\kappa)[V]
 =\ip{\cP'(\Phi_\kappa)}{V},
 \qquad \cP'(\Phi_\kappa)=(R_\kappa,Q_\kappa),
 \quad V\in X.
\end{equation}
Since $\ell_\kappa(\dot\Phi_\kappa)=-8\kappa$, the
penalization needed to control the direction
$\dot\Phi_\kappa$ is of order $\kappa^{-1}$.
This motivates the choice of the penalized Hessian
\[
 \widetilde B_\kappa[V]=B_\kappa[V]
 +\frac{\ell_\kappa(V)^2}{4\kappa},
\]
which is the Hessian of $\mathscr L_\kappa$ at $\Phi_\kappa$.
Using the scalar coercivity estimate and completing
the squares, we obtain the identity
\eqref{eq:direct-square} in Proposition~\ref{prop:square}.
After eliminating the translation mode, this identity
allows us to control $\norm V_X$ and $\norm v_\infty$
in terms of $\widetilde B_\kappa[V]^{1/2}$, with respective
losses of $\kappa^{-1}$ and $\kappa^{-1/2}$.

To extend these estimates to the nonlinear functional
$\mathscr L_\kappa$, we introduce in Proposition~\ref{prop:nonlinear-coercivity}
 a modified perturbation
$V^\sharp$ such that
$\ell_\kappa(V^\sharp)=\Delta_\kappa\cP(\Phi_\kappa+V)$.
This allows us to deal with the singular penalization
term without introducing additional losses in $\kappa$.
Finally, the power $\kappa^5$ in the third condition of
\eqref{eq:local-stability-set} follows from the two losses
in the coercivity estimates.
Indeed, if $\mathscr L_\kappa(U_0)<q\kappa^5$, the nonlinear
coercivity estimate and the conservation of
$\mathscr L_\kappa$ yield, after modulation,
\[
 \norm{V(t)}_X\leq C\sqrt q\,\kappa^{3/2},\qquad
 \norm{v(t)}_\infty\leq C\sqrt q\,\kappa^2,
\]
as long as the hypotheses of
Proposition~\ref{prop:nonlinear-coercivity} hold.
For $q$ sufficiently small, these estimates allow us
to close the argument by continuity.
Moreover, since the distance between $\cO_\kappa$
and $\cO_0$ is of order $\kappa^{3/2}$
as shown in Lemma~\ref{lem:separation}, 
the estimate in \eqref{eq:trap}
allows us to deduce  \eqref{eq:sonic-relative}.

\subsection{Finite-time blow-up solution and orbital instability}
\label{subsec:blow-up}

\begin{figure}[H]
\centering
\begin{subfigure}{0.48\textwidth}
 \centering
 \begin{tikzpicture}
 \begin{axis}[
  width=\textwidth,height=5cm,
  xmin=-5,xmax=5,domain=-5:5,samples=301,
  axis lines=middle,
  ylabel={$u^a(x)$},
  xlabel={$x$},
  ylabel style={yshift=6pt},
  tick label style={font=\small}]
 \addplot[thick,blue!75!black] {12*x*(x^3-2)/((x^3+1)^2+9*x^4)};
 \end{axis}
 \end{tikzpicture}
\end{subfigure}\hfill
\begin{subfigure}{0.48\textwidth}
 \centering
 \begin{tikzpicture}
 \begin{axis}[
  width=\textwidth,height=5cm,
  xmin=-5,xmax=5,domain=-5:5,samples=301,
  axis lines=middle,
  ylabel={$\eta^a(x)$},
ylabel style={xshift=-10pt, yshift=18pt},
  xlabel={$x$},
  tick label style={font=\small}]
 \addplot[thick,red!75!black]
 {12*x*(x^5*(x^4+9*x^2+54)+18*x^4-3*x*(x^2+6)-2)
 /(((x^3+1)^2+9*x^4)^2)};
 \end{axis}
 \end{tikzpicture}
\end{subfigure}
\caption{The two components of the rational KBK solution $\Psi^a=(u^a,\eta^a)$ with $a=1$, at
$t=0$.}
\label{bu:fig:rational-profiles}
\end{figure}
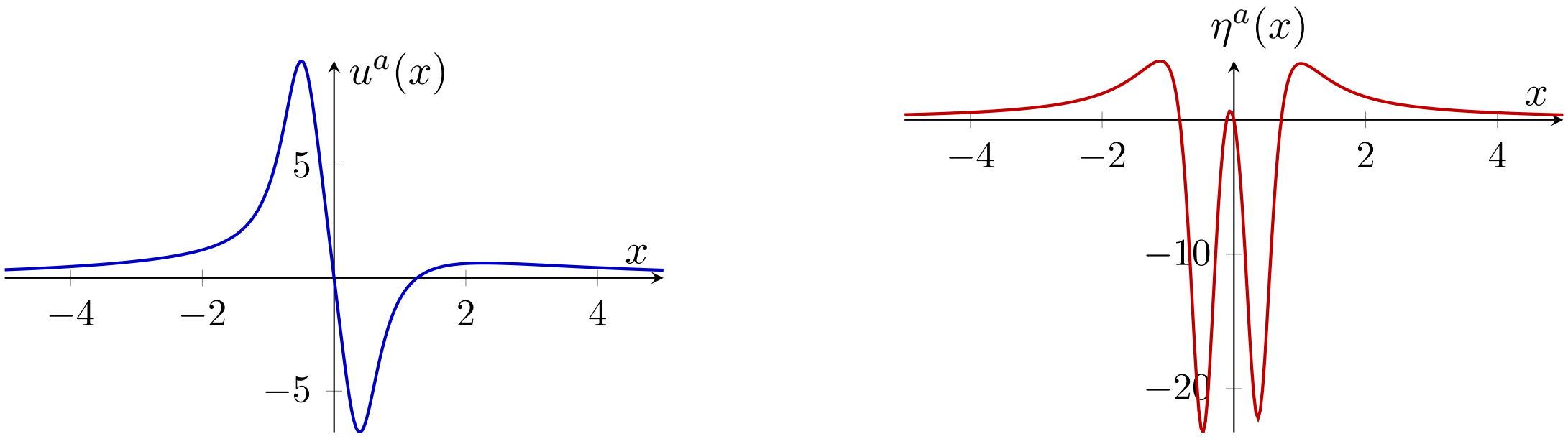

We use the following rational solution for our KBK system \eqref{eq:KBK}, given by  Li and
Wang in \cite{LiWang2026},  obtained by a Darboux
transformation. For $a>0$, we put 
\begin{equation}\label{bu:eq:parameters}
 T_a=\frac{a^3}{6},\quad b_a=a-a^{-1},\quad
 \rho_a(t)=a^3-6t,\quad y=x-t-b_a,\quad
 D_a(t,x)=(y^3+\rho_a(t))^2+9y^4.
\end{equation}
In this manner, the following rational function is a  solution of \eqref{eq:KBK} on $(-\infty,T_a)\times\R$:
\begin{equation}\label{bu:eq:real-rational-fields}
\begin{aligned}
 u^a(t,x)&=\frac{12y(y^3-2\rho_a(t))}{D_a(t,x)},\\
 \eta^a(t,x)&=\frac{12y}{D_a(t,x)^2}
 \bigl[y^5(y^4+9y^2+54)+18\rho_a(t)y^4
 -3\rho_a(t)^2y(y^2+6)-2\rho_a(t)^3\bigr].
\end{aligned}
\end{equation}
We plot these rational functions in Figure~\ref{bu:fig:rational-profiles}. 
Moreover, this solution has an exact decomposition into translated and rescaled
copies of the sonic profiles $\Phi_0=(Q_0,R_0)$. Indeed, 
we will show in Section~\ref{sec:blowup-instability} that there are functions
 $c_j,\lambda_j:(-\infty,T_a)\to\R$, with $\lambda_j>0$, $j=1,2,3$, and
 $(\sigma_1,\sigma_2,\sigma_3)=(1,-1,1)$, such that 
 the rational solution can be exactly decomposed as:
\begin{equation}\label{bu:eq:sonic-decomposition}
\begin{aligned}
 u^a(t,x)&=\sum_{j=1}^3\frac{\sigma_j}{\lambda_j(t)}
 Q_0\left(\frac{x-c_j(t)}{\lambda_j(t)}\right),\quad 
 \eta^a(t,x)&=\sum_{j=1}^3\frac1{\lambda_j(t)^2}
 R_0\left(\frac{x-c_j(t)}{\lambda_j(t)}\right),
 \quad\text{ for }t<T_a.
\end{aligned}
\end{equation}

Using this rational family, we can now state the blow-up result
for initial data arbitrarily close to the sonic soliton,
which also establishes its orbital instability.
\begin{theorem}
\label{bu:thm:explicit}
Let $m\in\N$, $a>0$ and   $\Psi^a=(u^a,\eta^a)$ be the rational solution defined above, and set 
$\Psi_0^a=\Psi^a(0)$. Then the following assertions hold.
\begin{enumerate}[label=\textup{(\roman*)}]
\item $\Psi^a=(u^a,\eta^a)$ is a smooth solution of \eqref{eq:KBK} on
$(-\infty,T_a)\times\R$, and 
$
 \Psi^a\in C((-\infty,T_a);H^m\times H^m). 
$
The maximal forward $X^2$ existence time of $\Psi_0^a$ is exactly $T_a$, 
and, for $t\in (-\infty,T_a)$:
\begin{equation}\label{bu:eq:critical-invariants}
 \cH(\Psi^a(t))=0,\quad \cP(\Psi^a(t))=-4\pi, 
\quad   \int_\R u^a(t,x)\,dx=4\pi,\quad
 \int_\R\eta^a(t,x)\,dx=0.
\end{equation}
\item There are constants
$a_0,C_m>0$ such that
\begin{equation}\label{bu:eq:initial-close}
 \norm{\Psi_0^a-\Phi_0}_{H^m\times H^m}\leq C_m a^{-3/2}
 \qquad \text{ for }a\geq a_0.
\end{equation}
\item Setting $\tau=T_a-t$ and $x_c(t)=t+b_a$, we have,
as $t\uparrow T_a$,
\begin{equation}\label{bu:eq:core-convergence}
 \begin{gathered}
\bigl(\sqrt\tau\,u^a(t,x_c(t)+\sqrt\tau\,\cdot),       \tau\eta^a(t,x_c(t)+\sqrt\tau\,\cdot)\bigr)\to(U_*,N_*)\
 \text{in }H^m(\R)\times H^m(\R).\end{gathered}
\end{equation}
 where
\begin{equation}\label{bu:eq:singular-core}
\begin{aligned}
 U_*(z)&=Q_0(z+1)-Q_0(z-1)=-\frac{16z}{z^4+4},\\
 N_*(z)&=R_0(z+1)+R_0(z-1)=\frac{8z^2(z^4-12)}{(z^4+4)^2}.
\end{aligned}
\end{equation}
Also, the blow-up rate in the energy space is given by
\begin{equation}\label{bu:eq:energy-blowup}
 \lim_{t\uparrow T_a}(T_a-t)^{3/4}\norm{\Psi^a(t)}_X
 =\bigl(\norm{U_*'}_2^2+\norm{N_*}_2^2\bigr)^{1/2}>0.
\end{equation}
\end{enumerate}
In particular, $\Phi_0$
is strongly unstable in the energy space. More precisely,
for every $\varepsilon>0$ there is a smooth function $\Psi_0\in X^2$
such that $\norm{\Psi_0-\Phi_0}_{X^2}<\varepsilon$, and the associated  solution of \eqref{eq:KBK}  blows up in finite
positive time.
\end{theorem}
\begin{remark}
The last two integrals in \eqref{bu:eq:critical-invariants} 
are related to the fact that 
\begin{equation}
\label{Q0R0}
    \int_\R Q_0(x)\,dx=4\pi,\text{ and }
 \int_\R R_0(x)\,dx=0,
\end{equation}
because of \eqref{eq:profiles:sonic}. 
  We can also rewrite the convergence in \eqref{bu:eq:core-convergence} in the self-similar form:
  \begin{equation}\label{bu:eq:selfsimilar-form}
 \begin{aligned}
 u^a(t,x)&=\frac1{\sqrt{T_a-t}}
 \left[U_*\!\left(\frac{x-x_c(t)}{\sqrt{T_a-t}}\right)
       +r_u\!\left(t,\frac{x-x_c(t)}{\sqrt{T_a-t}}\right)\right],\\
 \eta^a(t,x)&=\frac1{T_a-t}
 \left[N_*\!\left(\frac{x-x_c(t)}{\sqrt{T_a-t}}\right)
       +r_\eta\!\left(t,\frac{x-x_c(t)}{\sqrt{T_a-t}}\right)\right],
 \end{aligned}
\end{equation}
where $\norm{r_u(t,\cdot)}_{H^m}+\norm{r_\eta(t,\cdot)}_{H^m}\to0$
 as $t\uparrow T_a$, for every integer $m\geq0$.
\end{remark}

The rational solution $\Psi^a$ constructed above also provides an explicit example to show, in some
 sense, the sharpness of the well-prepared set $\mathcal T_\kappa(\delta_0,\rho_0,q)$ used in Theorem~\ref{thm:main},
 as follows.

\begin{lemma}
\label{bu:lem:quantitative-proximity}
Let $\Psi_0^{a_\kappa
}=(u_0^{a_\kappa},\eta_0^{a_\kappa})$ be the initial
data of Theorem~\ref{bu:thm:explicit}, with $a_\kappa=\kappa^{-2}$.
Then, as $\kappa\to0^+,$
\begin{equation}\label{bu:eq:quantitative-lyapunov}
\mathscr L_\kappa(\Psi_0^{a_\kappa})
=\frac{16}{45}\kappa^5+O(\kappa^7)
\end{equation}
and
\begin{equation}\label{bu:eq:quantitative-X}
\|\Psi_0^{a_\kappa}-\Phi_\kappa\|_X
\leq O(\kappa^{3/2}),
\qquad 
\kappa^2 <\| u_0^{a_\kappa}-Q_\kappa\|_\infty \leq \kappa^2+O(\kappa^3),
\end{equation}
\end{lemma}
In particular, for every $\delta>0$, $\rho>1$ and $q>16/45$,
Lemma~\ref{bu:lem:quantitative-proximity}
shows that there exists $\kappa_1>0$
such that $\Psi_0^{a_\kappa}\in\mathcal T_\kappa(\delta,\rho,q)$ for every
$0<\kappa<\kappa_1$, 
taking $\tau_y=\textup{id}$. Hence, $\rho_0>1$ and $q_0>\frac{16}{45}$ cannot both hold
in Theorem~\ref{thm:main}.

Finally, using the rational solution $\Psi^a$, we show
that the sonic soliton is not a local minimizer of the
energy at fixed momentum.
\begin{proposition}
\label{bu:prop:non-minimality}
There exist $\widetilde\Psi_0^a\in X^2$, $a>0$, such that, as $a\to+\infty$,
\begin{equation}\label{bu:eq:nonminimal-data}
 \widetilde\Psi_0^a\to\Phi_0\quad\text{in }X^2,
 \qquad \cP(\widetilde\Psi_0^a)=\cP(\Phi_0),\qquad
 \cH(\widetilde\Psi_0^a)<\cH(\Phi_0).
\end{equation}
In particular, $\Phi_0$ is not a local minimizer of $\cH$ under
 the constraint $\cP=\cP(\Phi_0)$, even in the $X^2$ topology.
Furthermore, for every $\varepsilon>0$ and $M>0$ there is 
$U_0\in X^2$ such that 
$$
 \|U_0-\Phi_0\|_{X^2}<\varepsilon,\qquad
 \cP(U_0)=\cP(\Phi_0),\qquad
 \cH(U_0)<\cH(\Phi_0),
$$
whose solution exists up to a time $t_*>0$ and satisfies
$\dist_X(U(t_*),\cO_0)>M$.
\end{proposition}

\paragraph{Related results.}
\label{sec:related-endpoints}

The KBK system is one member of the $abcd$ family introduced by Bona, Chen and Saut \cite{BCS1,BCS2} as a systematic extension of the original model of Boussinesq. These systems were rigorously justified as approximations of the water waves problem by Bona, Colin and Lannes \cite{BCL} and by Alvarez-Samaniego and Lannes \cite{ASL}. Existence of solutions on the long time scales that are relevant for this approximation was proved in \cite{MSZ2012,SX,SWX,Burtea2016}, and the strongly dispersive two-dimensional case was treated in \cite{LPS}. Global results for large data are rare. The best known one is due to Schonbek \cite{Schonbek} and Amick \cite{Amick}, for a version of the original Boussinesq system and under a non-cavitation condition. Not every choice of parameters gives a well-posed problem; see \cite{CL2013,KwakMaulen} for ill-posedness results. For the KBK system itself, its integrable structure and many open questions, we refer to the survey of Klein and Saut \cite{KleinSaut}, to the monograph \cite{KleinSaut2}, and to the recent numerical study of the two-dimensional model in \cite{GKSS}.

Much less is known about singularity formation in $abcd$ systems. Bona and Chen \cite{BC2016} gave numerical evidence of blow-up for a BBM--BBM system, and Bae and Granero-Belinch\'on \cite{BGB} described a possible scenario for it. 
In Theorem~\ref{bu:thm:explicit}, the blow-up solutions are
explicit, which allows us to compute both the blow-up profile
and the blow-up rate. They come from the rational solutions of the integrable hierarchy. Rational solutions of KBK-type systems have a long history; see Nakamura and Hirota \cite{NakamuraHirota1985}, Sachs \cite{Sachs1988} and Clarkson \cite{Clarkson2009}, and more recently \cite{GongShiWang2022,LiWang2026}. As far as we know, they had not been used before to describe the dynamics near a solitary wave.

Solitary waves of $abcd$ systems have been constructed in several regimes. In the Hamiltonian case, ground states were obtained by Bao, Chen and Liu \cite{BCL0} by variational methods; see also \cite{Chen1998,CNS1,CNS2,Oliveira} for other existence results and explicit examples, and Hakkaev, Stanislavova and Stefanov \cite{HSS} for their spectral stability. The persistence of stable $abcd$ solitary waves over a slowly varying bottom was studied in \cite{DGMMP2}. For the KBK system, the orbital stability of the subsonic branch goes back to Angulo Pava \cite{Angulo1999}. Asymptotic stability was proved by Zheng, Guo and Xiao \cite{ZhengGuoXiao2026} for speeds in $(-1,-1/2)$, and by Maul\'en and Mu\~noz \cite{MaulenMunozKBK2026} for speeds in $(-1,c^{\ast})$, for some $0<c^\ast<1$. Both results are far from the sonic speed, and none of these works considers the endpoint $\omega=1$. The present paper deals precisely with this endpoint, where the soliton loses its exponential decay and the two ingredients of the classical theory, the spectral gap and the slope condition, fail at the same time.

The solitary waves above are the only obstruction to decay that is known in the energy space. For small solutions of the Hamiltonian $abcd$ system in one dimension, decay to zero in growing regions of space was proved in \cite{Kwak1} and improved in \cite{Kwak2}. The case of an uneven bottom was treated in \cite{MMP}, and the two-dimensional radial case in \cite{Kwak3}. These results are based on virial identities, in the spirit of the scattering result for Boussinesq equations in \cite{MPP2018}. They concern solutions that are small in the energy space, a regime that is very different from the one studied here.

Examples of unstable solitary waves arising as limits of
orbitally stable ones are also known for other dispersive equations. For the generalized good Boussinesq equation
\[
v_{tt}-v_{xx}+(v_{xx}+|v|^{p}v)_{xx}=0,\qquad 0<p<4,
\]
Bona and Sachs \cite{BonaSachs1988} proved orbital stability for $p/4<c^2<1$, while Li, Ohta, Wu and Xue \cite{LiOhtaWuXue2020} proved instability at the critical speed $c^2=p/4$; see also Liu \cite{Liu1995} for instability and blow-up below this speed. There is, however, an important difference with our problem: the critical wave at $c^2=p/4$ decays exponentially, and it is not an endpoint of the branch since solitary waves exist on both sides of it. For the generalized KdV equation, Comech, Cuccagna, and Pelinovsky \cite{ComechCuccagnaPelinovsky2007} proved nonlinear instability at a critical speed in a situation where the linearized operator has no growing mode. General results on stability and instability in degenerate Hamiltonian problems, where the standard slope condition vanishes, can be found in \cite{ComechPelinovsky2003,Maeda2012}. In our case the degeneracy is stronger, because the essential spectrum of the Hessian also reaches zero. The weighted spaces that we use to handle this second difficulty are inspired by the work of Gravejat and Smets \cite{gravejat-smets} on the black soliton of the Gross--Pitaevskii equation; see also \cite{BethuelGravejatSmets2014}.

Even if a solitary wave is unstable, some perturbations may still lead to stable behavior. This has been studied for nonlinear Schr\"odinger equations by Schlag \cite{Schlag2009} and Marzuola \cite{Marzuola2010}, and for the generalized good Boussinesq equation by Maul\'en \cite{Maulen2023}, who constructed a manifold of data around the unstable standing wave for which the solution converges locally to it. Theorem~\ref{thm:main} has a similar flavor, with two differences. First, the sets of well-prepared data are described by the explicit conditions \eqref{eq:local-stability-set}, and not by an abstract construction. Second, they are not placed around $\Phi_0$ itself but around the nearby subsonic solitons $\Phi_\kappa$, and what we obtain is the relative bound \eqref{eq:sonic-relative} for all times. By Corollary~\ref{geo:prop:momentum-distance}, the momentum of these data is strictly larger than that of $\Phi_0$, and the excess is comparable to the square of the distance to $\mathcal O_0$. Theorem~\ref{bu:thm:explicit} and Proposition~\ref{bu:prop:non-minimality} show that this picture changes completely when the momentum is equal to that of $\Phi_0$.

 Finally, let us recall some results concerning the asymptotic stability. For Boussinesq-type models, the first results are due to Pego and Weinstein \cite{PW2}, at the linear level. In the nonlinear setting, the virial approach of Martel and Merle for gKdV \cite{MM1,MMnon,MartelMerle2008} and of Kowalczyk, Martel and Mu\~noz for kinks \cite{KMM2017} has been adapted to several models of Boussinesq type: the fourth order $\phi^4$ kink \cite{MaMu} and the stable solitary waves of the good Boussinesq equation \cite{MaulenMunoz2025}, a result that was recently extended to the full range of stable speeds in \cite{BCSM2026}. For dark solitons of the Gross--Pitaevskii equation, see \cite{BGS2015}. Whether the subsonic KBK solitons $\Phi_\kappa$ with $\kappa$ small are asymptotically stable, and whether the solutions of Theorem~\ref{thm:main} converge locally to one of them, are interesting open questions.

\paragraph{Organization of the paper.}
Sections~\ref{sec:spectral}--\ref{sec:closing} are devoted
to the proof of Theorem~\ref{thm:main}.
In Sections~\ref{sec:spectral} and \ref{sec:coercivity},
we study the spectral properties of the Hessian and establish
a uniform coercivity estimate in a weighted space.
In Section~\ref{sec:square}, we obtain coercivity estimates
for the penalized Hessian, which are extended to the nonlinear
functional $\mathscr L_\kappa$ in Section~\ref{sec:closing}.

In Section~\ref{sec:blowup-instability}, we study the rational
solution $\Psi^a$ and prove Theorem~\ref{bu:thm:explicit},
Lemma~\ref{bu:lem:quantitative-proximity} and
Proposition~\ref{bu:prop:non-minimality}.

Finally, in Section~\ref{sec:numerics-sigma}, we study numerically
the evolution of a family of perturbations of the sonic soliton.

\paragraph{Notations.}
 We write $\|\cdot\|_2$ and $\|\cdot\|_\infty$ for the norms of $L^2(\mathbb{R})$ and $L^\infty(\mathbb{R})$, and for every integer $m\geq0$, we use
\[
\|f\|_{H^m}^2=\sum_{j=0}^m\|\partial_x^jf\|_2^2 .
\]
The bracket $\langle\cdot,\cdot\rangle$ denotes the $L^2$ scalar product, for scalar functions and for pairs of functions, and also the duality pairings that extend it. A prime denotes the derivative with respect to $x$, while  a dot, as in $\dot Q_\kappa$, always denotes the derivative with respect to the speed $\omega$.
Finally, $c$ and $C$ denote positive constants that may change from line to line. 

\section{Spectral properties in the weighted space}\label{sec:spectral}
Let us fix $\kappa\in [0,1)$, and $\omega_\kappa=\sqrt{1-\kappa^2}$.
The quadratic  form of the Hessian $\mathcal L_\kappa$ in \eqref{eq:full-Hessian-intro} is given by, for $V=(v,h) \in C_c^\infty(\R)\times C_c^\infty(\R)$,
\begin{equation}\label{eq:quadratic}
 \begin{aligned}
 B_\kappa[V]
=\left\langle
\mathcal L_\kappa\binom{v}{h},
\binom{v}{h}
\right\rangle
 =
 \int_\R
 \bigl(v_x^2+(1+R_\kappa)v^2+2\gamma_\kappa vh+h^2\bigr)\dd,
 \  \gamma_\kappa=Q_\kappa-\omega_\kappa.
 \end{aligned}
\end{equation}
Hence, for $\abs{x}$ large enough,  $B_\kappa[V]$ behaves like
$\|v_x\|_{2}^2
+\|h-\omega_\kappa v\|_{2}^2
+\kappa^2\|v\|_{2}^2,$
which shows that at the sonic speed $\omega_\kappa=1$ the $L^2$
control degenerates along the direction $h=v$. 
In view of \eqref{eq:full-Hessian-intro2}, it will be useful to introduce  the {\em triangular variables}
\begin{equation}\label{triangular}
(v,\xi)= \mathbb T_\kappa(v,h),   \qquad \xi:=h+\gamma_\kappa v. 
\end{equation}
Notice that the bilinear form associated with $L_\kappa=-\partial_x^2+\kappa^2+3R_\kappa$ is
\begin{equation}\label{def:bk}
  b_\kappa[v,w]
 :=\ip{L_\kappa v}{w}=\int_\R\bigl(v_xw_x+(\kappa^2+3R_\kappa)vw\bigr)\,dx,    \quad \text{ for } v,w\in C_c^\infty(\R).
\end{equation}
so that in the triangular variables, and completing the square, we get
\begin{equation}\label{eq:Schur-intro2}
 B_\kappa[V]
 =b_\kappa[v]+\norm{\xi}_2^2, \quad \text{ for }  (v,\xi)=\mathbb T_\kappa (v,h),
 \end{equation}
where, as usual, $b_\kappa[v]:=b_\kappa[v,v]$.

To establish the orbital stability, we need to obtain a coercivity estimate for the quadratic form $B_\kappa$ on an appropriate subspace.
As mentioned above, $\Phi_\kappa'$ lies in the kernel of $\mathcal L_\kappa$, and then
\begin{equation}
\ip{\boL_\kappa \Phi_\kappa'}{\Phi_\kappa'} =B_\kappa[\Phi_\kappa']=0,
\end{equation}
implying that $\Phi_\kappa'$ is a zero mode of the quadratic form $B_\kappa$.
To obtain a second mode, providing a negative direction
for the Hessian, we consider the tangent vector to the
soliton branch
$\omega\in(0,1]\mapsto\widetilde\Phi_\omega$
in \eqref{eq:profiles:0}, parameterized by the speed
$\omega$. For $0<\kappa<1$, we define
$$
\dot\Phi_\kappa=(\dot Q_\kappa,\dot R_\kappa),
\qquad
\dot Q_\kappa
:=\partial_\omega\widetilde Q_\omega
\big|_{\omega=\omega_\kappa},
\qquad
\dot R_\kappa
:=\partial_\omega\widetilde R_\omega
\big|_{\omega=\omega_\kappa},
$$
where $\omega_\kappa=\sqrt{1-\kappa^2}$ and the
dot always denotes differentiation with respect
to the speed $\omega$.
By differentiating the explicit profile for $Q_\kappa$ in \eqref{eq:profiles:0}, we obtain, for $0<\kappa<1$,
\begin{equation}\label{eq:scaled-psi}
\dot Q_\kappa(x)=d_\kappa(\kappa x),
\qquad
d_\kappa(y):=
\frac{2\bigl(
(1-\omega_\kappa)^2+
\omega_\kappa[
y\sinh y-2(\cosh y-1)]
\bigr)}
{(\cosh y-\omega_\kappa)^2}.
\end{equation}
Furthermore, differentiating
$R_\kappa=\omega_\kappa Q_\kappa
-Q_\kappa^2/2$
with respect to the speed gives
\begin{equation}\label{eq:scaled-R}
\dot R_\kappa
=Q_\kappa-(Q_\kappa-\omega_\kappa)\dot Q_\kappa
=Q_\kappa-\gamma_\kappa \dot Q_\kappa.
\end{equation}
At the sonic endpoint, corresponding to $\omega=1$, we 
define $\dot Q_0(x)$ and $\dot R_0(x)$ as the limits of $\dot Q_\kappa(x)$ and $\dot R_\kappa(x)$ as $\kappa\to 0^+$, 
so that, we get 
\begin{equation}\label{dot:Q0}
\dot Q_0(x)
=\frac{2(x^4+3)}{3(1+x^2)^2},
\qquad
\dot R_0=Q_0+(1-Q_0)\dot Q_0=\frac{2(x^6+3x^4+15x^2-3)}{3(1+x^2)^3}.
\end{equation}

The derivation of these formulas and further estimates on
$\dot\Phi_\kappa$, including its convergence in $C^2_{\rm loc}(\R)\times C^2_{\rm loc}(\R)$
as $\kappa\to0^+$, are given in Lemma~\ref{lem:tangent}.
Notice that $\dot Q_\kappa$ and $\dot R_\kappa$ have exponential decay as $|x|\to\infty$ for every $\kappa\in(0,1)$, 
but  $\dot Q_0$ and $\dot R_0$ tend to $2/3$ as $|x|\to\infty$, so $\dot Q_0$ and $\dot R_0$ are not in $L^2(\R)$.
We interpret this as a  singular behavior at the sonic limit $\kappa\to0^+$.

To see that  $\dot \Phi_\kappa$ provides a negative direction, we differentiate the Euler--Lagrange equation
$\boH'(\tilde \Phi_\omega)-\omega \boP'(\tilde \Phi_\omega)=0$
 with respect to $\omega\in (0,1)$, to obtain
 $$\boH''(\tilde \Phi_\omega)\partial_\omega \tilde \Phi_\omega-\boP'(\tilde \Phi_\omega)-\omega \boP''(\tilde \Phi_\omega)\partial_\omega \tilde \Phi_\omega=0.$$
Therefore, recalling that $\boL_\kappa=\boS_\kappa''$, we get
\begin{equation}\label{eq:branch-Jordan-intro}
 \mathcal L_\kappa\dot\Phi_\kappa=\cP'(\Phi_\kappa), \quad \text{ for all } \kappa\in [0,1).
\end{equation}
The case $\kappa=0$ in \eqref{eq:branch-Jordan-intro} is obtained by passing to the limit $\kappa\downarrow 0$,
and is understood in the sense of distributions, since $\dot\Phi_0\notin L^2(\R)$.

In conclusion,  \eqref{eq:branch-Jordan-intro} and the explicit
momentum derivative in \eqref{eq:branch-momentum-derivative}, yield
\begin{equation}\label{eq:full-tangent-negative}
\begin{aligned}
B_\kappa[\dot\Phi_\kappa]
=\langle\mathcal L_\kappa\dot\Phi_\kappa,
\dot\Phi_\kappa\rangle
=\langle\mathcal P'(\Phi_\kappa),
\dot\Phi_\kappa\rangle
=\left.\frac{d}{d\omega}
\mathcal P(\widetilde\Phi_\omega)
\right|_{\omega=\omega_\kappa}
=-8\kappa<0, \quad \text{for all } \kappa\in(0,1),
\end{aligned}
\end{equation}
so the tangent vector $\dot\Phi_\kappa$ gives a strictly negative
direction for the Hessian $B_\kappa$, but it degenerates as $\kappa\to 0$.

Thankfully, the decomposition in \eqref{eq:Schur-intro2} allows us to avoid this degeneracy. Indeed, 
using \eqref{eq:scaled-R}, we see that
\begin{equation}\label{eq:scalar-full-tangent}
 B_\kappa[\dot\Phi_\kappa]=b_\kappa[\dot Q_\kappa]
 +\|Q_\kappa\|_2^2,
 \qquad 0<\kappa<1.
\end{equation}
Since $\|Q_\kappa\|_2^2\to8\pi$ as $\kappa\to0^+$ by \eqref{eq:majorants},
we conclude that $\dot Q_\kappa$ formally yields a negative direction for $b_\kappa$, 
 uniformly as $\kappa\to 0^+$. 
 To make this rigorous, we overcome the fact that $\dot Q_0$ does not decay to zero at infinity, by introducing the 
 following weighted Sobolev spaces, 
 in the spirit of \cite{gravejat-smets}, for studying solitons of the Gross--Pitaevskii equation.

We  define the weighted norm 
\begin{equation}\label{eq:scalar-notation}
 \begin{gathered}
  \|z\|_\kappa^2=\int_\R(z_x^2+\kappa^2z^2+Q_\kappa z^2)\dd,\, \quad \text{ for }\kappa\in[0,1],
  \end{gathered}
\end{equation}
as well as the associated space $\boH_\kappa(\R)$, defined as the completion of $C_c^\infty(\R)$ with respect to the norm $\|\cdot\|_\kappa$.
It is simple to check that this norm is 
 equivalent to the usual norm of $H^1(\R)$, so that 
$\boH_\kappa(\R)=H^1(\R)$  if  $\kappa \in (0,1]$.
However, at $\kappa=0$, the norm $\|\cdot\|_0$ does not control the $L^2$-norm, and we obtain the  weighted space
 \begin{equation}
  \label{eq:weighted-space}
\boH_0(\R)=\{z\in H^1_{\rm loc}(\R):z'\in L^2,
 \ \sqrt{Q_0}\,z\in L^2\},\qquad \text{ if }\kappa=0.
\end{equation}

In the next lemma, we show that $\boH_\kappa(\R)$ is well-suited for studying rigorously the direction $\dot Q_\kappa$  on the form $b_\kappa$, 
uniformly with respect to $\kappa\in[0,1]$.
Moreover, setting 
\begin{equation}\label{eq:scalar-Jordan-intro}
\begin{pmatrix}
 A_\kappa\\ Q_\kappa
\end{pmatrix}:=
 (\mathbb  T^*_\kappa)^{-1} 
 \begin{pmatrix} R_\kappa\\Q_\kappa\end{pmatrix}
\quad \text{ i.e.\ }\
 A_\kappa=R_\kappa-\gamma_\kappa Q_\kappa
 =2\omega_\kappa Q_\kappa-\frac32 Q_\kappa^2,
\end{equation}
we get a convenient representation  of  $\dot Q_\kappa$ in terms of $A_\kappa$, 
and the useful quantity
\[
 \alpha_\kappa:=\ip{A_\kappa}{\dot Q_\kappa}.
\]
\begin{lemma}
\label{lem:sonic-negative-direction}
For $\kappa\in[0,1)$, the following holds. 
\begin{enumerate}
\item\label{lem:sonic-negative-direction:i}
We have $\dot Q_\kappa\in\boH_\kappa(\R)$.

\item\label{ii}
The maps $z\mapsto\ip{A_\kappa}{z}$
and $z\mapsto\ip{Q_\kappa'}{z}$ define continuous
linear forms on $\boH_\kappa(\R)$, with
\begin{equation}\label{eq:constraints-continuity}
 |\ip{A_\kappa}{z}|+|\ip{Q_\kappa'}{z}|
 \leq C\|z\|_\kappa,
 \qquad z\in\boH_\kappa(\R),
\end{equation}
for some $C>0$ independent of $\kappa$.

\item\label{lem:sonic-negative-direction:iii}
The bilinear form $b_\kappa$ extends continuously
to $\boH_\kappa(\R)\times\boH_\kappa(\R)$, with
\begin{equation}\label{eq:bk-continuity}
 |b_\kappa[z,w]|
 \leq 3\|z\|_\kappa\|w\|_\kappa,
 \qquad z,w\in\boH_\kappa(\R).
\end{equation}
Moreover, $L_0$ can be considered as a continuous
linear operator from $\boH_0(\R)$ into its dual
$\boH_0(\R)'$, defined by
\begin{equation}\label{eq:L0-duality}
 \ip{L_0z}{\varphi}
 :=b_0[z,\varphi],
 \qquad z,\varphi\in\boH_0(\R).
\end{equation}
In particular, $L_0z$ agrees with $-z''+3R_0z$
in the sense of distributions.

\item\label{lem:sonic-negative-direction:iv}
We have
\begin{equation}\label{eq:scalar-tangent-form}
 b_\kappa[\dot Q_\kappa,z]=\ip{A_\kappa}{z},
 \qquad z\in\boH_\kappa(\R).
\end{equation}
In particular, $\dot Q_\kappa$ provides a negative
direction for $b_\kappa$, in the sense that
\begin{equation}\label{eq:scalar-tangent-negative}
 b_\kappa[\dot Q_\kappa]
 =\alpha_\kappa=-8\kappa-\norm{Q_\kappa}_2^2<0.
\end{equation}
Moreover, $\alpha_\kappa\to\alpha_0=-8\pi$
as $\kappa\to0^+$.
\end{enumerate}
\end{lemma}

\begin{proof}
It is clear that $\dot Q_\kappa\in\boH_\kappa(\R)$
for $\kappa\in(0,1)$, due to the exponential decay
in \eqref{eq:scaled-psi}.
In the limit case, \eqref{dot:Q0} shows that
$\dot Q_0$ is bounded, with
$\dot Q_0'(x)
=\frac{8x(x^2-3)}{3(1+x^2)^3}=
O(|x|^{-3})$ as $|x|\to\infty$.
Since $Q_0\in L^1(\R)$ by \eqref{eq:profiles:sonic},
we conclude that $ \dot Q_0\in\boH_0(\R)$.

We next show \ref{ii}.
Using \eqref{eq:scalar-Jordan-intro}, \eqref{eq:majorants} and \eqref{eq:Rk-Qk-bound}, we obtain
\begin{equation}\label{eq:tails}
 \begin{aligned}
 \frac{A_\kappa^2}{Q_\kappa}
 &=Q_\kappa
 \left(2\omega_\kappa-\frac32Q_\kappa\right)^2
 \leq64Q_0,\quad 
 \frac{(Q_\kappa')^2}{Q_\kappa}\leq Q_\kappa\leq Q_0.
 \end{aligned}
\end{equation}
It follows from \eqref{eq:scalar-notation},
\eqref{eq:tails} and the Cauchy--Schwarz inequality that
\[
 \begin{aligned}
 |\ip{A_\kappa}{z}|+|\ip{Q_\kappa'}{z}|
 &\leq
 \left(
 \left\|\frac{A_\kappa}{\sqrt{Q_\kappa}}\right\|_2
 +\left\|\frac{Q_\kappa'}{\sqrt{Q_\kappa}}\right\|_2
 \right)
 \|\sqrt{Q_\kappa}z\|_2
 \leq C\|z\|_\kappa,
 \end{aligned}
\]
where $C>0$ is independent of $\kappa\in[0,1)$.
This proves \eqref{eq:constraints-continuity}.

Similarly, by \eqref{def:bk}, \eqref{eq:Rk-Qk-bound}
and \eqref{eq:scalar-notation}, we conclude that
\[
 \begin{aligned}
 |b_\kappa[z,w]|
 &\leq
 \int_\R\bigl(
 |z'w'|+\kappa^2|zw|+3Q_\kappa|zw|
 \bigr)\dd
 \leq3\|z\|_\kappa\|w\|_\kappa,
 \end{aligned}
\]
for every $z,w\in C_c^\infty(\R)$.
By density, $b_\kappa$ extends continuously to
$\boH_\kappa(\R)\times\boH_\kappa(\R)$
and satisfies \eqref{eq:bk-continuity}.

In particular, at $\kappa=0$, the duality relation
\eqref{eq:L0-duality} defines a continuous linear
operator from $\boH_0(\R)$ into its dual
$\boH_0(\R)'$.
Moreover, by \eqref{def:bk} and density, we infer that  $L_0z$ agrees with
$-z''+3R_0z$ in the sense of distributions.

It remains to prove
\ref{lem:sonic-negative-direction:iv}.
Using the factorization \eqref{eq:full-Hessian-intro2},
 \eqref{eq:branch-Jordan-intro}
and the expression of $\cP'(\Phi_\kappa)$ in
\eqref{eq:momentum-derivative}, we obtain
\begin{equation}\label{eq:scalar-tangent-equation}
 \begin{pmatrix}
 L_\kappa&0\\
 0&1
 \end{pmatrix}
 \mathbb T_\kappa\dot\Phi_\kappa
 =(\mathbb T_\kappa^*)^{-1}
 \begin{pmatrix}
 R_\kappa\\Q_\kappa
 \end{pmatrix},
 \qquad \kappa\in[0,1),
\end{equation}
where the identity at $\kappa=0$ is understood
in the sense of distributions.
By \eqref{triangular} and \eqref{eq:scalar-Jordan-intro},
the first component of
\eqref{eq:scalar-tangent-equation} gives
\begin{equation}\label{eq:scalar-tangent-ode}
 L_\kappa\dot Q_\kappa=A_\kappa,
 \qquad \kappa\in[0,1).
\end{equation}
Hence, by \eqref{def:bk}, we deduce that 
the identity in \eqref{eq:scalar-tangent-form} holds
for all $z\in C_c^\infty(\R).$
Using \eqref{eq:bk-continuity},
\eqref{eq:constraints-continuity} and the density
of $C_c^\infty(\R)$ in $\boH_\kappa(\R)$,
we get the conclusion.

Finally, by \eqref{eq:scalar-full-tangent} and \eqref{eq:full-tangent-negative},
$\alpha_\kappa=b_\kappa[\dot Q_\kappa]=-8\kappa-\norm{Q_\kappa}_2^2<0$ for $0<\kappa<1$.
By \eqref{eq:scalar-Jordan-intro}, \eqref{eq:majorants} and \eqref{eq:tangent-sup},
$|A_\kappa\dot Q_\kappa|\leq C Q_0\in L^1(\R)$. Lemmas~\ref{lem:profiles} and
\ref{lem:tangent} give pointwise convergence, so dominated convergence and
\eqref{eq:majorants} yield
\[
 \alpha_0=\ip{A_0}{\dot Q_0}=\lim_{\kappa\to0^+}\alpha_\kappa=-8\pi.
\]
Together with \eqref{eq:scalar-tangent-form}, this proves \eqref{eq:scalar-tangent-negative} also at $\kappa=0$.
\end{proof}

\section{Uniform coercivity estimate}
\label{sec:coercivity}
We establish now the spectral properties of $L_\kappa$, for all $\kappa\in[0,1]$.
As usual, we denote by $n_-(L_\kappa)$ the Morse index
of $b_\kappa$, i.e.\ the maximal dimension of a subspace of $\boH_\kappa(\R)$ on which $b_\kappa$
 is negative definite.

\begin{lemma}
\label{lem:scalar-morse-index}
For $\kappa\in [0,1]$, we consider the operator $L_\kappa=-\partial_x^2+\kappa^2+3R_\kappa$,  as defined above.
We have
\begin{equation}\label{eq:Lk-spectrum-kernel}
  n_-(L_\kappa)=1,
 \qquad
 \ker L_\kappa=\Span\{Q_\kappa'\},
\end{equation}
Moreover, the essential spectrum is $\sigma_{\mathrm{ess}}(L_\kappa)=[\kappa^2,\infty)$, for 
 $\kappa\in (0,1]$.
\end{lemma}

\begin{proof}
We first consider the case $\kappa\in(0,1]$.
Since $R_\kappa$ is bounded and tends to zero exponentially, as
$|x|\to\infty$, 
 Weyl's theorem implies that 
$
 \sigma_{\mathrm{ess}}(L_\kappa)=[\kappa^2,\infty).
$
For every $\kappa\in[0,1]$, differentiating \eqref{single} with respect to $x$ gives
\begin{equation}\label{eq:LQprime}
 L_\kappa Q_\kappa'=0,\qquad \kappa\in[0,1].
\end{equation}
It follows from \eqref{eq:profiles:0} and
\eqref{eq:profiles} that $Q_\kappa'\in H^2(\R)$
and that $Q_\kappa'$ has exactly one zero.
Thus, for $\kappa>0$, we can invoke the Sturm--Liouville oscillation
theorem to conclude that zero is the second eigenvalue of $L_\kappa$.
In particular, $L_\kappa$ has exactly one negative
eigenvalue. By the min-max principle, this gives
$n_-(L_\kappa)=1$.
Since the eigenvalues below the essential
spectrum are simple, we also infer that 
$\ker L_\kappa=\Span\{Q_\kappa'\}$.

It remains to prove \eqref{eq:Lk-spectrum-kernel} for $\kappa=0$.

We now compute the Morse index of $b_0$ on $\boH_0(\R)$. By \eqref{eq:scalar-tangent-negative} in Lemma~\ref{lem:sonic-negative-direction}, we have $b_0[\dot Q_0]=\alpha_0<0$, and hence $n_-(L_0)\geq1$.

Let $f\in C_c^\infty(\R)$ be such that $f(0)=0$.
By \eqref{eq:profiles:sonic}, $Q_0'$ has exactly one zero,
at the origin, and this zero is simple. Hence, by
\eqref{eq:LQprime},
\[
 3R_0=\frac{\partial_x^3 Q_0}{Q_0'}
 \qquad\text{on }\R\setminus\{0\}.
\]
Hence, setting $f=Q_0'g$, 
we deduce that the integrand of
the quadratic form $b_0$ can be recast as 
\[
 (f')^2+3R_0 f^2
 =(Q_0')^2(g')^2+\bigl(Q_0'Q_0''g^2\bigr)'.
\]
Since $f(0)=0$ and $Q_0'$ has a simple zero at the origin,
we infer that $f^2Q_0''/Q_0'=O(|x|)$ as $x\to0$. Thus the boundary
terms vanish at the origin and at infinity, and integrating
on the two half-lines gives, by \eqref{eq:L0-duality},
\begin{equation}\label{eq:ground-state-factorization}
 b_0[f]=\int_\R (Q_0')^2
 \left|\left(\frac{f}{Q_0'}\right)'\right|^2\dd\geq0.
\end{equation}

The evaluation map $f\mapsto f(0)$ is continuous on
$\boH_0(\R)$ by \eqref{eq:scalar-notation} and the Sobolev
embedding on $[-1,1]$, since $Q_0$ is bounded from below
by a positive constant on this interval. Let
$Y_0:=\{f\in\boH_0(\R):f(0)=0\}$.
Given $f\in Y_0$, take a sequence $(f_n)_n$ in
$C_c^\infty(\R)$ converging to $f$ in $\boH_0(\R)$,
and fix $\chi\in C_c^\infty(\R)$ with $\chi(0)=1$.
Then $f_n-f_n(0)\chi$ vanishes at the origin and converges
to $f$ in $\boH_0(\R)$. By
\eqref{eq:ground-state-factorization} and
\eqref{eq:bk-continuity}, we deduce that $b_0[f]\geq0$
for every $f\in Y_0$. Since $Y_0$ has codimension one,
every two-dimensional subspace of $\boH_0(\R)$ has a
nontrivial intersection with $Y_0$. Hence,
$n_-(L_0)\leq1$, and thus $n_-(L_0)=1$.

Finally, let us turn to the characterization of  $\ker L_0$.
Since $Q_0'\in H^1(\R)\subset\boH_0(\R)$,
it follows from \eqref{eq:LQprime} that $Q_0'$ is in $\ker L_0$.
Conversely, let $z\in\ker L_0$.
Testing \eqref{eq:L0-duality} against functions in
$C_c^\infty(\R)$, we see that $-z''+3R_0z=0$
in $\mathcal D'(\R)$, and hence in the classical sense by local
elliptic regularity. The Wronskian for this ODE associated with $Q_0'$ and $z$ is
\[
 W:=z'Q_0'-zQ_0''
\]
By the Abel theorem for ODEs (or directly differentiating), we have $W'=0$, so that $W$ is constant. 
On the other hand, using decay of $Q_0$ in \eqref{eq:profiles:sonic}, we obtain
\[
 \|W\|_1
 \leq
 \|z'\|_2\|Q_0'\|_2
 +\|Q_0^{1/2}z\|_2
  \left\|{Q_0''}{Q_0^{-1/2}}\right\|_2
 <\infty,
\]
which implies that $W=0$. Hence $z$ and $Q_0'$ are linearly dependent.
This completes the proof of \eqref{eq:Lk-spectrum-kernel}.
\end{proof}

We are now ready to define the constrained space that will be used in the uniform coercivity analysis, 
given by 
\begin{equation}\label{eq:constrained-space}
 \widetilde{\boH}_\kappa
 :=\left\{z\in\boH_\kappa(\R):
 \ip{A_\kappa}{z}=\ip{Q_\kappa'}{z}=0\right\},
 \qquad \kappa\in[0,1),
\end{equation}
endowed with the norm $\|\cdot\|_\kappa$.
We next show that $\widetilde{\boH}_\kappa$  enables us to decompose $\boH_\kappa(\R)$ into mutually orthogonal subspaces with respect to $b_\kappa$.

\begin{lemma}
\label{lem:qualitative}
For every $\kappa\in[0,1)$, $\widetilde{\boH}_\kappa$
is a closed subspace of $\boH_\kappa(\R)$ and we have
the decomposition
\begin{equation}\label{eq:scalar-decomposition}
 \boH_\kappa(\R)
 =\Span\{\dot Q_\kappa\}
 \oplus\Span\{Q_\kappa'\}
 \oplus\widetilde{\boH}_\kappa,
\end{equation}
where the three subspaces are mutually orthogonal
with respect to the bilinear form $b_\kappa$.
For $f\in\boH_\kappa(\R)$, we set
\begin{equation}\label{eq:scalar-projection}
 z_f=f-a_f\dot Q_\kappa-c_fQ_\kappa',
 \qquad
 a_f=\frac{\ip{A_\kappa}{f}}{\alpha_\kappa},
 \qquad
 c_f=\frac{\ip{Q_\kappa'}{f}}{\|Q_\kappa'\|_2^2}.
\end{equation}
Then $z_f\in\widetilde{\boH}_\kappa$ and
\begin{equation}\label{eq:scalar-splitting}
 b_\kappa[f]=\alpha_\kappa a_f^2+b_\kappa[z_f].
\end{equation}
Moreover, $b_\kappa$ is positive definite on
$\widetilde{\boH}_\kappa$, that is,
\begin{equation}\label{eq:positive-definite}
 b_\kappa[z]>0,
 \qquad \text{for all }
 z\in\widetilde{\boH}_\kappa\setminus\{0\}.
\end{equation}
\end{lemma}

\begin{proof}
By \eqref{eq:constraints-continuity},
$\widetilde{\boH}_\kappa$ is a closed subspace
of $\boH_\kappa(\R)$.
Let us prove \eqref{eq:scalar-decomposition}.
Since $A_\kappa$ and $\dot Q_\kappa$ are even,
while $Q_\kappa'$ is odd, we have
\[
 \ip{A_\kappa}{Q_\kappa'}
 =\ip{Q_\kappa'}{\dot Q_\kappa}=0.
\]
Thus, for every $f\in\boH_\kappa(\R)$, the function
$z_f$ defined in \eqref{eq:scalar-projection} satisfies
\[
\begin{aligned}
 \ip{A_\kappa}{z_f}
 &=\ip{A_\kappa}{f}-a_f\alpha_\kappa=0,\\
 \ip{Q_\kappa'}{z_f}
 &=\ip{Q_\kappa'}{f}-c_f\|Q_\kappa'\|_2^2=0.
\end{aligned}
\]
Hence $z_f\in\widetilde{\boH}_\kappa$ by
\eqref{eq:constrained-space}. Conversely, these two
constraints uniquely determine the coefficients $a_f$
and $c_f$ in \eqref{eq:scalar-projection}, since
$\alpha_\kappa\neq0$ by
\eqref{eq:scalar-tangent-negative} and $Q_\kappa'\neq0$.
This proves \eqref{eq:scalar-decomposition}.

In addition, by \eqref{eq:scalar-tangent-form} and
\eqref{eq:constrained-space}, we have
\[
 b_\kappa[\dot Q_\kappa,z]=0,
 \qquad \fa z\in\widetilde{\boH}_\kappa.
\]
Similarly, by \eqref{eq:LQprime} and
\eqref{def:bk}, we have $b_\kappa[Q_\kappa',f]=0$
for every $f\in C_c^\infty(\R)$.
By \eqref{eq:bk-continuity} and density, we deduce that
\[
 b_\kappa[Q_\kappa',f]=0,
 \qquad \fa f\in\boH_\kappa(\R).
\]
Therefore, the three subspaces in
\eqref{eq:scalar-decomposition} are mutually orthogonal
with respect to $b_\kappa$. In particular, by
\eqref{eq:scalar-projection} and
\eqref{eq:scalar-tangent-negative}, we obtain
\[
 b_\kappa[f]
 =a_f^2b_\kappa[\dot Q_\kappa]+b_\kappa[z_f]
 =\alpha_\kappa a_f^2+b_\kappa[z_f],
\]
which proves \eqref{eq:scalar-splitting}.

Finally, we prove that $b_\kappa$ is positive definite
on $\widetilde{\boH}_\kappa$.
Suppose that there exists
$z\in\widetilde{\boH}_\kappa$ such that $b_\kappa[z]<0$.
By \eqref{eq:scalar-decomposition},
$\Span\{\dot Q_\kappa,z\}$ is a two-dimensional
subspace of $\boH_\kappa(\R)$.
Moreover, by the $b_\kappa$-orthogonality of the
decomposition \eqref{eq:scalar-decomposition} and
by \eqref{eq:scalar-tangent-negative}, we have
\[
 b_\kappa[a\dot Q_\kappa+cz]
 =\alpha_\kappa a^2+c^2b_\kappa[z]<0,
 \qquad \text{for all }(a,c)\neq(0,0).
\]
Hence $b_\kappa$ is negative definite on
$\Span\{\dot Q_\kappa,z\}$, which contradicts
$n_-(L_\kappa)=1$ in \eqref{eq:Lk-spectrum-kernel}.
Therefore,
\begin{equation}\label{eq:scalar-nonnegative}
 b_\kappa[z]\geq0,
 \qquad \fa z\in\widetilde{\boH}_\kappa.
\end{equation}

Now, let $z\in\widetilde{\boH}_\kappa$ be such that
$b_\kappa[z]=0$. By \eqref{eq:scalar-nonnegative},
for every $f\in\widetilde{\boH}_\kappa$ and $t\in\R$,
we have
\[
 0\leq b_\kappa[z+tf]
 =2t b_\kappa[z,f]+t^2b_\kappa[f].
\]
Dividing by $t>0$ and letting $t\to0^+$, we obtain
$b_\kappa[z,f]\geq0$. Similarly, dividing by $t<0$
and letting $t\to0^-$, we obtain
$b_\kappa[z,f]\leq0$. Hence,
\begin{equation}\label{eq:bk}
 b_\kappa[z,f]=0,
 \qquad \fa f\in\widetilde{\boH}_\kappa.
\end{equation}
Since the three subspaces in
\eqref{eq:scalar-decomposition} are mutually orthogonal
with respect to $b_\kappa$, we conclude that
\[
 b_\kappa[z,f]=0,
 \qquad \fa f\in\boH_\kappa(\R).
\]
In particular, by testing against functions in
$C_c^\infty(\R)$, we obtain $L_\kappa z=0$
in $\mathcal D'(\R)$, so that $z\in\ker L_\kappa$.
It follows from \eqref{eq:Lk-spectrum-kernel} that
$z\in\Span\{Q_\kappa'\}$.
Since $z\in\widetilde{\boH}_\kappa$, we deduce from
\eqref{eq:scalar-decomposition} that $z=0$.
\end{proof}

We next strengthen the positive definiteness established
in Lemma~\ref{lem:qualitative} by proving a uniform coercivity
estimate.

\begin{proposition}
\label{prop:uniform}
There exist $c_s>0$ and $\kappa_s\in(0,1)$ such that
\begin{equation}\label{eq:uniform-gap}
 b_\kappa[z]\geq c_s\|z\|_\kappa^2,
 \qquad \fa z\in\widetilde{\boH}_\kappa,\quad
 \kappa\in[0,\kappa_s].
\end{equation}
\end{proposition}
\begin{proof}
In the spirit of the compactness argument in
\cite[Section~2.1]{gravejat-smets}, we decompose $b_\kappa$
into a coercive part and a compact contribution. Using
\eqref{def:bk} and the expression of $R_\kappa$ in
\eqref{eq:profiles:0}--\eqref{eq:profiles:sonic}, we set,  for all $z\in\boH_\kappa(\R)$,
\begin{equation}\label{eq:weighted-form-identity}
 \begin{aligned}
 \mathfrak a_\kappa[z]
 :=\int_\R\bigl(z_x^2+\kappa^2z^2+3\omega_\kappa Q_\kappa z^2\bigr)\dd,\quad  
\text{ so that } b_\kappa[z]&=\mathfrak a_\kappa[z]-\frac32\|Q_\kappa z\|_2^2.
 \end{aligned}
\end{equation}
For $\kappa$ sufficiently small, $3\omega_\kappa\geq1$, so
by \eqref{eq:scalar-notation},
\begin{equation}\label{eq:uniform-a-equivalence}
 \|z\|_\kappa^2\leq\mathfrak a_\kappa[z]
 \leq3\|z\|_\kappa^2.
\end{equation}

Suppose, by contradiction, that \eqref{eq:uniform-gap}
does not hold. By \eqref{eq:uniform-a-equivalence}, there
exist sequences $\kappa_j\to0$ and
$z_j\in\widetilde{\boH}_{\kappa_j}$ such that
\begin{equation}\label{eq:uniform-contradiction}
 \mathfrak a_{\kappa_j}[z_j]=1,
 \qquad b_{\kappa_j}[z_j]<1/j, \quad \text{ for all }j\geq 1.
\end{equation}
By \eqref{eq:uniform-a-equivalence},
\eqref{eq:uniform-contradiction} and \eqref{eq:scalar-notation},
we have
\begin{equation}\label{eq:uniform-normalized-bounds}
 \|z_j\|_{\kappa_j}^2\leq1,
 \qquad \|w_j\|_2^2\leq1,
 \qquad w_j:=\sqrt{Q_{\kappa_j}}z_j.
\end{equation}
Since $Q_{\kappa_j}\to Q_0$ locally uniformly by
Lemma~\ref{lem:profiles} and $Q_0>0$, the first bound in
\eqref{eq:uniform-normalized-bounds} implies that $(z_j)_j$
is bounded in $H^1(-A,A)$ for every $A>0$.
By the Rellich--Kondrakov theorem,  a diagonal argument and the second
bound in \eqref{eq:uniform-normalized-bounds}, we may assume,
up to a subsequence, that
\begin{equation}\label{eq:weighted-sequence-convergence}
 \begin{aligned}
 z_j\rightharpoonup z\text{ in }H^1_{\rm loc}(\R),\quad 
 z_j\to z\text{ in }L^\infty_{\rm loc}(\R),\quad 
 w_j\rightharpoonup w\text{ in }L^2(\R).
 \end{aligned}
\end{equation}
The local uniform convergence of $Q_{\kappa_j}$ and the
local strong convergence of $z_j$ in
\eqref{eq:weighted-sequence-convergence} give
$w=\sqrt{Q_0}z$. Moreover, by 
\eqref{eq:uniform-contradiction} and
\eqref{eq:weighted-sequence-convergence}, for every $A>0$,
\[
 \begin{aligned}
 \int_{-A}^A(z_x^2+3Q_0z^2)\dd
 \leq\liminf_{j\to\infty}\int_{-A}^A
 \bigl((z_j')^2+3\omega_{\kappa_j}Q_{\kappa_j}z_j^2\bigr)\dd
 \leq1.
 \end{aligned}
\]
Letting $A\to\infty$ and using \eqref{eq:weighted-space}
and \eqref{eq:weighted-form-identity}, we obtain
\begin{equation}\label{eq:limit-z-weighted}
 z\in\boH_0(\R),\qquad \mathfrak a_0[z]\leq1.
\end{equation}

We next show that $z\in\widetilde{\boH}_0$. By
\eqref{eq:scalar-Jordan-intro}, Lemma~\ref{lem:profiles}
and \eqref{eq:tails}, the dominated convergence theorem gives
\[
 A_{\kappa_j}Q_{\kappa_j}^{-1/2}
 \to A_0Q_0^{-1/2},\qquad
 Q_{\kappa_j}'Q_{\kappa_j}^{-1/2}
 \to Q_0'Q_0^{-1/2}
 \quad\text{in }L^2(\R).
\]
Since $z_j\in\widetilde{\boH}_{\kappa_j}$, by
\eqref{eq:constrained-space}, \eqref{eq:uniform-normalized-bounds}
and \eqref{eq:weighted-sequence-convergence}, we have
\[
\begin{aligned}
 0=\ip{A_{\kappa_j}}{z_j}
 &=\ip{A_{\kappa_j}Q_{\kappa_j}^{-1/2}}{w_j}
 \to\ip{A_0Q_0^{-1/2}}{w}=\ip{A_0}{z},\\
 0=\ip{Q_{\kappa_j}'}{z_j}
 &=\ip{Q_{\kappa_j}'Q_{\kappa_j}^{-1/2}}{w_j}
 \to\ip{Q_0'Q_0^{-1/2}}{w}=\ip{Q_0'}{z}.
\end{aligned}
\]
Together with \eqref{eq:limit-z-weighted}, this gives
$ z\in\widetilde{\boH}_0.$
Finally, by \eqref{eq:majorants} and
\eqref{eq:uniform-normalized-bounds}, we have
\[
 \int_{|x|>A}Q_{\kappa_j}^2z_j^2\dd
 \leq\sup_{|x|>A}Q_0(x)\int_\R Q_{\kappa_j}z_j^2\dd
 \leq\sup_{|x|>A}Q_0(x).
\]
The same bound holds for $Q_0z$ by
\eqref{eq:limit-z-weighted} and \eqref{eq:uniform-a-equivalence}.
Since $Q_0(x)\to0$ as $|x|\to\infty$ by
\eqref{eq:profiles:sonic}, the local strong convergence in
\eqref{eq:weighted-sequence-convergence} and the local uniform
convergence of $Q_{\kappa_j}$ yield
\begin{equation}\label{eq:weighted-compact-convergence}
 Q_{\kappa_j}z_j\to Q_0z\quad\text{in }L^2(\R).
\end{equation}
On the other hand, by \eqref{eq:weighted-form-identity}
and \eqref{eq:uniform-contradiction},
\[
 1/j>b_{\kappa_j}[z_j]
 =1-\frac32\|Q_{\kappa_j}z_j\|_2^2.
\]
Passing to the limit by \eqref{eq:weighted-compact-convergence},
we deduce that $\frac32\|Q_0z\|_2^2\geq1$, and hence $z\neq0$.
Moreover, by \eqref{eq:weighted-form-identity} and
\eqref{eq:limit-z-weighted},
\[
 b_0[z]=\mathfrak a_0[z]-\frac32\|Q_0z\|_2^2\leq0.
\]
Since $ z\in\widetilde{\boH}_0$, this contradicts
\eqref{eq:positive-definite} in Lemma~\ref{lem:qualitative}.
\end{proof}

\section{The penalized Hessian}
\label{sec:square}
For $V=(v,h)\in X$, recall the linear momentum
functional $\ell_\kappa(V)$ defined in
\eqref{eq:momentum-derivative}.
Motivated by the penalization in \eqref{eq:lyapunov}, we introduce
the quadratic form
\begin{equation}\label{eq:penalized-hessian}
 \widetilde B_\kappa[V]:=B_\kappa[V]
 +\frac{\ell_\kappa(V)^2}{4\kappa},\qquad 0<\kappa<1.
\end{equation}
Since the kernel of $L_\kappa$ is spanned by $Q_\kappa'$
by Lemma~\ref{lem:scalar-morse-index}, we introduce
the linear functional
\[
 \vartheta_\kappa(V):=\ip{v}{Q_\kappa'},
 \qquad V=(v,h)\in X,\quad \kappa\in[0,1),
\]
to eliminate the degeneracy associated with translation
invariance.
We also recall the notation $A_\kappa$ introduced in
\eqref{eq:scalar-Jordan-intro} and the identity
\begin{equation}\label{id:alpha}
 \alpha_\kappa=-\norm{Q_\kappa}_2^2-8\kappa,
\end{equation}
proved in \eqref{eq:scalar-tangent-negative}.

We next establish  a coercivity estimate for
$\widetilde B_\kappa$ under the constraint
$\vartheta_\kappa(V)=0$, with explicit dependence on $\kappa$.

\begin{proposition}\label{prop:square}
For $0<\kappa\leq\kappa_s$ and $V=(v,h)\in X$ with
$\vartheta_\kappa(V)=0$, let $(v,\xi)=\mathbb T_\kappa V$
as in \eqref{triangular} and set
\begin{equation}\label{eq:coordinates}
 z=v-\frac{\ip{A_\kappa}{v}}{\alpha_\kappa}\dot Q_\kappa,
 \qquad
 \xi_\perp=\xi-\frac{\ip{Q_\kappa}{\xi}}{\norm{Q_\kappa}_2^2}Q_\kappa.
\end{equation}
Then the following identity holds:
\begin{equation}\label{eq:direct-square}
\begin{aligned}
 \widetilde B_\kappa[V]
 ={}&b_\kappa[z]+\norm{\xi_\perp}_2^2
 +\left(8\kappa+\frac{64\kappa^2}{\norm{Q_\kappa}_2^2}\right)
 \left(\frac{\ip{A_\kappa}{v}}{\alpha_\kappa}
 +\frac{\ell_\kappa(V)}{8\kappa}\right)^2
 +\frac{\ell_\kappa(V)^2}{8\kappa}.
\end{aligned}
\end{equation}
In particular,  there exists
a constant $C>0$, independent of $\kappa$ and $V$, such that
\begin{equation}\label{eq:three-bounds}
 \kappa\norm V_X+\sqrt\kappa\norm v_\infty
 +\kappa^{-1/2}|\ell_\kappa(V)|
 \leq C\widetilde B_\kappa[V]^{1/2}
\end{equation}
and $\widetilde B_\kappa[V]\geq {\ell_\kappa(V)^2}/{8\kappa}$.
\end{proposition}
\begin{proof}
 For brevity, we write $\ell_\kappa=\ell_\kappa(V)$
 and set $\rho_\kappa=\ip{A_\kappa}{v}/\alpha_\kappa$.
Since $\vartheta_\kappa(V)=0$, we deduce from
\eqref{eq:scalar-projection} in Lemma~\ref{lem:qualitative}
that $z=v-\rho_\kappa\dot Q_\kappa$ belongs to
$\widetilde{\boH}_\kappa$. Moreover, by
\eqref{eq:scalar-splitting}, we have
\begin{equation}
    \label{dem:bkk}
b_\kappa[v]=b_\kappa[z]+\alpha_\kappa\rho_\kappa^2.
\end{equation}
Using \eqref{eq:momentum-derivative},
\eqref{eq:scalar-Jordan-intro} and \eqref{triangular}, we obtain
\begin{equation}\label{eq:triangular-coordinate-identities}
\begin{aligned}
 \ell_\kappa
 &=\ip{\cP'(\Phi_\kappa)}{V}
 =\left\langle \mathbb T_\kappa^*
 \begin{pmatrix}A_\kappa\\Q_\kappa\end{pmatrix},
 \begin{pmatrix}v\\h\end{pmatrix}\right\rangle
  =\left\langle
 \begin{pmatrix}A_\kappa\\Q_\kappa\end{pmatrix},
 \mathbb T_\kappa\begin{pmatrix}v\\h\end{pmatrix}
 \right\rangle
 \\
 &
 =\ip{A_\kappa}{v}+\ip{Q_\kappa}{\xi}
 =\alpha_\kappa\rho_\kappa+\ip{Q_\kappa}{\xi}.
 \end{aligned}
\end{equation}
By the definition of $\xi_\perp$ in \eqref{eq:coordinates},
we have $\ip{\xi_\perp}{Q_\kappa}=0$. Hence, using
\eqref{eq:triangular-coordinate-identities}, we obtain
\begin{equation}
    \label{dem:cuadrados}
 \norm{\xi}_2^2
 =\norm{\xi_\perp}_2^2
 +\frac{\ip{Q_\kappa}{\xi}^2}{\norm{Q_\kappa}_2^2}
 =\norm{\xi_\perp}_2^2
 +\frac{(\ell_\kappa-\alpha_\kappa\rho_\kappa)^2}
 {\norm{Q_\kappa}_2^2}.
\end{equation}
Combining these identities with \eqref{eq:Schur-intro2}
and \eqref{eq:penalized-hessian} and \eqref{dem:bkk}, we get
\[
 \widetilde B_\kappa[V]
 =b_\kappa[z]+\norm{\xi_\perp}_2^2
 +\alpha_\kappa\rho_\kappa^2
 +\frac{(\ell_\kappa-\alpha_\kappa\rho_\kappa)^2}
 {\norm{Q_\kappa}_2^2}
 +\frac{\ell_\kappa^2}{4\kappa}.
\]
In view of \eqref{id:alpha}, we obtain
\[
\begin{aligned}
 &\alpha_\kappa\rho_\kappa^2
 +\frac{(\ell_\kappa-\alpha_\kappa\rho_\kappa)^2}
 {\norm{Q_\kappa}_2^2}
 \quad=-(\norm{Q_\kappa}_2^2+8\kappa)\rho_\kappa^2
 +\frac{(\norm{Q_\kappa}_2^2\rho_\kappa+
 \ell_\kappa+8\kappa\rho_\kappa)^2}{\norm{Q_\kappa}_2^2}\\
 &\quad=8\kappa\rho_\kappa^2+2\rho_\kappa\ell_\kappa
 +\frac{(\ell_\kappa+8\kappa\rho_\kappa)^2}
 {\norm{Q_\kappa}_2^2}.
\end{aligned}
\]
Therefore, completing the square yields
\[
\begin{aligned}
\alpha_\kappa\rho_\kappa^2
 +\frac{(\ell_\kappa-\alpha_\kappa\rho_\kappa)^2}
 {\norm{Q_\kappa}_2^2}
 +\frac{\ell_\kappa^2}{4\kappa}
  & =
8\kappa\left(\rho_\kappa+\frac{\ell_\kappa}{8\kappa}\right)^2
 +\frac{\ell_\kappa^2}{8\kappa}
 +\frac{64\kappa^2}{\norm{Q_\kappa}_2^2}
 \left(\rho_\kappa+\frac{\ell_\kappa}{8\kappa}\right)^2\\
 & =
 \left(8\kappa+\frac{64\kappa^2}{\norm{Q_\kappa}_2^2}\right)
 \left(\rho_\kappa+\frac{\ell_\kappa}{8\kappa}\right)^2
 +\frac{\ell_\kappa^2}{8\kappa},
\end{aligned}
\]
which proves \eqref{eq:direct-square}.
Since $z\in\widetilde{\boH}_\kappa$, 
we deduce by Lemma~\ref{lem:qualitative} that
 $\widetilde B_\kappa[V]\geq {\ell_\kappa(V)^2}/{8\kappa}$.
We now prove \eqref{eq:three-bounds}. Writing
$s=\widetilde B_\kappa[V]$,
by \eqref{eq:direct-square}
and Proposition~\ref{prop:uniform}, we infer that
\begin{equation}
    \label{dem:cuadrados2}
 \|z\|_\kappa^2+\norm{\xi_\perp}_2^2\leq Cs,\qquad
 |\ell_\kappa|\leq\sqrt{8\kappa s},\qquad
 \left|\rho_\kappa+\frac{\ell_\kappa}{8\kappa}\right|
 \leq\sqrt{\frac{s}{8\kappa}}.
\end{equation}
Combining the last two estimates, we get
\[
 |\rho_\kappa|
 \leq\left|\rho_\kappa+\frac{\ell_\kappa}{8\kappa}\right|
 +\frac{|\ell_\kappa|}{8\kappa}
 \leq C\kappa^{-1/2}s^{1/2}.
\]
Since $\|z\|_\kappa^2\geq\norm{z'}_2^2+\kappa^2\norm z_2^2$
by \eqref{eq:scalar-notation}, the one-dimensional Sobolev
inequality gives
\[
 \norm z_{H^1}\leq C\kappa^{-1}s^{1/2},\qquad
 \norm z_\infty^2\leq2\norm z_2\norm{z'}_2\leq C\kappa^{-1}s.
\]
Together with \eqref{eq:tangent-upper}, \eqref{eq:tangent-sup} and
$v=z+\rho_\kappa\dot Q_\kappa$, these estimates yield
\[
 \norm v_{H^1}\leq C\kappa^{-1}s^{1/2},\qquad
 \norm v_\infty\leq C\kappa^{-1/2}s^{1/2}.
\]
Moreover, by \eqref{eq:majorants} and
\eqref{id:alpha}, we have
$\norm{Q_\kappa}_2\geq c>0$ and $|\alpha_\kappa|\leq C$
for $\kappa$ sufficiently small. Hence, by \eqref{dem:cuadrados} and \eqref{dem:cuadrados2}, we obtain
\[
 \norm{\xi}_2
 \leq\norm{\xi_\perp}_2
 +\frac{|\ell_\kappa-\alpha_\kappa\rho_\kappa|}
 {\norm{Q_\kappa}_2}
 \leq C\kappa^{-1/2}s^{1/2}.
\]
Finally, since $h=\xi-\gamma_\kappa v$ by \eqref{triangular}
and $\gamma_\kappa$ is uniformly bounded by \eqref{eq:majorants},
we deduce that
\[
 \norm h_2\leq C\kappa^{-1}s^{1/2}.
\qedhere
\]
\end{proof}

\section{The nonlinear Lyapunov estimate}
\label{sec:nonlinear}
\label{sec:closing}

We now derive coercivity estimates for the functional $\mathscr L_\kappa$
defined in \eqref{eq:lyapunov}. For $U=\Phi_\kappa+V$, where $V=(v,h)\in X$,
using \eqref{eq:HP}, \eqref{action}, \eqref{eq:quadratic} and the fact that
$\cS_\kappa'(\Phi_\kappa)=0$, we have
\begin{equation}\label{eq:nonlinear-exact-momentum-form}
 \mathscr L_\kappa(U)=\frac12 B_\kappa[V]+\frac12\int_\R hv^2\dd
 +\frac{(\Delta_\kappa\cP(U))^2}{8\kappa},
\end{equation}
and
\begin{equation}\label{eq:momentum-defect-expansion}
 \Delta_\kappa\cP(U)
 =\int_\R(R_\kappa v+Q_\kappa h)\dd+\int_\R vh\dd
 =\ell_\kappa(V)+\nu(V),
\qquad  \text{ where }\nu(V)=\int_\R vh\dd.
\end{equation}
 To apply
Proposition~\ref{prop:square} without imposing a momentum constraint,
we introduce a perturbation $V^\sharp$ with
$\ell_\kappa(V^\sharp)=\Delta_\kappa\cP(U)$.

\begin{proposition}\label{prop:nonlinear-coercivity}
There exist $\kappa_*,\delta_*,\rho_*,C>0$ such that, for
$0<\kappa\leq\kappa_*$ and $V=(v,h)\in X$ satisfying
\[
 \vartheta_\kappa(V)=0,\qquad \norm V_X<\delta_*,\qquad
 \norm v_\infty<\rho_*\kappa^2,
\]
we have, with $U=\Phi_\kappa+V$,
\begin{equation}\label{eq:nonlinear-component-bounds}
 \kappa\norm V_X+\sqrt\kappa\norm v_\infty
 +\kappa^{-1/2}|\Delta_\kappa\cP(U)|\leq C\mathscr L_\kappa(U)^{1/2}.
\end{equation}
\end{proposition}

\begin{proof}
In the proof, we write $\Delta_\kappa\cP=\Delta_\kappa\cP(U)$ and $\nu=\nu(V)=\int_\R vh$. Set
\begin{equation}\label{eq:sharp-perturbation}
 V^\sharp:=\left(v,h+\frac{\nu}{\norm{Q_\kappa}_2^2}Q_\kappa\right).
\end{equation}
By \eqref{eq:momentum-derivative}, \eqref{eq:momentum-defect-expansion}
and \eqref{eq:sharp-perturbation}, we have
\begin{equation}\label{eq:sharp-momentum}
 \ell_\kappa(V^\sharp)=\ell_\kappa(V)+\nu=\Delta_\kappa\cP,
 \qquad \vartheta_\kappa(V^\sharp)=0.
\end{equation}
By \eqref{eq:majorants}, $0<c\leq\norm{Q_\kappa}_2\leq C$ for $\kappa$
sufficiently small. Hence, by the Cauchy--Schwarz inequality,
\[
 |\nu|\leq\norm v_2\norm h_2\leq\tfrac12\norm V_X^2,\qquad
 \norm{V^\sharp-V}_X=\frac{|\nu|}{\norm{Q_\kappa}_2}\leq C\norm V_X^2.
\]
Decreasing $\delta_*$ if necessary, we obtain
\begin{equation}\label{eq:sharp-norm-equivalence}
 \tfrac12\norm V_X\leq\norm{V^\sharp}_X\leq\tfrac32\norm V_X.
\end{equation}

Let $(v,\xi)=\mathbb T_\kappa V$ and $(v,\xi^\sharp)=\mathbb T_\kappa V^\sharp$.
By \eqref{triangular} and \eqref{eq:sharp-perturbation}, we have
$\xi^\sharp=\xi+\nu Q_\kappa/\norm{Q_\kappa}_2^2$. Thus, using
\eqref{eq:Schur-intro2}, we get
\[
 B_\kappa[V]=B_\kappa[V^\sharp]-\frac{2\nu}{\norm{Q_\kappa}_2^2}
 \ip{Q_\kappa}{\xi^\sharp}+\frac{\nu^2}{\norm{Q_\kappa}_2^2}.
\]
Applying \eqref{eq:triangular-coordinate-identities} to $V^\sharp$ and
using \eqref{eq:sharp-momentum}, we have
$\ip{Q_\kappa}{\xi^\sharp}=\Delta_\kappa\cP-\ip{A_\kappa}{v}$.
Combining these identities with \eqref{eq:nonlinear-exact-momentum-form}
and \eqref{eq:penalized-hessian}, we deduce that
\begin{equation}\label{eq:nonlinear-sharp-identity}
 \mathscr L_\kappa(U)=\frac12\widetilde B_\kappa[V^\sharp]
 -\frac{\nu\Delta_\kappa\cP}{\norm{Q_\kappa}_2^2}
 +\frac{\nu^2}{2\norm{Q_\kappa}_2^2}
 +\frac{\nu\ip{A_\kappa}{v}}{\norm{Q_\kappa}_2^2}
 +\frac12\int_\R hv^2\dd.
\end{equation}
By Proposition~\ref{prop:square}, for
$0<\kappa\leq\kappa_s$, we have
$\widetilde B_\kappa[V^\sharp]\geq(\Delta_\kappa\cP)^2/(8\kappa)$.
Hence, by Young's inequality,
\[
 \frac{|\nu\Delta_\kappa\cP|}{\norm{Q_\kappa}_2^2}
 \leq\frac{(\Delta_\kappa\cP)^2}{64\kappa}+\frac{16\kappa\nu^2}{\norm{Q_\kappa}_2^4}
 \leq\frac18\widetilde B_\kappa[V^\sharp]+\frac{\nu^2}{4\norm{Q_\kappa}_2^2},
\]
where the last inequality follows from \eqref{eq:majorants} for $\kappa$
sufficiently small. Moreover, \eqref{eq:scalar-Jordan-intro} and
\eqref{eq:majorants} give $\norm{A_\kappa}_1\leq C$, so that
$|\ip{A_\kappa}{v}|\leq C\norm v_\infty$. Using \eqref{eq:three-bounds}
and \eqref{eq:sharp-norm-equivalence}, we obtain
\[
 \left|\frac{\nu\ip{A_\kappa}{v}}{\norm{Q_\kappa}_2^2}\right|
 +\frac12\left|\int_\R hv^2\dd\right|
 \leq C\norm v_\infty\norm V_X^2
 \leq C\rho_*\kappa^2\norm V_X^2\leq C\rho_*\widetilde B_\kappa[V^\sharp].
\]
Inserting the last two estimates into \eqref{eq:nonlinear-sharp-identity},
for $\rho_*$ sufficiently small so that $C\rho_*\leq1/8$, we obtain
\begin{equation}\label{eq:sharp-coercivity}
 \mathscr L_\kappa(U)\geq\frac14\widetilde B_\kappa[V^\sharp]
 +\frac{\nu^2}{4\norm{Q_\kappa}_2^2}.
\end{equation}
Finally, applying \eqref{eq:three-bounds} to
$V^\sharp$ and using \eqref{eq:sharp-momentum}, \eqref{eq:sharp-norm-equivalence}
and \eqref{eq:sharp-coercivity}, we deduce \eqref{eq:nonlinear-component-bounds}.
\end{proof}

\begin{remark}
Writing $s=\widetilde B_\kappa[V]$ for perturbations with $\vartheta_\kappa(V)=0$,
the bounds in \eqref{eq:three-bounds} yield
$|\int_\R hv^2\dd|\leq\norm h_2\norm v_2\norm v_\infty\leq C\kappa^{-5/2}s^{3/2}$.
This term is small relative to $s$ when $s\leq\varepsilon\kappa^5$ with $\varepsilon$ small.
Using only $\norm V_X\leq C\kappa^{-1}s^{1/2}$ and Sobolev embedding would instead give
$C\kappa^{-3}s^{3/2}$ and require the smaller scale $s\leq\varepsilon\kappa^6$.
\end{remark}

Before proving Theorem~\ref{thm:main}, we state a standard modulation
lemma which allows us to impose the orthogonality condition of
Proposition~\ref{prop:square}.

\begin{lemma}\label{lem:modulation}
There exist $\hat\kappa,\hat\delta_1,\hat\delta_2,C>0$ such that, for every
$\kappa\in[0,\hat\kappa]$ and $U\in X$ with $\dist_X(U,\cO_\kappa)<\hat\delta_1$,
there exists $y\in\R$ such that $V=\tau_yU-\Phi_\kappa$ satisfies
\begin{equation}\label{eq:modulation}
 \vartheta_\kappa(V)=0,\qquad
 \dist_X(U,\cO_\kappa)\leq\norm V_X\leq C\dist_X(U,\cO_\kappa),
 \qquad \norm V_X<\hat\delta_2.
\end{equation}
Moreover, $V$ is the unique perturbation of the form $\tau_yU-\Phi_\kappa$
satisfying $\vartheta_\kappa(V)=0$ and $\norm V_X<\hat\delta_2$, and depends
continuously on $U$.
If $U=\Phi_\kappa+W$ with $W=(w,k)$ and $\norm W_X<\hat\delta_1$,
the corresponding translation parameter satisfies
\begin{equation}\label{eq:uniform-shift-new}
 |y|\leq C|\ip{w}{Q_\kappa'}|\leq C\norm w_\infty.
\end{equation}
\end{lemma}

The proof is based on the implicit function theorem (see, e.g.,
\cite[Propositions 6 and A.1]{BethuelGravejatSmets2014}). We give the proof in
Appendix~\ref{app:modulation} to justify the uniformity of the constants
as $\kappa\to0$.
\begin{proof}[Proof of Theorem~\ref{thm:main}]
Fix the constants $\delta_*,\rho_*,\kappa_*$ in
Proposition~\ref{prop:nonlinear-coercivity} and
$\hat\delta_1,\hat\kappa$ in Lemma~\ref{lem:modulation}.
Set $d=\min(\delta_*,\hat\delta_1)$ and choose
$0<\kappa_0\leq\min(\kappa_*,\hat\kappa)$ sufficiently small
so that \eqref{eq:separation} holds for
$0<\kappa\leq\kappa_0$.

We first show that \eqref{eq:local-stability-set}
implies the hypotheses of
Proposition~\ref{prop:nonlinear-coercivity} after modulation.
Let $U\in\mathcal T_\kappa(\delta_0,\rho_0,q_0)$.
By \eqref{eq:local-stability-set}, there exists $y_0\in\R$
such that $W=(w,g)=\tau_{y_0}U-\Phi_\kappa$ satisfies
\begin{equation}\label{eq:initial-perturbation}
 \norm W_X<\delta_0,\qquad \norm w_\infty<\rho_0\kappa^2.
\end{equation}
For $\delta_0<\hat\delta_1$, Lemma~\ref{lem:modulation}
applied to $\Phi_\kappa+W$ gives a translation $y$
such that
\[
 V=(v,h)=\tau_y(\Phi_\kappa+W)-\Phi_\kappa
 =\tau_{y+y_0}U-\Phi_\kappa
\]
satisfies \eqref{eq:modulation}. In particular,
\begin{equation}\label{eq:modulated-initial-distance}
 \norm V_X\leq C\dist_X(\Phi_\kappa+W,\cO_\kappa)
 \leq C\norm W_X.
\end{equation}
Moreover, by \eqref{eq:uniform-shift-new} and
\eqref{eq:initial-perturbation}, we have
$
 |y|\leq C\norm w_\infty<C\rho_0\kappa^2.
$
Since $v=\tau_yw+\tau_yQ_\kappa-Q_\kappa$ and
$\norm{Q_\kappa'}_\infty\leq C$ by
\eqref{eq:Rk-Qk-bound} and \eqref{eq:majorants},
we deduce from the mean value theorem,
\eqref{eq:initial-perturbation} and
\eqref{eq:modulated-initial-distance} that
\begin{equation}\label{eq:uniform-norm-modulated}
 \norm V_X\leq C\norm W_X<C\delta_0,\qquad
 \norm v_\infty\leq\norm w_\infty+|y|\norm{Q_\kappa'}_\infty
 \leq C\rho_0\kappa^2.
\end{equation}
We can choose $\delta_0,\rho_0>0$, 
independent of $q_0$, 
sufficiently small so that
\begin{equation}\label{eq:modulated-initial-smallness}
 \norm V_X<d/2,\qquad \norm v_\infty<\rho_*\kappa^2/2.
\end{equation}
Thus the hypotheses of
Proposition~\ref{prop:nonlinear-coercivity} are satisfied.
In particular, $\mathscr L_\kappa(U)\geq0$.

Let now $U_0\in\mathcal T_\kappa(\delta_0,\rho_0,q_0)$.
By Theorem~\ref{thm:Cauchy}, there exists a unique maximal
solution $U\in C((-T_-,T_+);X^2)$ with initial condition
$U_0$, where $T_-,T_+\in(0,\infty]$.
Set
\[
I=\bigl\{t\in(-T_-,T_+):
 \dist_X(U(t),\cO_\kappa)<\hat\delta_1\bigr\}.
\]
By Lemma~\ref{lem:modulation}, for every $t\in I$,
there exists a unique modulated perturbation
$V(t)=(v(t),h(t))$ satisfying \eqref{eq:modulation},
which depends continuously on $t$ in $X$.
By \eqref{eq:modulated-initial-smallness}, we have
$0\in I$,
$
 \norm{V(0)}_X<d/2,$
and $ \norm{v(0)}_\infty<\rho_*\kappa^2/2.$
We define
\begin{equation}\label{eq:bootstrap-set}
 \mathcal J=\bigl\{t\in I:
 \norm{V(t)}_X<d,\quad
 \norm{v(t)}_\infty<\rho_*\kappa^2\bigr\},
\end{equation}
and the maximal forward bootstrap time by
\begin{equation}\label{eq:bootstrap-time}
 T_*:=\sup\bigl\{T\in(0,T_+):[0,T]\subset\mathcal J\bigr\}.
\end{equation}
By continuity of $U$ and $V$ in $X$ and the embedding
$H^1(\R)\hookrightarrow L^\infty(\R)$, the sets $I$
and $\mathcal J$ are open. Since $0\in\mathcal J$,
we have $0<T_*\leq T_+$.
Notice that, for every $t\in[0,T_*)$, the perturbation $V(t)$
satisfies the hypotheses of
Proposition~\ref{prop:nonlinear-coercivity}.
By translation invariance and conservation of
$\mathscr L_\kappa$, we have
\begin{equation}\label{eq:modulated-lyapunov-conservation}
 \mathscr L_\kappa(\Phi_\kappa+V(t))
 =\mathscr L_\kappa(U(t))=\mathscr L_\kappa(U_0).
\end{equation}
Hence, by \eqref{eq:nonlinear-component-bounds} and the hypothesis
$\mathscr L_\kappa(U_0)<q_0\kappa^5$, we conclude that 
\begin{equation}\label{eq:dynamic}
 \begin{aligned}
 &\norm{V(t)}_X\leq\frac C\kappa
 \mathscr L_\kappa(U_0)^{1/2}
 <C\sqrt{q_0}\,\kappa^{3/2},\quad 
 \norm{v(t)}_\infty\leq\frac C{\sqrt\kappa}
 \mathscr L_\kappa(U_0)^{1/2}
 <C\sqrt{q_0}\,\kappa^2,\\
 &|\Delta_\kappa\cP(U(t))|\leq
 C\sqrt{\kappa\mathscr L_\kappa(U_0)}
 <C\sqrt{q_0}\,\kappa^3.
 \end{aligned}
\end{equation}
We can choose $q_0>0$ sufficiently small so that
$
 C\sqrt{q_0}\,\kappa_0^{3/2}<d/2,$
 and 
 $C\sqrt{q_0}<\rho_*/2.$
It follows from \eqref{eq:dynamic} that
\begin{equation}\label{eq:bootstrap-improved}
 \norm{V(t)}_X<d/2,\qquad
 \norm{v(t)}_\infty<\rho_*\kappa^2/2,
 \qquad t\in[0,T_*).
\end{equation}

We claim that $T_*=T_+$. Suppose by contradiction that
$T_*<T_+$. By \eqref{eq:modulation} and
\eqref{eq:bootstrap-improved}, we have
\[
 \dist_X(U(t),\cO_\kappa)\leq\norm{V(t)}_X<d/2,
 \qquad t\in[0,T_*).
\]
Since $U$ is continuous in $X$ at $T_*$, 
we conclude that 
$
 \dist_X(U(T_*),\cO_\kappa)\leq d/2<\hat\delta_1,
$
so that  $T_*\in I$ and, by Lemma~\ref{lem:modulation},
$V(t)$ is well defined and continuous in $X$ near $T_*$.
Passing to the limit in \eqref{eq:bootstrap-improved}
as $t\to T_*^-$, we obtain
\begin{equation}\label{eq:bootstrap-endpoint}
 \norm{V(T_*)}_X\leq d/2<d,\qquad
 \norm{v(T_*)}_\infty\leq\rho_*\kappa^2/2<\rho_*\kappa^2.
\end{equation}
Therefore, by \eqref{eq:bootstrap-set}, $T_*\in\mathcal J$.
Since $\mathcal J$ is open, there exists $\varepsilon>0$
such that $T_*+\varepsilon<T_+$ and
$[0,T_*+\varepsilon]\subset\mathcal J$.
This contradicts \eqref{eq:bootstrap-time}.
Hence $T_*=T_+$, and \eqref{eq:dynamic} holds on $[0,T_+)$.

The same argument for negative times shows that
\eqref{eq:dynamic} holds on the maximal lifespan
$(-T_-,T_+)$. By translation invariance of the norm
in $X$ and the first inequality in \eqref{eq:dynamic},
we have
\begin{equation}\label{eq:global-X-bound}
 \sup_{t\in(-T_-,T_+)}\norm{U(t)}_X
 \leq\norm{\Phi_\kappa}_X+C\sqrt{q_0}\,\kappa^{3/2}<\infty.
\end{equation}
By Lemma~\ref{lem:continuation}, we have
$T_-=T_+=\infty$. Combining \eqref{eq:modulation}
and \eqref{eq:dynamic}, we obtain \eqref{eq:trap}.

It remains to  prove \eqref{eq:sonic-relative}.
Set $\delta_\kappa=\dist_X(\cO_\kappa,\cO_0)$ and recall
from \eqref{eq:separation} that
$\delta_\kappa\geq c_d\kappa^{3/2}$.
Let $\theta=1/3$ and decrease $q_0$, if necessary,
so that $C\sqrt{q_0}<\theta c_d$.
Then, by \eqref{eq:modulation} and \eqref{eq:dynamic},
we have
\begin{equation}\label{eq:tube-relative-width}
 \sup_{t\in\R}\dist_X(U(t),\cO_\kappa)
 \leq C\sqrt{q_0}\,\kappa^{3/2}<\theta\delta_\kappa.
\end{equation}
By translation invariance of the norm in $X$,
$\dist_X(\tau_y\Phi_\kappa,\cO_0)=\delta_\kappa,$
for all $ y\in\R$.
Hence, since the distance to a set is a $1$-Lipschitz function,
we deduce that
\[
 \left|\dist_X(U(t),\cO_0)-\delta_\kappa\right|
 \leq\norm{U(t)-\tau_y\Phi_\kappa}_X,
 \qquad \fa t,y\in\R.
\]
Taking the infimum over $y\in\R$ and using
\eqref{eq:tube-relative-width}, we obtain
\begin{equation}\label{eq:sonic-distance-difference}
 \left|\dist_X(U(t),\cO_0)-\delta_\kappa\right|
 \leq\dist_X(U(t),\cO_\kappa)<\theta\delta_\kappa.
\end{equation}
Therefore, for every $t\in\R$,
\begin{equation}\label{eq:sonic-distance-comparison}
 (1-\theta)\delta_\kappa\leq\dist_X(U(t),\cO_0)
 \leq(1+\theta)\delta_\kappa.
\end{equation}
Using the lower bound in \eqref{eq:sonic-distance-comparison}
at $t=0$ and the upper bound for every $t\in\R$, we get
\[
 \sup_{t\in\R}\dist_X(U(t),\cO_0)
 \leq(1+\theta)\delta_\kappa
 \leq\frac{1+\theta}{1-\theta}\dist_X(U_0,\cO_0)
 =2\dist_X(U_0,\cO_0),
\]
which proves \eqref{eq:sonic-relative}.
\end{proof}

\begin{corollary}\label{geo:prop:momentum-distance}
After decreasing $q_0$ and $\kappa_0$ in Theorem~\ref{thm:main},
there exist $c,C>0$ such that, for every $0<\kappa\leq\kappa_0$ and
$U_0\in\mathcal T_\kappa(\delta_0,\rho_0,q_0)$,
\begin{equation}\label{geo:eq:momentum-distance}
 c\dist_X(U_0,\cO_0)^2
 \leq\cP(U_0)-\cP(\Phi_0)
 \leq C\dist_X(U_0,\cO_0)^2.
\end{equation}
In particular, $\cP(U_0)>\cP(\Phi_0)$.
\end{corollary}
\begin{proof}
By \eqref{eq:dynamic} at $t=0$ and \eqref{eq:branch-momentum}, we have
\[
 \cP(U_0)-\cP(\Phi_0)=\Delta_\kappa\cP(U_0)+m_\kappa
 =\bigl[\tfrac83+O(\kappa^2+\sqrt{q_0})\bigr]\kappa^3.
\]
Hence, for $q_0$ and $\kappa_0$ sufficiently small,
\[
 c\kappa^3\leq\cP(U_0)-\cP(\Phi_0)\leq C\kappa^3.
\]
By \eqref{eq:sonic-distance-comparison} at $t=0$ and \eqref{eq:separation},
$c\kappa^{3/2}\leq\dist_X(U_0,\cO_0)\leq C\kappa^{3/2}$, which gives
\eqref{geo:eq:momentum-distance}.
\end{proof}

\section{Description of blow-up}
\label{sec:blowup-instability}

\subsection{Representation of the rational solution}

We first recover the solution in \eqref{bu:eq:real-rational-fields} from the
Darboux transformation of Li and Wang~\cite[Theorem~1, Remark~1 and
eqs.~(38), (43), (46)]{LiWang2026}; see also the related rational constructions
in \cite{NakamuraHirota1985,Sachs1988,Clarkson2009}.
If $(U,W)$ solves their system (5) in variables $(\xi,s)$, then
$(U,V)$, where $V=W+U^2/4$, solves their system (1). The change of variables
\[
 x=2\xi+b_a,\qquad t=2s,\qquad u(t,x)=U(\xi,s),\qquad
 \eta(t,x)=V(\xi,s)-1
\]
transforms that system into \eqref{eq:KBK}.
In their formulas (43) and (46), take the seed $(0,1)$, the spectral
parameter $\lambda_0=1$, and
$c_1=0$, $c_2=1$, $c_1^{(1)}=a^3/12$, $c_2^{(1)}=0$.
Writing $z=\xi-s$, we obtain
\[
 \varphi_0=z,\qquad \varphi_0^{(1)}=a^3/12-s-z^3/3,\qquad
 f_1=\frac{2z}{3}+\frac{a^3/12-s}{z^2}
     =\frac{y^3+\rho_a(t)}{3y^2},
\]
where $f_1$ follows by solving the two equations in (43), and $y=2z$.
Formula (38) then yields, for $y\ne0$,
\[
 U(\xi,s)=\frac{2\pa_\xi f_1}{1+f_1^2}
 =\frac{12y(y^3-2\rho_a(t))}{D_a(t,x)}=u^a(t,x).
\]
We use the single-pole reconstruction in \cite[eq.~(23)]{LiWang2026}
with $b=(1+f_1^2)^{-1/2}$ and $g=-f_1-2/y$. Since $\pa_\xi=2\pa_y$,
we have $W=1+4\pa_y(gb)/b+4\pa_y^2b/b$. Set $p=b_y/b$. Then
\[
 \eta^a=W+U^2/4-1=4\left(g_y+gp+p_y+p^2+\frac{(f_1)_y^2}{(1+f_1^2)^2}\right).
\]
Using $(f_1)_y+2f_1/y=1$ and $p=-f_1(f_1)_y/(1+f_1^2)$, we obtain
\[
 g_y+gp+p^2+\frac{(f_1)_y^2}{(1+f_1^2)^2}
 =\frac{2}{y^2}+\frac{(f_1)_y}{1+f_1^2}\left((f_1)_y+\frac{2f_1}{y}-1\right)=\frac{2}{y^2}.
\]
Since $b=3y^2/\sqrt{D_a}$, we have $p=2/y-(\pa_y\log D_a)/2$.
We set $f=y^3+3iy^2+\rho_a(t)$, so that $D_a=f\overline f$. Using also
the formula for $u^a$, we obtain
\begin{equation}\label{app:eq:logarithmic-fields}
 u^a=2i\pa_x\log(f/\overline f),\qquad
 \eta^a=4p_y+8/y^2=-2\pa_x^2\log D_a.
\end{equation}
Using $\pa_xD_a=6y^2(y^3+6y+\rho_a)$ and
$\pa_x^2D_a=6y(5y^3+18y+2\rho_a)$, we recover the second formula
in \eqref{bu:eq:real-rational-fields}.
Since $\rho_a(t)>0$ for $t<T_a$, we have $D_a>0$ on $\R$.
Thus we can extend both functions smoothly through $y=0$, and
\eqref{eq:KBK} holds there by continuity. From the explicit formulas,
we deduce that $u^a,\eta^a=O(|x|^{-2})$ and the decay at infinity of all their spatial
derivatives, locally uniformly in time. Hence
$\Psi^a\in C(( -\infty,T_a);H^m\times H^m)$ for every integer $m\geq0$.

To prove \eqref{bu:eq:sonic-decomposition}, let $\zeta_j(t)$,
$j\in\{0,+,-\}$, be the roots of
\begin{equation}\label{bu:eq:cubic-roots}
 z^3+3iz^2+\rho_a(t)=0.
\end{equation}
We notice that the roots are simple, since $f_y=3y(y+2i)$ and neither $0$ nor $-2i$ is a root.
Moreover, $f$ does not vanish on either axis: on the real axis
$\Im f(y)=3y^2$, and on the imaginary axis $\Re f(is)=\rho_a(t)>0$.
For large $\rho_a(t)$ the roots have the expansion
\begin{equation}\label{bu:eq:root-expansion}
 \zeta_j=A\omega_j-i-\frac1{A\omega_j}+O(A^{-2}),\qquad
 A=\rho_a(t)^{1/3},\quad \omega_0=-1,\quad
 \omega_\pm=\frac{1\pm i\sqrt3}{2}.
\end{equation}
Indeed, setting $z=Aw-i$ and $\varepsilon=A^{-1}$ in
\eqref{bu:eq:cubic-roots}, we obtain $w^3+1+3\varepsilon^2w-2i\varepsilon^3=0$.
By the implicit function theorem, the roots near $\omega_j$ are analytic in
$\varepsilon$. Differentiating this equation at $\varepsilon=0$ gives
$w'(0)=0$ and $3\omega_j^2w''(0)+6\omega_j=0$, so that
$w=\omega_j-\varepsilon^2/\omega_j+O(\varepsilon^3)$,
which  proves \eqref{bu:eq:root-expansion}.
Since the roots cannot cross the axes or coalesce for $\rho_a>0$,
\eqref{bu:eq:root-expansion} fixes their labelling on the whole interval:
$\Re\zeta_0<0$, $\Re\zeta_\pm>0$, $\Im\zeta_+>0$ and
$\Im\zeta_0,\Im\zeta_-<0$.

With $x_c(t)=t+b_a$, define
\begin{equation}\label{bu:eq:pole-parameters}
 c_j(t)=x_c(t)+\Re\zeta_j(t),\qquad \lambda_j(t)=|\Im\zeta_j(t)|,
 \qquad j\in\{0,+,-\},
\end{equation}
and, for $c\in\R$ and $d>0$, set
\begin{equation}\label{bu:eq:scaled-profiles}
 q_{c,d}(x)=\frac1d Q_0\left(\frac{x-c}{d}\right),\qquad
 r_{c,d}(x)=\frac1{d^2}R_0\left(\frac{x-c}{d}\right).
\end{equation}
By factorizing $f$, we have $f_x/f=\sum_j(y-\zeta_j)^{-1}$ and
$D_a=\prod_j((x-c_j)^2+\lambda_j^2)$. In view of
\eqref{eq:profiles:sonic} and \eqref{app:eq:logarithmic-fields}, the root
with imaginary part $\beta=\Im\zeta_j$ contributes to $u^a$ and $\eta^a$ by
\[
 -\frac{4\beta}{(x-c_j)^2+\beta^2}=-\sgn(\beta)q_{c_j,|\beta|}(x),\qquad
 -2\pa_x^2\log((x-c_j)^2+\beta^2)=r_{c_j,|\beta|}(x),
\]
respectively. This proves \eqref{bu:eq:sonic-decomposition}, with the
indices $1,2,3$ corresponding to $0,+,-$.

\subsection{Proof of Theorem~\ref{bu:thm:explicit}}

\begin{proof}[Proof of Theorem~\ref{bu:thm:explicit}]
We first prove \eqref{bu:eq:initial-close}. By a change of variables in
\eqref{bu:eq:scaled-profiles}, for every integer $j\geq0$,
\begin{equation}\label{bu:eq:scaled-norms}
 \norm{\pa_x^j q_{c,d}}_2=d^{-j-1/2}\norm{Q_0^{(j)}}_2,\qquad
 \norm{\pa_x^j r_{c,d}}_2=d^{-j-3/2}\norm{R_0^{(j)}}_2.
\end{equation}
Writing $z=(x-c)/d$, the derivatives of $\pa_x^j q_{c,d}$ with respect to
$c$ and $d$ are $-d^{-j-2}Q_0^{(j+1)}(z)$ and
$-d^{-j-2}((j+1)Q_0^{(j)}(z)+zQ_0^{(j+1)}(z))$, respectively.
Using \eqref{eq:profiles:sonic}, we conclude that
\begin{equation}\label{bu:eq:parameter-bounds}
 \norm{\pa_c\pa_x^j q_{c,d}}_2+\norm{\pa_d\pa_x^j q_{c,d}}_2
 \leq C_j d^{-j-3/2},
\end{equation}
and the same computation for $r_{c,d}$ gives the bound $C_jd^{-j-5/2}$.
Hence the maps $(c,d)\mapsto q_{c,d}$ and $(c,d)\mapsto r_{c,d}$ are locally
Lipschitz in $H^m$. The Lipschitz constants are uniform with respect to $c$
when $d$ belongs to a compact subset of $(0,\infty)$.

At $t=0$, write $c_j=c_j(0)$ and $d_j=\lambda_j(0)$.
By \eqref{bu:eq:parameters}, \eqref{bu:eq:root-expansion} and
\eqref{bu:eq:pole-parameters}, we have
\[
 |c_0|+|d_0-1|=O(a^{-2}),\qquad d_\pm\sim\tfrac{\sqrt3}{2}a,
 \qquad |c_+-c_-|=O(a^{-2}),\quad |d_+-d_-|=O(1).
\]
Thus the local Lipschitz estimates give
\[
 \norm{q_{c_0,d_0}-Q_0}_{H^m}+\norm{r_{c_0,d_0}-R_0}_{H^m}
 \leq C_ma^{-2}.
\]
Integrating \eqref{bu:eq:parameter-bounds} along the segment joining
$(c_+,d_+)$ to $(c_-,d_-)$, we get
\[
 \norm{\pa_x^j(q_{c_-,d_-}-q_{c_+,d_+})}_2
 \leq C_j a^{-j-3/2}(|c_+-c_-|+|d_+-d_-|)\leq C_j a^{-j-3/2}.
\]
On the other hand, \eqref{bu:eq:scaled-norms} yields
\[
 \norm{\pa_x^j r_{c_+,d_+}}_2+\norm{\pa_x^j r_{c_-,d_-}}_2
 \leq C_j a^{-j-3/2}.
\]
Summing over $0\leq j\leq m$ and using \eqref{bu:eq:sonic-decomposition}
proves \eqref{bu:eq:initial-close}.

We next establish \eqref{bu:eq:core-convergence}. Set $\lambda=\sqrt{T_a-t}$,
so that $\rho_a(t)=6\lambda^2$ by \eqref{bu:eq:parameters}. At $\lambda=0$,
the polynomial in \eqref{bu:eq:cubic-roots} has a simple root $-3i$.
For the two remaining roots, writing $z=\lambda w$ gives
$\lambda w^3+3iw^2+6=0$, whose roots at $\lambda=0$ are $\pm(1+i)$.
The implicit function theorem then gives
\begin{equation}\label{bu:eq:small-roots}
 \zeta_0=-\lambda(1+i)+O(\lambda^2),\qquad
 \zeta_+=\lambda(1+i)+O(\lambda^2),\qquad
 \zeta_-=-3i+O(\lambda^2).
\end{equation}
Define the rescaled profiles by
\begin{equation}\label{bu:eq:blowup-scaling}
 \widehat u_\lambda(z)=\lambda u^a(t,x_c(t)+\lambda z),\qquad
 \widehat\eta_\lambda(z)=\lambda^2\eta^a(t,x_c(t)+\lambda z).
\end{equation}
By \eqref{bu:eq:scaled-profiles}, in \eqref{bu:eq:sonic-decomposition}
these rescalings correspond to replacing $(c_j,\lambda_j)$ by
$(\Re\zeta_j/\lambda,|\Im\zeta_j|/\lambda)$.
By \eqref{bu:eq:small-roots}, these pairs converge to $(-1,1)$ and $(1,1)$
for $j=0,+$, while the width of the third profile tends to infinity.
Using the local Lipschitz estimates and \eqref{bu:eq:scaled-norms},
we obtain in $H^m\times H^m$, for every integer $m\geq0$,
\[
 (\widehat u_\lambda,\widehat\eta_\lambda)\to
 (Q_0(\cdot+1)-Q_0(\cdot-1),\ R_0(\cdot+1)+R_0(\cdot-1)).
\]
The explicit expressions in \eqref{bu:eq:singular-core} follow from
\eqref{eq:profiles:sonic} and
$(1+(z+1)^2)(1+(z-1)^2)=z^4+4$, using
$R_0(z)=-2\pa_z^2\log(1+z^2)$, which establishes \eqref{bu:eq:core-convergence}.

By \eqref{bu:eq:blowup-scaling},
\[
 \lambda^3\norm{\Psi^a(t)}_X^2=\lambda^2\norm{\widehat u_\lambda}_2^2
 +\norm{\pa_z\widehat u_\lambda}_2^2+\norm{\widehat\eta_\lambda}_2^2
 \rightarrow\norm{U_*'}_2^2+\norm{N_*}_2^2>0,
\]
where the limit follows from \eqref{bu:eq:core-convergence} with $m=1$.
This proves \eqref{bu:eq:energy-blowup}. Since the rational solution exists
in $X^2$ for all $t<T_a$, by uniqueness in Theorem~\ref{thm:Cauchy},
we have $T_+(\Psi_0^a)\geq T_a$.
Since $\norm{\Psi^a(t)}_X\to+\infty$ as $t\uparrow T_a$,
we conclude that $T_+(\Psi_0^a)=T_a$.
Moreover, since translations preserve the $X$ norm,
\begin{equation}\label{bu:eq:orbital-divergence}
 \dist_X(\Psi^a(t),\cO_0)\geq\norm{\Psi^a(t)}_X-\norm{\Phi_0}_X
 \rightarrow+\infty\qquad\text{as }t\uparrow T_a.
\end{equation}
Together with \eqref{bu:eq:initial-close} for $m=2$, this proves the
strong orbital instability of $\Phi_0$.

Finally, we prove \eqref{bu:eq:critical-invariants}. For $t<T_a$, set
$A=\rho_a(t)^{1/3}$ and $s_a(t)=t+b_a-A+A^{-1}$. The formulas in
\eqref{bu:eq:parameters} and \eqref{bu:eq:real-rational-fields} give
$\Psi^a(t,\cdot+s_a(t))=\Psi_0^A$. Since $A\to\infty$ as $t\to-\infty$,
\eqref{bu:eq:initial-close} implies convergence of this translated solution
to $\Phi_0$ in $X$. Since $\cH$ and $\cP$ are conserved, translation invariant
and continuous in $X$, we deduce from
\eqref{eq:soliton-invariants} that
\[
 \cH(\Psi^a(t))=\cH(\Phi_0)=0,\qquad \cP(\Psi^a(t))=\cP(\Phi_0)=-4\pi.
\]
Hence, using \eqref{Q0R0},
\eqref{bu:eq:sonic-decomposition} and \eqref{bu:eq:scaled-profiles},
\[
 \int_\R u^a(t,x)\,dx=\sum_{j=1}^3\sigma_j\int_\R Q_0\dd=4\pi,
 \qquad \int_\R\eta^a(t,x)\,dx=\sum_{j=1}^3\lambda_j(t)^{-1}\int_\R R_0\dd=0.
\]
\qedhere
\end{proof}

\begin{proof}[Proof of Lemma~\ref{bu:lem:quantitative-proximity}]

Set $a_\kappa=\kappa^{-2}$.
By \eqref{bu:eq:critical-invariants} and \eqref{eq:soliton-invariants},
$\cH(\Psi_0^{a_\kappa})=0$ and $\cP(\Psi_0^{a_\kappa})=\cP(\Phi_0)$.
Using \eqref{action}, \eqref{eq:lyapunov} and \cb{\eqref{eq:soliton-invariants}}, we obtain
\[
 \mathscr L_\kappa(\Psi_0^{a_\kappa})
 =\omega_\kappa m_\kappa-\tfrac83\kappa^3+\frac{m_\kappa^2}{8\kappa}.
\]
By \cb{\eqref{eq:branch-momentum}}, $m_\kappa=\frac83\kappa^3+\frac45\kappa^5+O(\kappa^7)$,
and $\omega_\kappa=1-\frac12\kappa^2+O(\kappa^4)$. Hence
\[
 \mathscr L_\kappa(\Psi_0^{a_\kappa})
 =\left(\tfrac45-\tfrac43+\tfrac89\right)\kappa^5+O(\kappa^7)
 =\tfrac{16}{45}\kappa^5+O(\kappa^7),
\]
which proves \eqref{bu:eq:quantitative-lyapunov}.

By \eqref{bu:eq:initial-close} and \eqref{eq:branch-upper}, we have
\[
 \norm{\Psi_0^{a_\kappa}-\Phi_\kappa}_X
 \leq\norm{\Psi_0^{a_\kappa}-\Phi_0}_X+\norm{\Phi_0-\Phi_\kappa}_X
 \leq C(a_\kappa^{-3/2}+\kappa^{3/2})\leq C\kappa^{3/2}.
\]
By the Sobolev embedding $H^1(\R)\hookrightarrow L^\infty(\R)$,
\eqref{bu:eq:initial-close} and \eqref{bu:eq:profile-uniform-separation}, we obtain
\[
 \norm{u_0^{a_\kappa}-Q_\kappa}_\infty
 \leq C\norm{\Psi_0^{a_\kappa}-\Phi_0}_X+\norm{Q_0-Q_\kappa}_\infty
 \leq C\kappa^3+\frac{2\kappa^2}{1+\omega_\kappa}=\kappa^2+O(\kappa^3).
\]
Finally, by \eqref{bu:eq:parameters}, at $t=0$ and $x=-a^{-1}$ we have
$y=-a$, $\rho_a(0)=a^3$ and $D_a(0,-a^{-1})=9a^4$.
Thus \eqref{bu:eq:real-rational-fields} yields $u_0^a(-a^{-1})=4$.
Using \eqref{eq:profiles:0}, we deduce
\[
 \norm{u_0^{a_\kappa}-Q_\kappa}_\infty
 \geq 4-Q_\kappa(-a_\kappa^{-1})\geq4-Q_\kappa(0)
 =\frac{2\kappa^2}{1+\omega_\kappa}>\kappa^2.
\qedhere
\]
\end{proof}
\begin{proof}[Proof of Proposition~\ref{bu:prop:non-minimality}]
Let us set $\Psi_0^a=(u_0^a,\eta_0^a)$ and
\begin{equation}
    \label{def:Ga}
 G_a=\eta_0^a+\frac12(u_0^a)^2,\qquad
 \lambda_a=\frac{\ip{G_a}{u_0^a}}{\norm{u_0^a}_2^2},\qquad
 Z_a=G_a-\lambda_a u_0^a.
\end{equation}
Then $\ip{u_0^a}{Z_a}=0$. We define
$\widetilde\Psi_0^a=(u_0^a,\eta_0^a-Z_a)$.
Using the momentum formula \eqref{eq:HP} and
\eqref{bu:eq:critical-invariants}, we obtain
$$
 \cP(\widetilde\Psi_0^a)
 =\cP(\Psi_0^a)-\ip{u_0^a}{Z_a}
 =\cP(\Phi_0).
$$
Moreover, since $G_a=Z_a+\lambda_a u_0^a$, the expression
for $\cH$ in \eqref{eq:HP}, together with \eqref{def:Ga}, gives
\begin{align*}
 \cH(\widetilde\Psi_0^a)-\cH(\Psi_0^a)
 &=-\ip{\eta_0^a+\tfrac12(u_0^a)^2}{Z_a}
       +\frac12\|Z_a\|_2^2
 =-\frac12\|Z_a\|_2^2.
\end{align*}
To prove that this difference is strictly negative, we show that $Z_a\neq0$.
Indeed, at $t=0$ set $r=(2a^3)^{1/3}$ and take $x=b_a+r$.
Then $y=r$ and $\rho_a(0)=a^3=r^3/2$; by
\eqref{bu:eq:real-rational-fields},
$$
 u_0^a(b_a+r)=0,\qquad
 G_a(b_a+r)=\eta_0^a(b_a+r)
 =\frac{32}{r^2(r^2+4)}>0.
$$
Hence $Z_a\neq0$. Since $\cH(\Psi_0^a)=\cH(\Phi_0)=0$,
we conclude that $\cH(\widetilde\Psi_0^a)<\cH(\Phi_0)$.

It remains to check the convergence in \eqref{bu:eq:nonminimal-data}.
By \eqref{bu:eq:initial-close}, $u_0^a\to Q_0$ in $H^2$
and $\eta_0^a\to R_0$ in $H^1$.
The one-dimensional Sobolev product estimates and
$R_0+Q_0^2/2=Q_0$ show that $G_a\to Q_0$ in $H^1$.
Hence, $\lambda_a\to1$ and $Z_a\to0$ in $H^1$.
This proves $\widetilde\Psi_0^a\to\Phi_0$ in $X^2$.

For the last assertion, fix $\varepsilon,M>0$ and choose $a$ large
enough that $\|\Psi_0^a-\Phi_0\|_{X^2}<\varepsilon/2$.
By \eqref{bu:eq:orbital-divergence}, there exists
$t_*\in(0,T_a)$ such that
$\dist_X(\Psi^a(t_*),\cO_0)>M+1$.
For $s\in(0,1]$, put
$\widetilde\Psi_0^{a,s}=(u_0^a,\eta_0^a-sZ_a)$.
As above, $\cP(\widetilde\Psi_0^{a,s})=\cP(\Phi_0)$ and
$$
 \cH(\widetilde\Psi_0^{a,s})-\cH(\Phi_0)
 =-\left(s-\frac{s^2}{2}\right)\|Z_a\|_2^2<0.
$$
For $s>0$ sufficiently small,
$\|\widetilde\Psi_0^{a,s}-\Psi_0^a\|_{X^2}<\varepsilon/2$;
by the continuous dependence in $X^2$ in Theorem~\ref{thm:Cauchy},
the corresponding solution $U^{a,s}$ exists on $[0,t_*]$ and is close
to $\Psi^a$ there. In particular,
$\dist_X(U^{a,s}(t_*),\cO_0)>M$.
\end{proof}

\section{Numerical experiments}
\label{sec:numerics-sigma}
The aim of this section is to illustrate how the sonic soliton is a threshold, that can be perturbed in a simple way to obtain a soliton resolution behavior or a blowup in finite time. More precisely, we 
consider perturbations of the form
\begin{equation}\label{eq:numerics-sigma-data}
 U_0^\sigma=(Q_0,R_0+\sigma Q_0),\qquad \sigma\in\R.
\end{equation}
By \eqref{eq:profiles:sonic}, we have $\norm{Q_0}_2^2=8\pi$ and
$R_0+Q_0^2/2=Q_0$. Hence, by \eqref{eq:HP} and
\eqref{eq:soliton-invariants},
\begin{equation}\label{bu:eq:sigma-H}
 \cP(U_0^\sigma)-\cP(\Phi_0)=8\pi\sigma,\qquad
 \cH(U_0^\sigma)=8\pi\sigma+4\pi\sigma^2,
\end{equation}
where the energy identity follows from
\[
 \cH(U_0^\sigma)-\cH(\Phi_0)
 =\sigma\int_\R Q_0(R_0+Q_0^2/2)\dd
 +\frac{\sigma^2}{2}\norm{Q_0}_2^2.
\]
For $\sigma>0$ sufficiently small, it follows from
\eqref{eq:branch-momentum} and \eqref{eq:branch-momentum-derivative}
that there exists a unique $\kappa\in(0,1)$ such that
$\cP(U_0^\sigma)=\cP(\Phi_\kappa)$, and we have the relation
\begin{equation}\label{eq:critical-sigma-kappa-exact}
 \sigma=\frac{m_\kappa}{8\pi}
 =\frac{\arcsin\kappa-\kappa\sqrt{1-\kappa^2}}{2\pi}
 =\frac{\kappa^3}{3\pi}+O(\kappa^5).
\end{equation}
Using \eqref{eq:lyapunov}, \eqref{bu:eq:sigma-H},
 \eqref{eq:critical-sigma-kappa-exact}, \eqref{eq:soliton-invariants}
 and \eqref{eq:branch-momentum}, we obtain
\begin{equation}\label{mi:eq:critical-energy}
\begin{aligned}
 \mathscr L_\kappa(U_0^\sigma)
 &=\cH(U_0^\sigma)-\cH(\Phi_\kappa)
 =m_\kappa-\tfrac83\kappa^3+\frac{m_\kappa^2}{16\pi}
 =\tfrac45\kappa^5+O(\kappa^6).
\end{aligned}
\end{equation}
Thus $\mathscr L_\kappa(U_0^\sigma)/\kappa^5\to4/5$ as $\sigma\to0^+$.

Moreover, by \eqref{eq:numerics-sigma-data},
\[
 \dist_X(U_0^\sigma,\cO_0)^2
 \leq\norm{U_0^\sigma-\Phi_0}_X^2=8\pi\sigma^2.
\]
For $\sigma>0$, if $U_0^\sigma\in\mathcal T_\kappa(\delta_0,\rho_0,q_0)$
for some $0<\kappa\leq\kappa_0$, it follows from
\eqref{bu:eq:sigma-H} and \eqref{geo:eq:momentum-distance} that
\[
 8\pi\sigma\leq C\dist_X(U_0^\sigma,\cO_0)^2\leq8\pi C\sigma^2,
\]
which is impossible for $0<\sigma<1/C$.
Also, 
\eqref{bu:eq:sigma-H} and Corollary~\ref{geo:prop:momentum-distance}
exclude the case $\sigma<0$.
Thus, for nonzero $|\sigma|$, sufficiently small,
these data do not belong to any of the well-prepared sets of
Theorem~\ref{thm:main}. It is therefore natural to investigate whether the
sign of $\sigma$ leads to different dynamical behaviors. In the following
experiments, we consider $\sigma=\pm0.025$.

\subsection{Numerical scheme and validation criteria}
\label{subsec:num-scheme}
Since the sonic solitary wave travels with velocity one, it is convenient
to perform the computation in the sonic moving frame
$
y=x-t.
$
With a slight abuse of notation, we denote again by $(u,\eta)(t,y)$ the
solution in this moving frame, so that \eqref{eq:KBK} becomes:
\begin{equation}\label{eq}
	\begin{cases}
		u_t=\partial_y(u-\eta-u^2/2),\\
		\eta_t=\partial_y\left(\eta-u+u_{yy}-u\eta\right).
	\end{cases}
\end{equation}
In this manner, the sonic wave $\Phi_0=(Q_0,R_0)$ is stationary in these
coordinates.

We implement a Fourier pseudospectral discretization in space (on a periodic interval
$[-L/2,L/2)$ with $N$ equispaced points) and the classical
fourth-order Runge--Kutta method in time, which have been studied
extensively in the Boussinesq systems literature 
\cite{deFrutosOrtegaSanzSerna1991,ChengFengGottliebWang2015,XiaYang2020,XavierRinconAlfaroAmundsen2018,XavierRinconAlfaro2021}.
Spatial derivatives are evaluated by
Fourier multipliers, while nonlinear products are computed in physical space, and a
$2/3$ dealiasing rule is applied. 
We monitor the absolute drifts of the two quantities associated with the Hamiltonian and the momentum:
\begin{equation}
\label{drift}
    \delta_{\mathcal H}(t)
=\bigl|\mathcal H(U(t))-\mathcal H(U_0)\bigr|,
\qquad
\delta_{\mathcal P}(t)
=\bigl|\mathcal P(U(t))-\mathcal P(U_0)\bigr|,
\end{equation}
requiring during the computations that
$
	\delta_{\mathcal H}(t)\le 10^{-7}$  and 
$	\delta_{\mathcal P}(t)\le 10^{-8}$.
We also impose the condition 
$\mathcal E_{\rm tail}(t)\le 10^{-8},$
 where $\mathcal E_{\rm tail}$ measures the Fourier energy contained in the
upper $20\%$ of the retained spectrum.

\subsection{The stable case $\sigma>0$}
\label{subsec:numerics-sigma-positive}
\begin{figure}[ht]
 \centering
 \includegraphics[width=\textwidth]{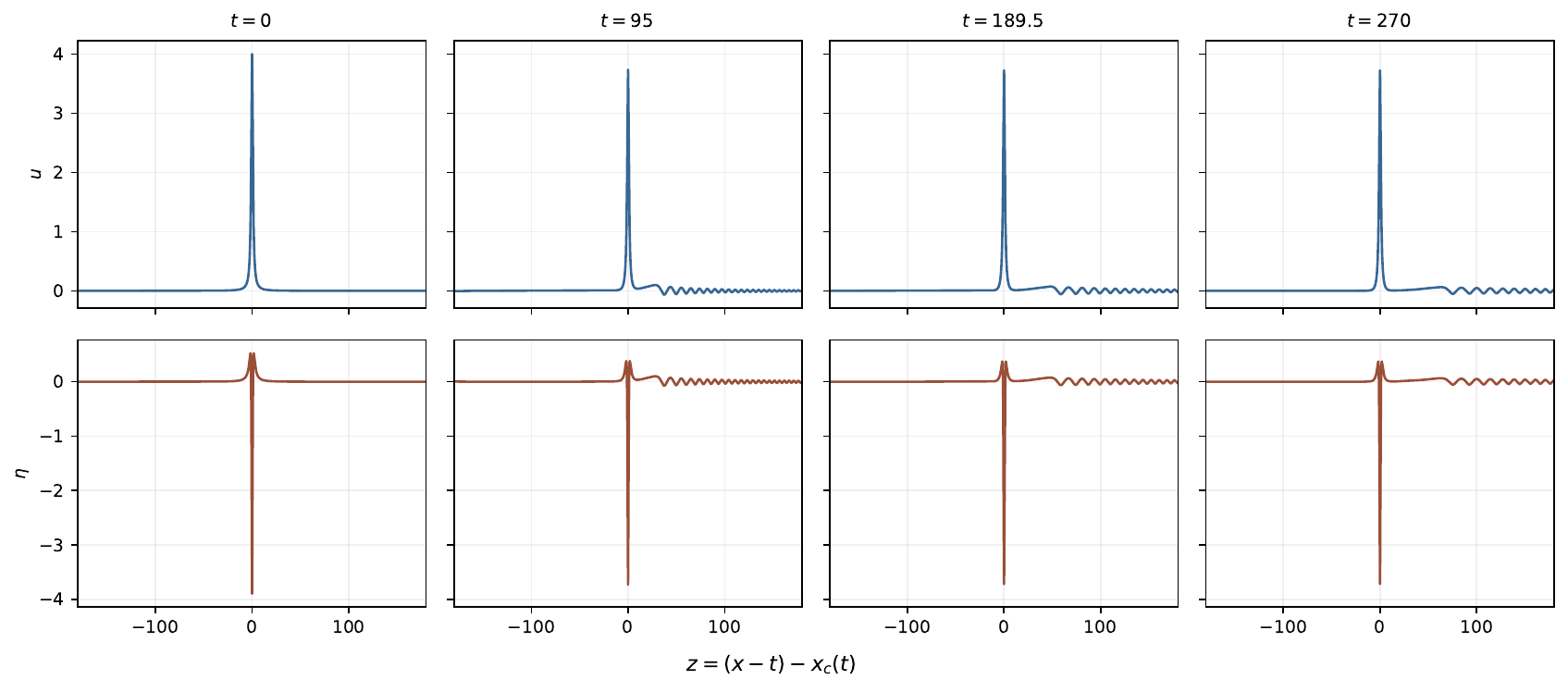}
\caption{Evolution for $\sigma=+0.025$ at $t=0$, $95$, $189.5$,
and $270$: $u$ (top) and $\eta$ (bottom) in the recentered
coordinate $z=(x-t)-x_c(t)$, with 
 $L=3200$ and $N=65536$.}
 \label{fig:numerics-plus-profiles}
\end{figure}

For $\sigma=+0.025$, the computation uses
$L=3200$, $N=65536$, and $\Delta t=7.8125\times10^{-5}$,
and we stop the computation at $t=284.5$.
Figure~\ref{fig:numerics-plus-profiles} shows the evolution
in the recentered coordinate $z=(x-t)-x_c(t)$, where
$x_c(t)$ denotes the position of the center of the main
profile in the moving coordinate $x-t$.
We observe an outgoing radiation
 moving away from the core.

\begin{figure}[ht]
 \centering
 \includegraphics[width=\textwidth]{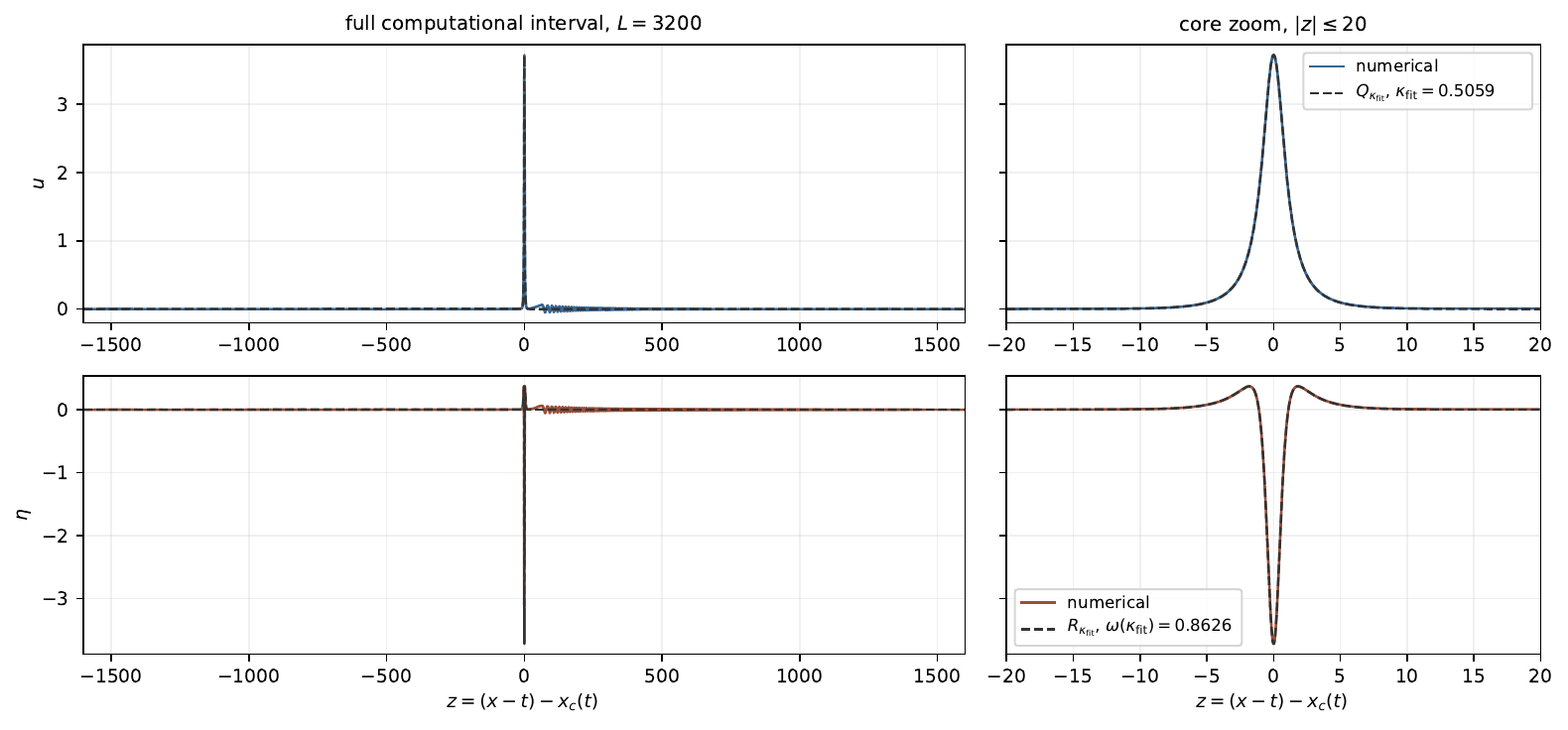}
 \caption{
 Comparison for $\sigma=+0.025$ at $t=270$: $u$ (top)
 and $\eta$ (bottom) in the recentered coordinate.
 The left column shows the complete periodic domain,
 while the right column zooms in on $[-20,20]$.
 The numerical solution is shown by solid curves, while 
 the fitted subsonic solitary wave with
 $\kappa_{\rm fit}=0.505902$ and
 $\omega(\kappa_{\rm fit})=0.862591$ by dashed curves.}
 \label{fig:numerics-plus-final-fit}
\end{figure}

In Figure~\ref{fig:numerics-plus-final-fit}, we display
the solution at time $t=270$ together with the subsonic
soliton $\Phi_{\kappa_{\rm fit}}$, where $\kappa_{\rm fit}$
is obtained by fitting the soliton profile to the numerical
solution near its center.
We obtain $\kappa_{\rm fit}=0.505902$, which corresponds
to the speed $\omega(\kappa_{\rm fit})=0.862591$.

Our simulations suggest that the solution remains close
to the branch of subsonic solitons. Moreover, the evolution shows a local relaxation of the solution to a subsonic soliton accompanied by some outgoing radiation.

\subsection{The singular case $\sigma<0$}
\label{subsec:numerics-sigma-negative}
\begin{figure}[ht]
 \centering
 \includegraphics[width=\textwidth]{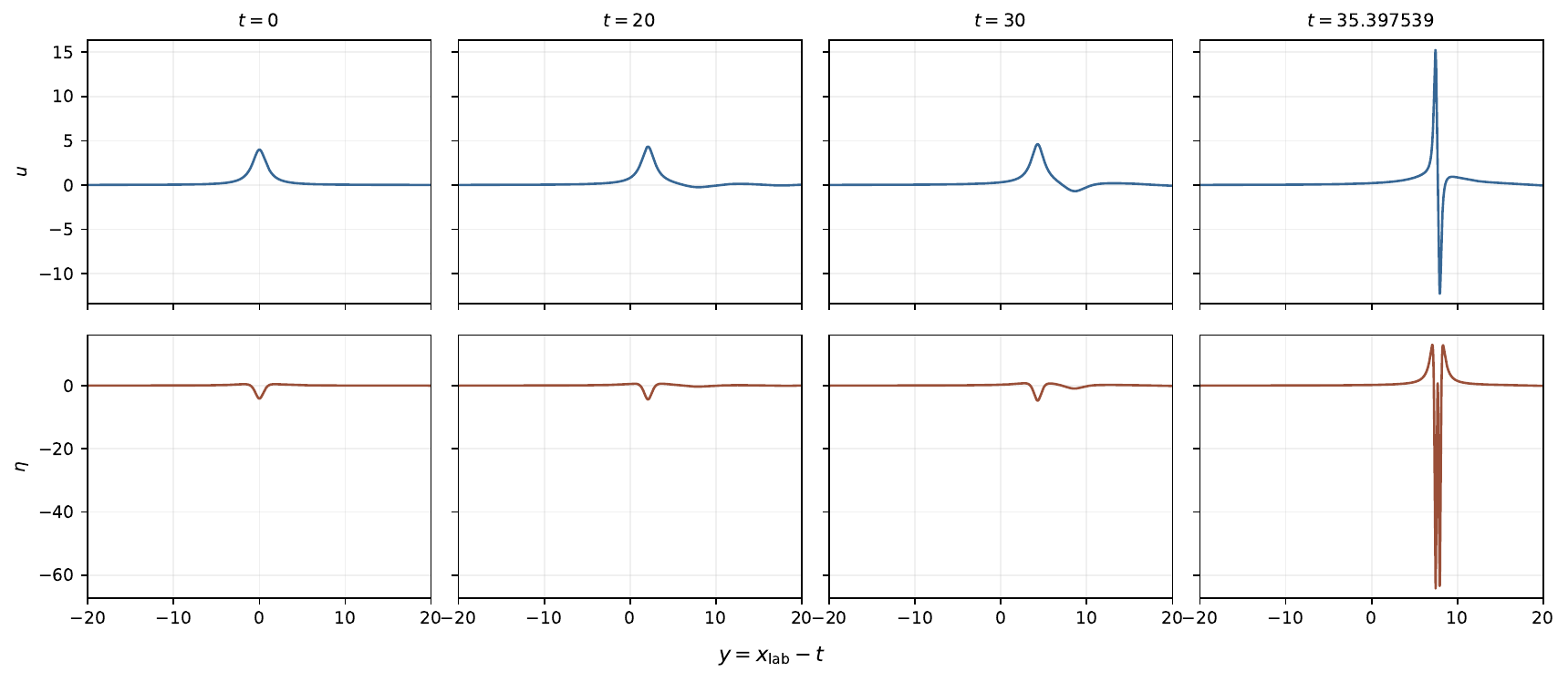}
 \caption{Evolution for $\sigma=-0.025$ at $t=0$, $20$, $30$, and
 $35.3975390625$: $u$ (top) and $\eta$ (bottom) in the sonic coordinate
 $y=x-t$.  The computation is done with $L=800$, $N=65536$.  }
 \label{fig:numerics-minus-profiles}
\end{figure}

For $\sigma=-0.025$, we first compute on the
periodic interval of length $L=800$ with $N=65536$ and
$\Delta t=3.90625\times10^{-5}$. To follow the rapidly narrowing core,
we then perform two Fourier zero-padding restarts.
The first is taken at $t_1=35.3772265625$ with $N=131072$ and
$\Delta t=9.765625\times10^{-6}$, and the second at
$t_2=35.4229296875$ with $N=262144$ and
$\Delta t=2.44140625\times10^{-6}$. 
For each spatial resolution, we also compare the maxima used to compute
the $L^\infty$ norms on Fourier-interpolated grids with $4N$
and $8N$ points, with a tolerance of $1\%$.
The first relative difference to exceed this tolerance
is that between the two estimates of $\norm{\eta_{xx}}_\infty$.
Denoting by $T^*(N)$ the last time at which all the numerical
criteria are satisfied, we obtain
\begin{equation*}
 \begin{aligned}
  T^*(65536)=35.397578125,\quad
  T^*(131072)=35.4252734375,\quad
  T^*(262144)=35.447978515625.
 \end{aligned}
\end{equation*}
Up to these times, the conservation errors of the Hamiltonian
and the momentum satisfy $\delta_{\mathcal H}(t)\leq10^{-7}$ and
$\delta_{\mathcal P}(t)\leq10^{-8}$.
We show in Figure~\ref{fig:numerics-minus-profiles} the evolution
of the solution, where we see that a localized core narrows
and grows rapidly.

We compare the results obtained with $N=131072$ and
$N=262144$ at the last common validated time
$T^*(131072)$.
Table~\ref{tab:numerics-minus-refinement} shows the
$L^\infty$ norms of $u$, $\eta$ and their first and second
spatial derivatives, together with their relative differences, which are at most of order $10^{-5}$.
The same comparison for the $L^2$ norms gives relative
differences of at most $1.2\times10^{-14}$.
Therefore, these numerical experiments strongly  suggest a 
finite-time blow-up of the solution.

\begin{table}[t]
 \centering
 \caption{Comparison of the $L^\infty$ norms at time
 $T^*(131072)=35.4252734375$. The relative difference is
 computed as $|A_{131072}-A_{262144}|/\max(|A_{131072}|,|A_{262144}|)$,
 where $A_N$ denotes the value of the corresponding norm
 computed with $N$ Fourier modes.}
 \label{tab:numerics-minus-refinement}
 \begin{tabular}{lrrr}
  \toprule
  Quantity & $N=131072$ & $N=262144$ & Relative difference \\
  \midrule
  $\|u\|_{L^\infty}$        & $20.622689$     & $20.622814$     & $6.05\times10^{-6}$ \\
  $\|\eta\|_{L^\infty}$    & $124.176681$    & $124.178038$    & $1.09\times10^{-5}$ \\
  $\|u_x\|_{L^\infty}$     & $139.109393$    & $139.109393$    & $7.56\times10^{-15}$ \\
  $\|\eta_x\|_{L^\infty}$ & $1189.942582$   & $1189.953727$   & $9.37\times10^{-6}$ \\
  $\|u_{xx}\|_{L^\infty}$  & $1809.439265$   & $1809.444827$   & $3.07\times10^{-6}$ \\
  $\|\eta_{xx}\|_{L^\infty}$ & $29302.792807$ & $29302.792807$ & $3.21\times10^{-13}$ \\
  \bottomrule
 \end{tabular}
\end{table}

\newpage

\appendix
\section{Estimates for the soliton branch and its tangent}
\label{app:soliton-branch}
In this appendix, we establish the identities and estimates
for the soliton profiles and their derivatives with respect
to the speed used throughout the paper.
We start by computing the energy and momentum along the soliton branch.
\begin{lemma}
\label{lem:soliton-invariants}
For $0\leq\kappa<1$, the energy and momentum of
$\Phi_\kappa=(Q_\kappa,R_\kappa)$ are
\begin{equation}\label{eq:soliton-invariants}
 \cH(\Phi_\kappa)=\frac83\kappa^3,\qquad
 \cP(\Phi_\kappa)=-4\pi+4\bigl(\arcsin\kappa-\kappa\sqrt{1-\kappa^2}\bigr).
\end{equation}
In particular, $\cH(\Phi_0)=0$ and $\cP(\Phi_0)=-4\pi$.
Moreover, as $\kappa\to0^+$,
\begin{equation}\label{eq:branch-momentum}
 m_\kappa:=\cP(\Phi_\kappa)-\cP(\Phi_0)
 =4(\arcsin\kappa-\kappa\sqrt{1-\kappa^2})
 =\tfrac83\kappa^3+\tfrac45\kappa^5+O(\kappa^7).
\end{equation}
Hence, for $0<\kappa<1$,
\begin{equation}\label{eq:branch-momentum-derivative}
 m_\kappa'=\frac{8\kappa^2}{\omega_\kappa},
 \qquad \left.\frac{d}{d\omega}\cP(\tilde\Phi_\omega)
 \right|_{\omega=\omega_\kappa}=-8\kappa.
\end{equation}
\end{lemma}
\begin{proof}

For $\omega\in(0,1)$ and $\kappa=\sqrt{1-\omega^2}$, we set 
\[
 \Theta(\omega)=\arctan\sqrt{\frac{1+\omega}{1-\omega}},\qquad
 I(\omega)=\int_\R\frac{dy}{\cosh y-\omega}.
\]
Using the change of variables $t=\tanh(y/2)$, we obtain
\[
 I(\omega)=2\int_{-1}^1\frac{dt}{1-\omega+(1+\omega)t^2}
 =\frac{4\Theta(\omega)}{\kappa}.
\]
Differentiating $I$ under the integral sign and using
$d\kappa/d\omega=-\omega/\kappa$ and $\Theta'(\omega)=1/(2\kappa)$,
we obtain
\[
 \int_\R(\cosh y-\omega)^{-2}\,dy=I'(\omega)
 =\frac{2}{\kappa^2}+\frac{4\omega\Theta(\omega)}{\kappa^3}.
\]
Evaluating at $\omega=\omega_\kappa$ and using the change of variables $y=\kappa x$
in \eqref{eq:profiles:0}, we obtain, with $\Theta_\kappa=\Theta(\omega_\kappa)$,
\begin{equation}\label{eq:moments}
 \int_\R Q_\kappa\dd=8\Theta_\kappa,\qquad
 \norm{Q_\kappa}_2^2=8\kappa+16\omega_\kappa\Theta_\kappa.
\end{equation}
Integrating \eqref{single} over $\R$ and using the decay of $Q_\kappa'$, we have
$\int_\R Q_\kappa^3\dd=2\kappa^2\int_\R Q_\kappa\dd+3\omega_\kappa\norm{Q_\kappa}_2^2$.
Hence, by \eqref{eq:HP}, \eqref{eq:profiles:0} and \eqref{eq:moments},
\[
 \cP(\Phi_\kappa)=\omega_\kappa\norm{Q_\kappa}_2^2-\frac12\int_\R Q_\kappa^3\dd
 =-\frac{\omega_\kappa}{2}\norm{Q_\kappa}_2^2-\kappa^2\int_\R Q_\kappa\dd
 =-4\omega_\kappa\kappa-8\Theta_\kappa.
\]
Since $\Theta_\kappa=\pi/2-\frac12\arcsin\kappa$, this gives the momentum formula in
\eqref{eq:soliton-invariants} for $\kappa>0$.
Differentiating it in $\kappa$ gives
$m_\kappa'=4(1/\omega_\kappa-\omega_\kappa+\kappa^2/\omega_\kappa)=8\kappa^2/\omega_\kappa$.
Using the chain rule and that $d\kappa/d\omega=-\omega/\kappa$, we obtain
the second identity in \eqref{eq:branch-momentum-derivative}.

For the energy at the endpoint, \eqref{eq:profiles:sonic} and \eqref{eq:HP} give
\[
 2\cH(\Phi_0)=32\int_\R\frac{x^4+4x^2-1}{(1+x^2)^4}\,dx
 =-\frac{32}{3}\int_\R\frac{d}{dx}\left(\frac{x^3+3x}{(1+x^2)^3}\right)dx=0.
\]
Using the Hamilton group relation and \eqref{der:dc}, we obtain
\[
 \frac{d}{d\kappa}\cH(\Phi_\kappa)
 =-\frac{\kappa}{\omega_\kappa}\tilde\boH'(\omega_\kappa)
 =-\kappa\tilde\boP'(\omega_\kappa)=8\kappa^2.
\]
By Lemma~\ref{lem:profiles} and continuity of $\cH$ and $\cP$ in $X$,
we obtain $\cP(\Phi_0)=-4\pi$ and, integrating the energy identity from $0$
to $\kappa$, we obtain \eqref{eq:soliton-invariants}.
Finally, \eqref{eq:branch-momentum-derivative} gives
$m_\kappa'=8\kappa^2+4\kappa^4+O(\kappa^6)$, and integrating from $0$ to $\kappa$
yields \eqref{eq:branch-momentum}.

\end{proof}

We next establish uniform bounds on the profiles and study their sonic limit.

\begin{lemma}
\label{lem:profiles}
As $\kappa\to0^+$, $\Phi_\kappa\to\Phi_0$ in $X$ and
in $C^2_{\rm loc}(\R)\times C^2_{\rm loc}(\R)$. Moreover,
\begin{equation}\label{eq:majorants}
 0<Q_\kappa\leq Q_0,\qquad
 \int_\R Q_\kappa\,dx\leq4\pi,\qquad
 \|Q_\kappa\|_2^2\to8\pi.
\end{equation}
For $\kappa\in[0,1)$, we also have
\begin{equation}\label{eq:Rk-Qk-bound}
 |R_\kappa|\leq Q_\kappa,\qquad |Q_\kappa'|\leq Q_\kappa.
\end{equation}
\end{lemma}
\begin{proof}

For $0<\kappa<1$, since $1-\omega_\kappa=\kappa^2/(1+\omega_\kappa)$
and $\cosh y\geq1+y^2/2$,
\[
 \cosh(\kappa x)-\omega_\kappa\geq\frac{\kappa^2}{1+\omega_\kappa}+\frac{\kappa^2x^2}{2}
 \geq\frac{\kappa^2}{2}(1+x^2).
\]
By \eqref{eq:profiles:0} and \eqref{eq:profiles:sonic}, this gives
$0<Q_\kappa\leq Q_0$, and $\int_\R Q_\kappa\dd\leq\int_\R Q_0\dd=4\pi$.
For $s=\kappa^2$, we set $F(s,x)=(\cosh(\sqrt{s}\,x)-\sqrt{1-s})/s$.
By the power series of the numerator, $F$ extends smoothly near $s=0$
on every compact interval in $x$, with $F(0,x)=(1+x^2)/2$.
Since $Q_\kappa=2/F(\kappa^2,x)$ and $F(0,x)>0$, we obtain
$Q_\kappa\to Q_0$ in $C^2_{\rm loc}(\R)$.
By the formula for $R_\kappa$ in \eqref{eq:profiles:0}, we also have
$R_\kappa\to R_0$ in $C^2_{\rm loc}(\R)$.
Multiplying \eqref{single} by $Q_\kappa'$ and integrating on $\R$, we get
\begin{equation}\label{eq:ode}
 (Q_\kappa')^2=Q_\kappa^2\bigl(1-(\omega_\kappa-Q_\kappa/2)^2\bigr)
 =\kappa^2Q_\kappa^2+\omega_\kappa Q_\kappa^3-\tfrac14Q_\kappa^4.
\end{equation}
This identity also holds at $\kappa=0$ by \eqref{eq:profiles:sonic}.
By \eqref{eq:profiles:0} and \eqref{eq:profiles:sonic},
$0<Q_\kappa\leq Q_\kappa(0)=2(1+\omega_\kappa)$, so $-1\leq\omega_\kappa-Q_\kappa/2\leq1$.
Using the formula for $R_\kappa$ and \eqref{eq:ode}, we deduce \eqref{eq:Rk-Qk-bound}.
Since $Q_0\in L^2(\R)$, by dominated convergence we obtain
$\Phi_\kappa\to\Phi_0$ in $X$ and $\norm{Q_\kappa}_2^2\to\norm{Q_0}_2^2=8\pi$,
where we used \eqref{eq:profiles:sonic} for the last equality.
\end{proof}

We now study the behavior of the tangent branck $\dot \Phi_\kappa$. 
\begin{lemma}
\label{lem:tangent}
For $0<\kappa<1$, the components of $\dot\Phi_\kappa$, given in
\eqref{eq:scaled-psi} and \eqref{eq:scaled-R},  are even and decay
exponentially at infinity. As $\kappa\to0^+$,
\begin{equation}\label{eq:tangent-local-convergence}
 \dot\Phi_\kappa\to\dot\Phi_0
 \quad\text{in } C^2_{\rm loc}(\R)\times C^2_{\rm loc}(\R),
\end{equation}
where $\dot\Phi_0=(\dot Q_0,\dot R_0)$ is given by \eqref{dot:Q0}.
Moreover, $\dot Q_0(x),\dot R_0(x)\to2/3$ as $|x|\to\infty$.
For $0<\kappa<1$, we have
\begin{equation}\label{eq:tangent-sup}
 0\leq\dot Q_\kappa\leq2,\qquad \norm{\dot Q_\kappa}_\infty=2,
\end{equation}
and
\begin{equation}\label{bu:eq:profile-uniform-separation}
 \norm{Q_0-Q_\kappa}_\infty=2(1-\omega_\kappa)=\frac{2\kappa^2}{1+\omega_\kappa}.
\end{equation}
Also, there exist $c,C>0$ such that, for all sufficiently small $\kappa>0$,
\begin{equation}\label{eq:tangent-upper}
 \|\dot Q_\kappa'\|_2\leq C,
 \qquad
 c\kappa^{-1/2}\leq\|\dot Q_\kappa\|_2
 \leq\|\dot\Phi_\kappa\|_X\leq C\kappa^{-1/2}.
\end{equation}
Moreover,
\begin{equation}\label{eq:branch-upper}
 \|\Phi_\kappa-\Phi_0\|_X\leq C\kappa^{3/2}.
\end{equation}
\end{lemma}
\begin{proof}
Differentiating \eqref{eq:profiles:0} with respect to the speed at fixed $x$,
and using $d\kappa/d\omega=-\omega/\kappa$, we obtain, after evaluating
at $\omega=\omega_\kappa$ and setting $y=\kappa x$,
\[
 \dot Q_\kappa(x)=-\frac{4\omega_\kappa}{\cosh y-\omega_\kappa}
 +\frac{2(\kappa^2+\omega_\kappa y\sinh y)}{(\cosh y-\omega_\kappa)^2}.
\]
Putting these terms over a common denominator and using $\kappa^2=1-\omega_\kappa^2$
gives \eqref{eq:scaled-psi}. Differentiating $R_\kappa=\omega_\kappa Q_\kappa-Q_\kappa^2/2$
gives \eqref{eq:scaled-R}. These formulas give the parity and, for each
fixed $\kappa>0$, exponential decay of both components and their derivatives.

We use the function $F$ of the proof of Lemma~\ref{lem:profiles}.
Expanding the numerator to second order in $s$, we obtain
\begin{equation}\label{eq:profile-expansion}
 F(s,x)=\frac{1+x^2}{2}+s\frac{x^4+3}{24}+O(s^2).
\end{equation}
Since $F$ is smooth near $s=0$, the expansion holds locally in $C^2$ in $x$,
and $\pa_s F(0,x)=(x^4+3)/24$. Using $ds/d\omega=-2\omega$ and
$Q_\kappa=2/F(\kappa^2,x)$, we obtain
\begin{equation}\label{eq:dotQkappa}
 \dot Q_\kappa(x)=\frac{4\omega_\kappa\partial_s F(\kappa^2,x)}{F(\kappa^2,x)^2}.
\end{equation}
By \eqref{eq:profile-expansion} and smoothness of $F$, we obtain in
$C^2_{\rm loc}(\R)$
\[
 \dot Q_\kappa\rightarrow\frac{4\partial_sF(0,\cdot)}{F(0,\cdot)^2}
 =\frac{2(x^4+3)}{3(1+x^2)^2}.
\]
This is the formula for $\dot Q_0$ in \eqref{dot:Q0}; the formula for $\dot R_0$
follows in $C^2_{\rm loc}(\R)$ by \eqref{eq:scaled-R} and
Lemma~\ref{lem:profiles}. This proves \eqref{eq:tangent-local-convergence}.
The limits of $\dot Q_0$ and $\dot R_0$ at infinity follow from \eqref{dot:Q0}.

By \eqref{eq:scaled-psi}, $d_\kappa\geq0$ since
$y\sinh y-2(\cosh y-1)=\int_0^y(y-z)z\sinh z\,dz\geq0$
for $y\geq0$ and the function is even.
On the other hand, by \eqref{eq:scaled-psi}, we have
\[
 2-d_\kappa(y)=\frac{2\sinh y(\sinh y-\omega_\kappa y)}{(\cosh y-\omega_\kappa)^2}\geq0,
\]
since $|\sinh y|\geq|y|$ and $0\leq\omega_\kappa<1$. Hence $0\leq d_\kappa\leq2$,
and since $d_\kappa(0)=2$, we obtain \eqref{eq:tangent-sup}. Integrating with respect to the speed and using the pointwise
convergence in Lemma~\ref{lem:profiles}, we obtain
\[
 0\leq Q_0(x)-Q_\kappa(x)=\int_{\omega_\kappa}^1\partial_{\sigma}\tilde Q_\sigma(x)\,d\sigma
 \leq2(1-\omega_\kappa).
\]
Equality holds at $x=0$ by \eqref{eq:profiles:0} and \eqref{eq:profiles:sonic}, proving
\eqref{bu:eq:profile-uniform-separation}.
For $|y|\geq1$, $\cosh y-\omega_\kappa\geq c e^{|y|}$ and the numerator of $d_\kappa$
is bounded by $C(1+|y|)e^{|y|}$, so $|d_\kappa(y)|\leq C(1+|y|)e^{-|y|}$.
Together with \eqref{eq:tangent-sup}, this gives
$\norm{\dot Q_\kappa}_2^2=\kappa^{-1}\norm{d_\kappa}_2^2\leq C\kappa^{-1}$.
Multiplying \eqref{eq:scalar-tangent-ode} by $\dot Q_\kappa$ and integrating
by parts, and using the exponential decay for $\kappa>0$, we obtain
\[
 \norm{\dot Q_\kappa'}_2^2+\kappa^2\norm{\dot Q_\kappa}_2^2
 =\ip{A_\kappa}{\dot Q_\kappa}-3\int_\R R_\kappa\dot Q_\kappa^2\dd\leq C,
\]
where we used $|A_\kappa|\leq8Q_0$ by \eqref{eq:scalar-Jordan-intro} and
\eqref{eq:majorants}, $|R_\kappa|\leq Q_0$ by \eqref{eq:Rk-Qk-bound},
and \eqref{eq:tangent-sup}.
By \eqref{eq:scaled-R} and \eqref{eq:majorants}, we also get
$\norm{\dot R_\kappa}_2\leq\norm{Q_\kappa}_2+\norm{Q_\kappa-\omega_\kappa}_\infty
\norm{\dot Q_\kappa}_2\leq C\kappa^{-1/2}$.

For the lower bound, \eqref{eq:scaled-psi} gives, uniformly on $[1,2]$,
\[
 d_\kappa(y)\rightarrow\frac{2[y\sinh y-2(\cosh y-1)]}{(\cosh y-1)^2}.
\]
By the positivity argument above, the limit is positive on $[1,2]$ and
$\norm{\dot Q_\kappa}_2^2\geq\kappa^{-1}\int_1^2d_\kappa(y)^2\,dy\geq c\kappa^{-1}$
for sufficiently small $\kappa$, proving \eqref{eq:tangent-upper}.

Finally, $\partial_\kappa\Phi_\kappa=-(\kappa/\omega_\kappa)\dot\Phi_\kappa$.
For $0<\varepsilon<\kappa$ sufficiently small, \eqref{eq:tangent-upper} gives
\[
 \norm{\Phi_\kappa-\Phi_\varepsilon}_X
 \leq C\int_\varepsilon^\kappa\frac{s^{1/2}}{\sqrt{1-s^2}}\,ds
 \leq C\kappa^{3/2}.
\]
Passing to the limit $\varepsilon\to0^+$  and invoking Lemma~\ref{lem:profiles}, we conclude
 \eqref{eq:branch-upper}.
\end{proof}

Finally, we quantify the distance between the orbits
$\cO_\kappa$ and $\cO_0$.

\begin{lemma}\label{lem:separation}
There exist constants $C>c>0$ such that, for all sufficiently small $\kappa>0$,
\begin{equation}\label{eq:separation}
 c\kappa^{3/2}\leq
 \delta_\kappa:=\dist_X(\cO_\kappa,\cO_0)
 \leq C\kappa^{3/2}.
\end{equation}
\end{lemma}
\begin{proof}
The upper bound follows from \eqref{eq:branch-upper}.
To prove the lower bound, we use the fact that $Q_\kappa$
and $Q_0$ are even. By translation invariance of the $X$ norm,
we have
\[
 \delta_\kappa^2\geq\inf_{a\in\R}\norm{Q_\kappa(\cdot+a)-Q_0}_2^2
 =\inf_{a\geq0}\norm{Q_\kappa(\cdot+a)-Q_0}_2^2.
\]
Since $Q_\kappa$ is decreasing on $(0,\infty)$ and
$Q_\kappa\leq Q_0$ by \eqref{eq:majorants}, we have
\[
 0<Q_\kappa(x+a)\leq Q_\kappa(x)\leq Q_0(x),
 \qquad \fa x,a\geq0.
\]
Hence,
\[
 \delta_\kappa^2\geq\int_0^\infty(Q_0-Q_\kappa)^2\dd
 =\frac12\norm{Q_0-Q_\kappa}_2^2.
\]
By \eqref{eq:profiles:0} and \eqref{eq:profiles:sonic}, uniformly on $[1,2]$,
\[
 \kappa^{-2}\bigl(Q_0(y/\kappa)-Q_\kappa(y/\kappa)\bigr)
 =\frac4{\kappa^2+y^2}-\frac2{\cosh y-\omega_\kappa}
 \rightarrow\frac4{y^2}-\frac2{\cosh y-1}>0,
\]
where the positivity follows from $\cosh y-1>y^2/2$, for $y>0$.
Hence $Q_0(y/\kappa)-Q_\kappa(y/\kappa)\geq c\kappa^2$
for $1\leq y\leq2$ and sufficiently small $\kappa>0$, so that
\[
 \delta_\kappa^2\geq\int_{1/\kappa}^{2/\kappa}(Q_0-Q_\kappa)^2\dd
 =\kappa^{-1}\int_1^2(Q_0(y/\kappa)-Q_\kappa(y/\kappa))^2\,dy
 \geq c\kappa^3,
\]
which proves the lower bound in \eqref{eq:separation}.
\end{proof}

\section{Translation modulation}
\label{app:modulation}
\begin{proof}[Proof of Lemma~\ref{lem:modulation}]
We follow the approach of \cite[Proof of Proposition 6]{BethuelGravejatSmets2014},
taking care to obtain uniform estimates as $\kappa\to0$.
By Lemma~\ref{lem:profiles}, $Q_\kappa\to Q_0$ in $H^1(\R)$.
We consider the function
\[
 \mathcal F(u,q,y)=\ip{\tau_yu}{q'}.
\]
Since translations are strongly continuous in $L^2(\R)$ and
$\partial_y\tau_yu=-\tau_yu'$ in $L^2(\R)$ for $u\in H^1(\R)$,
$\mathcal F$ is of class $C^1$ on $H^1(\R)\times H^1(\R)\times\R$.
Moreover,
\[
 \mathcal F(Q_0,Q_0,0)=0,\qquad
 \partial_y\mathcal F(Q_0,Q_0,0)=-\norm{Q_0'}_2^2<0.
\]
By the implicit function theorem and continuity of $\pa_y\mathcal F$,
there exist $\delta,r,m>0$ and $\hat\kappa>0$ such that,
for $0\leq\kappa\leq\hat\kappa$ and
$Z=(u,\eta)=\Phi_\kappa+W$, with $W=(w,k)$ and $\norm W_X<\delta$,
there exists a unique $a\in(-r,r)$ such that
$\mathcal F(u,Q_\kappa,a)=0$.
Moreover, $a$ depends continuously on $u$ and
$\pa_y\mathcal F(u,Q_\kappa,y)\leq-m$ for $|y|<r$.
By the mean value theorem, we have
\[
 |a|\leq m^{-1}|\mathcal F(u,Q_\kappa,0)|
 =m^{-1}|\ip{w}{Q_\kappa'}|.
\]
Since $\norm{Q_\kappa'}_1=2Q_\kappa(0)\leq8$ by
\eqref{eq:profiles:0} and \eqref{eq:profiles:sonic}, and
$\norm{Q_\kappa'}_2\leq C$ by Lemma~\ref{lem:profiles}, we obtain
\[
 |a|\leq C\norm w_\infty,\qquad |a|\leq C\norm W_X.
\]
By \eqref{single}, \eqref{eq:Rk-Qk-bound} and \eqref{eq:majorants},
we have $|Q_\kappa'|+|Q_\kappa''|\leq CQ_0$.
Moreover, differentiating the expression for $R_\kappa$ in
\eqref{eq:profiles:0} and \eqref{eq:profiles:sonic}, we obtain
$|R_\kappa'|=|\omega_\kappa-Q_\kappa||Q_\kappa'|\leq CQ_0$.
Hence $\norm{\partial_x\Phi_\kappa}_X\leq C$, and therefore
\begin{equation}\label{eq:local-modulation-bound}
 \norm{\tau_a Z-\Phi_\kappa}_X
 \leq\norm W_X+|a|\norm{\partial_x\Phi_\kappa}_X
 \leq C\norm W_X.
\end{equation}

We now prove the uniqueness of the translation parameter.
Since $Q_\kappa$ is even and decreasing on $(0,\infty)$,
for any $|b|\geq r$, we have
\[
 \norm{\tau_bQ_\kappa-Q_\kappa}_2^2
 \geq\int_0^\infty(Q_\kappa(x)-Q_\kappa(x+r))^2\dd.
\]
By Lemma~\ref{lem:profiles}, the right-hand side converges, as
$\kappa\to0$, to
\[
 \int_0^\infty(Q_0(x)-Q_0(x+r))^2\dd>0.
\]
Hence, decreasing $\hat\kappa$ if necessary, there exists $c_r>0$
such that
\[
 \inf_{|b|\geq r}\norm{\tau_bQ_\kappa-Q_\kappa}_2\geq c_r,
 \qquad \fa\kappa\in[0,\hat\kappa].
\]
We choose $\hat\delta_2<\min(\delta,c_r/2)$.
If $V_j=\tau_{y_j}U-\Phi_\kappa$,  for  $j=1,2$, satisfy
$\vartheta_\kappa(V_j)=0$ and $\norm{V_j}_X<\hat\delta_2$, then
\[
 \norm{\tau_{y_2-y_1}Q_\kappa-Q_\kappa}_2
 \leq\norm{V_1}_X+\norm{V_2}_X<2\hat\delta_2<c_r.
\]
Thus $|y_2-y_1|<r$, and the uniqueness of the translation parameter
in $(-r,r)$, applied to $Z=\Phi_\kappa+V_1$ with translations
$0$ and $y_2-y_1$, gives $y_1=y_2$.

Finally, we choose $\hat\delta_1<\delta$ such that
$C\hat\delta_1<\hat\delta_2$ in \eqref{eq:local-modulation-bound}.
Assume that $\dist_X(U,\cO_\kappa)<\hat\delta_1$.
For any $b$ such that $\norm{\tau_bU-\Phi_\kappa}_X<\hat\delta_1$,
we apply the first part of the proof to $Z=\tau_bU$.
We obtain $V=\tau_{a+b}U-\Phi_\kappa$ satisfying
$\vartheta_\kappa(V)=0$ and, by \eqref{eq:local-modulation-bound},
\[
 \norm V_X\leq C\norm{\tau_bU-\Phi_\kappa}_X<\hat\delta_2.
\]
By uniqueness, $V$ does not depend on the choice of $b$.
Taking the infimum over $b$, we obtain \eqref{eq:modulation},
the lower bound following from the definition of the distance.
For $\widetilde U$ close to $U$, we can use the same $b$,
which gives the continuity of $V$.
If $U=\Phi_\kappa+W$ with $\norm W_X<\hat\delta_1$,
we take $b=0$ and deduce \eqref{eq:uniform-shift-new}
from the estimates on $a$.
\end{proof}

\section{The higher conservation law}
\label{app:higher-conservation}
In the conserved quantity given in \cite[(1.8)]{Angulo1999},
the coefficient of $\eta u_x^2$ should be $-6$ instead of $-4$.
The same error appears in \cite[p.~220]{KleinSaut}.
The corrected functional is
\begin{equation}\label{eq:higher-invariant}
 \begin{aligned}
 \cI(U)=\int_\R\bigl(&4u_{xx}^2+8u_x^2+4u^2+4\eta_x^2+4\eta^2
 +6u^2u_x^2-16u\eta u_{xx}-6\eta u_x^2\\
 &+10u^2\eta+2\eta^3+u^4+6u^2\eta^2+u^4\eta\bigr)\dd.
 \end{aligned}
\end{equation}
This expression follows from the higher-order Hamiltonian given in
\cite[p.~226]{KleinSaut}, after restoring the missing term $2\zeta^3$,
setting $\zeta=1+\eta$, subtracting the constant and linear terms,
and combining with $\cH$.
The conservation of $\cI$ for solutions in $X^2$ follows from the
arguments in \cite{Angulo1999,KleinSaut}, using the continuity of
$\cI$ on $X^2$ and Theorem~\ref{thm:Cauchy}.

For the sake of completeness, we finally verify that the argument in
\cite{Angulo1999} still applies to the corrected functional
and yields the following global existence criterion.
\begin{lemma}\label{lem:continuation}
Assume that $\norm{U(t)}_X\leq M$ on the maximal interval of existence.
Then, on this interval,
$$
 \norm{U(t)}_{X^2}^2\leq C_M(1+|\cI(U_0)|).
$$
In particular, the solution is global in time.
\end{lemma}

\begin{proof}
The estimates in
\cite[Theorem~5.3, eqs.~(5.5)--(5.6)]{Angulo1999}
remain valid for the corrected functional \eqref{eq:higher-invariant},
since the term $-6\eta u_x^2$ is estimated in absolute value
using Young's inequality.
Hence, by the uniform bound in $X$ and the conservation of $\cI$,
\[
 \norm{U(t)}_{X^2}^2\leq C_M(1+|\cI(U(t))|)
 =C_M(1+|\cI(U_0)|).
\]
Since the local existence time depends only on the $X^2$ norm
of the initial data (see \cite[Theorem~3.7]{Angulo1999}),
the solution is global in time.
\end{proof}

\paragraph{ Acknowledgments.} A.~d.L.\ and O.G.\ acknowledge the support of the CDP C2EMPI, as well as the French State under the France-2030 programme, the University of Lille, the Initiative of Excellence of the University of Lille, the European Metropolis of Lille for their funding and support of the R-CDP-24-004-C2EMPI project.  C.~M.'s work was partly funded by Inria Lille through the PANDA project and Chilean research grants FONDECYT 1231250 and Centro de Modelamiento Matem\'atico (CMM) BASAL fund FB210005 for center of excellence from ANID-Chile.

\paragraph{AI statement.}
AI tools were used to polish some parts of the text,
to identify some changes of variables in
Section~\ref{sec:blowup-instability},
and to improve the codes used in the numerical experiments.
The authors have verified the mathematical arguments,
computations, and numerical codes, and take full responsibility
for the content of the paper.

\paragraph{
Author contributions statement.} All authors prepared the manuscript in joint
collaboration, including mathematics, texting, proofreading, final modifications and reviewing.


\begin{thebibliography}{99}

\bibitem{ASL} B. Alvarez-Samaniego and D. Lannes, \emph{Large time existence for 3D water-waves and asymptotics}, Invent. Math. \textbf{171} (2008), no.~3, 485--541.

\bibitem{Amick} C. J. Amick, \emph{Regularity and uniqueness of solutions to the Boussinesq system of equations}, J. Differential Equations \textbf{54} (1984), no.~2, 231--247.

\bibitem{Angulo1999}
J.~Angulo Pava,
\newblock On the Cauchy problem for a Boussinesq-type system,
\newblock \emph{Adv. Differential Equations} \textbf{4} (1999), no.~4,
457--492.
\href{https://doi.org/10.57262/ade/1366031029}{doi:10.57262/ade/1366031029}.

\bibitem{BGB} H. Bae and R. Granero-Belinch\'on, \emph{Singularity formation for the Serre-Green-Naghdi equations and applications to abcd-Boussinesq systems}, Monatsh. Math. \textbf{198} (2022), no.~3, 503--516.

\bibitem{BCSM2026} J. Bae, S. Cuccagna, D. Del Santo, and M. Maeda, \emph{The asymptotic stability of the stable solitons of the generalized good Boussinesq equation}, preprint arXiv:2610.25939, 2026.

\bibitem{BCL0} E. S. Bao, R. M. Chen, and Q. Liu, \emph{Existence and symmetry of ground states to the Boussinesq abcd systems}, Arch. Ration. Mech. Anal. \textbf{216} (2015), no.~2, 569--591.

\bibitem{Benjamin}
T.~B. Benjamin, \emph{The stability of solitary waves}, Proc. Roy. Soc.
  London Ser. A \textbf{328} (1972), no.~1573, 153--183.

\bibitem{Bennett1983}
D.~P. Bennett, R.~W. Brown, S.~E. Stansfield, J.~D. Stroughair, and J.~L. Bona,
\newblock The stability of internal solitary waves,
\newblock \emph{Math. Proc. Cambridge Philos. Soc.} \textbf{94} (1983),
351--379.

\bibitem{BethuelGravejatSmets2014}
F.~B\'ethuel, P.~Gravejat, and D.~Smets,
\newblock Stability in the energy space for chains of solitons of the one-dimensional Gross--Pitaevskii equation,
\newblock \emph{Ann. Inst. Fourier (Grenoble)}
\textbf{64} (2014), no.~1, 19--70.

\bibitem{BGS2015}
F.~B\'ethuel, P.~Gravejat and D.~Smets,
\emph{Asymptotic stability in the energy space for dark solitons of the
Gross--Pitaevskii equation}, Ann. Sci. \'Ec. Norm. Sup\'er. (4)
\textbf{48} (2015), no.~6, 1327--1381.
\href{https://doi.org/10.24033/asens.2271}{doi:10.24033/asens.2271}.

\bibitem{BC2016} J. L. Bona and M. Chen, \emph{Singular solutions of a Boussinesq system for water waves}, J. Math. Study \textbf{49} (2016), no.~3, 205--220.

\bibitem{BCS1} J.~L.~Bona, M.~Chen, and J.-C.~Saut,
\newblock Boussinesq equations and other systems for small-amplitude long waves in nonlinear dispersive media. I: Derivation and linear theory,
\newblock \emph{J. Nonlinear Sci.} \textbf{12} (2002), 283--318.

\bibitem{BCS2} J.~L.~Bona, M.~Chen, and J.-C.~Saut,
\newblock Boussinesq equations and other systems for small-amplitude long waves in nonlinear dispersive media. II: The nonlinear theory,
\newblock \emph{Nonlinearity} \textbf{17} (2004), 925--952.

\bibitem{BCL} J. L. Bona, T. Colin, and D. Lannes, \emph{Long wave approximations for water waves}, Arch. Ration. Mech. Anal. \textbf{178} (2005), no.~3, 373--410.

\bibitem{BonaSachs1988}
J.~L.~Bona and R.~L.~Sachs,
\emph{Global existence of smooth solutions and stability of solitary waves for a generalized Boussinesq equation},
Comm. Math. Phys. \textbf{118} (1988), 15--29.
\href{https://doi.org/10.1007/BF01218475}{doi:10.1007/BF01218475}.

\bibitem{Broer0} L.~F.~J.~Broer,
\newblock Approximate equations for long water waves,
\newblock \emph{Appl. Sci. Res.} \textbf{31} (1975), 377--395.

\bibitem{Broer1} L.~F.~J.~Broer, E.~W.~C.~van Groesen and J.~M.~W.~Timmers,
\newblock Stable model equations for long water waves,
\newblock \emph{Appl. Sci. Res.} \textbf{32} (1976), 619--636.

\bibitem{Burtea2016} C. Burtea, \emph{New long time existence results for a class of Boussinesq-type systems}, J. Math. Pures Appl. (9) \textbf{106} (2016), no.~2, 203--236.

\bibitem{Chen1998} M. Chen, \emph{Exact solutions of various Boussinesq systems}, Appl. Math. Lett. \textbf{11} (1998), no.~5, 45--49.

\bibitem{CNS2} M. Chen, N. V. Nguyen, and S.-M. Sun, \emph{Solitary-wave solutions to Boussinesq systems with large surface tension}, Discrete Contin. Dyn. Syst. \textbf{26} (2010), no.~4, 1153--1184.

\bibitem{CNS1} M. Chen, N. V. Nguyen, and S.-M. Sun, \emph{Existence of traveling-wave solutions to Boussinesq systems}, Differential Integral Equations \textbf{24} (2011), no.~9-10, 895--908.

\bibitem{CL2013} R. M. Chen and Y. Liu, \emph{On the ill-posedness of a weakly dispersive one-dimensional Boussinesq system}, J. Anal. Math. \textbf{121} (2013), 299--316.

\bibitem{ChengFengGottliebWang2015}
K.~Cheng, W.~Feng, S.~Gottlieb, and C.~Wang,
\newblock A Fourier pseudospectral method for the ``good'' Boussinesq
equation with second-order temporal accuracy,
\newblock \emph{Numer. Methods Partial Differential Equations}
\textbf{31} (2015), 202--224.
\href{https://doi.org/10.1002/num.21899}{doi:10.1002/num.21899}.

\bibitem{Clarkson2009}
P.~A.~Clarkson,
\emph{Rational solutions of the classical Boussinesq system},
Nonlinear Anal. Real World Appl. \textbf{10} (2009), 3360--3371.
\href{https://doi.org/10.1016/j.nonrwa.2008.09.019}
{doi:10.1016/j.nonrwa.2008.09.019}.

\bibitem{ComechCuccagnaPelinovsky2007}
A.~Comech, S.~Cuccagna, and D.~E.~Pelinovsky,
\emph{Nonlinear instability of a critical traveling wave in the generalized Korteweg--de Vries equation},
SIAM J. Math. Anal. \textbf{39} (2007), no.~1, 1--33.
\href{https://doi.org/10.1137/060651501}{doi:10.1137/060651501}.

\bibitem{ComechPelinovsky2003}
A.~Comech and D.~Pelinovsky,
\emph{Purely nonlinear instability of standing waves with minimal energy},
Comm. Pure Appl. Math. \textbf{56} (2003), 1565--1607.
\href{https://doi.org/10.1002/cpa.10104}{doi:10.1002/cpa.10104}.

\bibitem{deFrutosOrtegaSanzSerna1991}
J.~de Frutos, T.~Ortega, and J.~M. Sanz-Serna,
\newblock Pseudospectral method for the ``good'' Boussinesq equation,
\newblock \emph{Math. Comp.} \textbf{57} (1991), no.~195, 109--122.

\bibitem{DGMMP2} A. de Laire, O. Goubet, M. E. Mart\'inez, C. Mu\~noz, and F. Poblete, \emph{Dynamics of stable abcd Boussinesq solitary waves in a slowly variable bottom}, preprint, 2025.

\bibitem{GKSS} T. Gaudry, C. Klein, J.-C. Saut, and N. Stoilov, \emph{Numerical study of the 2D Kaup-Broer-Kuperschmidt Boussinesq system}, accepted in J. Nonlinear Waves (2026).

\bibitem{GongShiWang2022}
R.~Gong, Y.~Shi and D.-S.~Wang, \emph{Linear stability of exact solutions for the generalized Kaup--Boussinesq equation and their dynamical evolutions}, Discrete Contin. Dyn. Syst. \textbf{42} (2022), 3355--3378. \href{https://doi.org/10.3934/dcds.2022018}{doi:10.3934/dcds.2022018}.

\bibitem{gravejat-smets}

P.~Gravejat and D.~Smets,
\emph{Asymptotic stability of the black soliton for the
Gross--Pitaevskii equation}, Proc. Lond. Math. Soc. (3)
\textbf{111} (2015), no.~2, 305--353.
\href{https://doi.org/10.1112/plms/pdv025}{doi:10.1112/plms/pdv025}.

\bibitem{GSS1}
M.~Grillakis, J.~Shatah, and W.~Strauss,
\newblock Stability theory of solitary waves in the presence of symmetry. I,
\newblock \emph{J. Funct. Anal.} \textbf{74} (1987), 160--197.

\bibitem{GSS2}
M.~Grillakis, J.~Shatah, and W.~Strauss,
\newblock Stability theory of solitary waves in the presence of symmetry. II,
\newblock \emph{J. Funct. Anal.} \textbf{94} (1990), 308--348.

\bibitem{HSS} S. Hakkaev, M. Stanislavova, and A. Stefanov, \emph{Spectral stability for subsonic traveling pulses of the Boussinesq ``abc'' system}, SIAM J. Appl. Dyn. Syst. \textbf{12} (2013), no.~2, 878--898.

\bibitem{Kaup} D.~J.~Kaup,
\newblock A higher-order water-wave equation and the method for solving it,
\newblock \emph{Progr. Theor. Phys}. \textbf{54} (1975), 396--408.

\bibitem{KleinSaut}
C.~Klein and J.-C.~Saut,
\newblock On the {K}aup--{B}roer--{K}upershmidt systems,
\newblock \emph{EMS Surv. Math. Sci.} \textbf{12} (2025), no.~1, 215--242.
\href{https://doi.org/10.4171/EMSS/98}{doi:10.4171/EMSS/98}.

\bibitem{KleinSaut2}
C.~Klein and J.-C.~Saut,
\emph{On Boussinesq and Boussinesq type systems},
unpublished monograph, 2026.

\bibitem{KMM2017} M. Kowalczyk, Y. Martel, and C. Mu\~noz, \emph{Kink dynamics in the $\phi^4$ model: asymptotic stability for odd perturbations in the energy space}, J. Amer. Math. Soc. \textbf{30} (2017), no.~3, 769--798.

\bibitem{Kauper}
B.~A.~Kupershmidt,
\newblock Mathematics of dispersive water waves,
\newblock \emph{Comm. Math. Phys.}, \textbf{99} (1985), 51--73.

\bibitem{KwakMaulen} C. Kwak and C. Maul\'en, \emph{Ill-posedness issues on (abcd)-Boussinesq system}, J. Dynam. Differential Equations \textbf{36} (2024), no.~2, 1123--1152.

\bibitem{Kwak2}
C.~Kwak and C.~Muñoz, 
\newblock Asymptotic dynamics for the small data weakly dispersive one-dimensional Hamiltonian ABCD system
\newblock \emph{Trans. Amer. Math. Soc.} \textbf{373} (2020), no. 2, 1043–1107.

\bibitem{Kwak3}
C.~Kwak and C.~Muñoz, 
\newblock Local energy decay for small radial solutions of the two-dimensional Hamiltonian $abcd$ Boussinesq system,
\newblock  preprint arXiv:2611.23995 (2026).

\bibitem{Kwak1}
C.~Kwak, C.~Muñoz, F.~Poblete and J.~C.~Pozo 
\newblock The scattering problem for Hamiltonian ABCD Boussinesq systems in the energy space
\newblock \emph{J. Math. Pures Appl.} \textbf{(9)} 127 (2019), 121–159.

\bibitem{LiOhtaWuXue2020}
B.~Li, M.~Ohta, Y.~Wu, and J.~Xue,
\emph{Instability of the solitary waves for the generalized Boussinesq equations},
SIAM J. Math. Anal. \textbf{52} (2020), no.~4, 3192--3221.
\href{https://doi.org/10.1137/18M1199198}{doi:10.1137/18M1199198}.

\bibitem{LiWang2026}
Y.-Y.~Li and D.-S.~Wang, \emph{Classification of exact solutions to the Kaup--Boussinesq equation and the dynamical patterns of rational solutions}, SIAM J. Appl. Dyn. Syst. \textbf{25} (2026), 2401--2444. \href{https://doi.org/10.1137/25M175113X}{doi:10.1137/25M175113X}.

\bibitem{LPS} F. Linares, D. Pilod, and J.-C. Saut, \emph{Well-posedness of strongly dispersive two-dimensional surface wave Boussinesq systems}, SIAM J. Math. Anal. \textbf{44} (2012), no.~6, 4195--4221.

\bibitem{Liu1995}
Y.~Liu,
\emph{Instability and blow-up of solutions to a generalized Boussinesq
equation}, SIAM J. Math. Anal. \textbf{26} (1995), no.~6, 1527--1546.
\href{https://doi.org/10.1137/S0036141093258094}
{doi:10.1137/S0036141093258094}.

\bibitem{Maeda2012}
M.~Maeda,
\emph{Stability of bound states of Hamiltonian PDEs in the degenerate cases},
J. Funct. Anal. \textbf{263} (2012), no.~2, 511--528.
\href{https://doi.org/10.1016/j.jfa.2012.04.006}{doi:10.1016/j.jfa.2012.04.006}.

\bibitem{MM1} Y. Martel and F. Merle, \emph{Asymptotic stability of solitons for subcritical generalized KdV equations}, Arch. Ration. Mech. Anal. \textbf{157} (2001), no.~3, 219--254.

\bibitem{MMnon} Y. Martel and F. Merle, \emph{Asymptotic stability of solitons of the subcritical gKdV equations revisited}, Nonlinearity \textbf{18} (2005), no.~1, 55--80.

\bibitem{MartelMerle2008}
Y.~Martel and F.~Merle,
\emph{Asymptotic stability of solitons of the gKdV equations with general
nonlinearity}, Math. Ann. \textbf{341} (2008), no.~2, 391--427.
\href{https://doi.org/10.1007/s00208-007-0194-z}
{doi:10.1007/s00208-007-0194-z}.

\bibitem{Marzuola2010}
J.~L.~Marzuola,
\emph{A class of stable perturbations for a minimal mass soliton in three-dimensional saturated nonlinear Schr\"odinger equations},
SIAM J. Math. Anal. \textbf{42} (2010), no.~3, 1382--1403.
\href{https://doi.org/10.1137/09075175X}{doi:10.1137/09075175X}.

\bibitem{Maulen2023}
C.~Maul\'en,
\emph{Asymptotic stability manifolds for solitons in the generalized Good Boussinesq equation},
J. Math. Pures Appl. (9) \textbf{177} (2023), 260--328.
\href{https://doi.org/10.1016/j.matpur.2023.07.001}{doi:10.1016/j.matpur.2023.07.001}.

\bibitem{MaulenMunoz2025}
C.~Maul\'en and C.~Mu\~noz,
\emph{On asymptotic stability of stable Good Boussinesq solitary waves},
preprint, 2025, \href{https://arxiv.org/abs/2501.13649}{arXiv:2501.13649}.

\bibitem{MaMu} C. Maul\'en and C. Mu\~noz, \emph{Asymptotic stability of the fourth order $\phi^4$ kink for general perturbations in the energy space}, Ann. Inst. H. Poincar\'e C Anal. Non Lin\'eaire \textbf{42} (2025), no.~3, 647--714.

\bibitem{MaulenMunozKBK2026}
C.~Maul\'en and C.~Mu\~noz,
\emph{On asymptotic stability of abcd solitary waves:
the Kaup--Broer--Kuperschmidt case}, announced preprint, 2026.
Listed on
\href{https://sites.google.com/view/claumuno/home/research}
{Claudio Mu\~noz's research page}, accessed 27 September 2026.

\bibitem{MMP} C. Maul\'en, C. Mu\~noz, and F. Poblete, \emph{Decay of small energy ABCD Boussinesq waves under the influence of an uneven bottom}, preprint, 2025.

\bibitem{MSZ2012} M. Ming, J.-C. Saut, and P. Zhang, \emph{Long-time existence of solutions to Boussinesq systems}, SIAM J. Math. Anal. \textbf{44} (2012), 4078--4100.

\bibitem{MPP2018} C. Mu\~noz, F. Poblete, and J. C. Pozo, \emph{Scattering in the energy space for Boussinesq equations}, Comm. Math. Phys. \textbf{361} (2018), no.~1, 127--141.

\bibitem{NakamuraHirota1985}
A.~Nakamura and R.~Hirota,
\emph{A new example of explode-decay solitary waves in one-dimension},
J. Phys. Soc. Japan \textbf{54} (1985), no.~2, 491--499.
\href{https://doi.org/10.1143/JPSJ.54.491}{doi:10.1143/JPSJ.54.491}.

\bibitem{Oliveira} F. Oliveira, \emph{A note on the existence of traveling-wave solutions to a Boussinesq system}, Differential Integral Equations \textbf{29} (2016), no.~1-2, 127--136.

\bibitem{PW2} R. L. Pego and M. I. Weinstein, \emph{Convective linear stability of solitary waves for Boussinesq equations}, Stud. Appl. Math. \textbf{99} (1997), no.~4, 311--375.

\bibitem{Sachs1988}
R.~L.~Sachs,
\emph{On the integrable variant of the Boussinesq system:
Painlev\'e property, rational solutions, a related many-body system,
and equivalence with the AKNS hierarchy},
Physica D \textbf{30} (1988), 1--27.
\href{https://doi.org/10.1016/0167-2789(88)90095-4}
{doi:10.1016/0167-2789(88)90095-4}.

\bibitem{SWX} J.-C. Saut, C. Wang, and L. Xu, \emph{The Cauchy problem on large time for surface-waves-type Boussinesq systems II}, SIAM J. Math. Anal. \textbf{49} (2017), no.~4, 2321--2386.

\bibitem{SX} J.-C. Saut and L. Xu, \emph{The Cauchy problem on large time for surface waves Boussinesq systems}, J. Math. Pures Appl. (9) \textbf{97} (2012), no.~6, 635--662.

\bibitem{Schlag2009}
W.~Schlag,
\emph{Stable manifolds for an orbitally unstable nonlinear Schr\"odinger equation},
Ann. of Math. (2) \textbf{169} (2009), no.~1, 139--227.
\href{https://doi.org/10.4007/annals.2009.169.139}{doi:10.4007/annals.2009.169.139}.

\bibitem{Schonbek} M. E. Schonbek, \emph{Existence of solutions for the Boussinesq system of equations}, J. Differential Equations \textbf{42} (1981), no.~3, 325--352.

\bibitem{Weinstein}
M.~I.~Weinstein, Lyapunov stability of ground states of nonlinear
  dispersive evolution equations, Comm. Pure Appl. Math. \textbf{39} (1986),
  no.~1, 51--67.

\bibitem{Weinstein1987}
M.~I. Weinstein,
\newblock Existence and dynamic stability of solitary wave solutions of
equations arising in long wave propagation,
\newblock \emph{Comm. Partial Differential Equations} \textbf{12} (1987),
1133--1173.

\bibitem{XavierRinconAlfaro2021}
J.~C. Xavier, M.~A. Rincon, and D.~G. Alfaro Vigo,
\newblock Error estimates for a fully discrete spectral scheme for
nonlinear Boussinesq systems,
\newblock \emph{Numer. Math.} \textbf{149} (2021), no.~3, 679--716.
\href{https://doi.org/10.1007/s00211-021-01239-y}{doi:10.1007/s00211-021-01239-y}.

\bibitem{XavierRinconAlfaroAmundsen2018}
J.~C. Xavier, M.~A. Rincon, D.~G. Alfaro Vigo, and D.~E. Amundsen,
\newblock Stability analysis for a fully discrete spectral scheme
for Boussinesq systems,
\newblock \emph{Appl. Anal.} \textbf{97} (2018), no.~4, 610--632.
\href{https://doi.org/10.1080/00036811.2017.1281405}{doi:10.1080/00036811.2017.1281405}.

\bibitem{XiaYang2020}
Z.~Xia and X.~Yang,
\newblock A second order accuracy in time, Fourier pseudo-spectral
numerical scheme for ``good'' Boussinesq equation,
\newblock \emph{Discrete Contin. Dyn. Syst. Ser. B}
\textbf{25} (2020), no.~9, 3749--3763.
\href{https://doi.org/10.3934/dcdsb.2020089}{doi:10.3934/dcdsb.2020089}.

\bibitem{ZhengGuoXiao2026}
R.~Zheng, B.~Guo and Y.~Xiao,
\emph{Asymptotic stability of solitary waves for the Kaup--Boussinesq system},
J. Math. Phys. \textbf{67} (2026), 031509.
\href{https://doi.org/10.1063/5.0262958}{doi:10.1063/5.0262958}.

\end{thebibliography}
\end{document}